\documentclass[11pt,a4paper]{article}
\usepackage[T1]{fontenc}
\usepackage{lmodern}
\usepackage{amsmath,amssymb,amsthm,mathrsfs}
\usepackage[hmargin=23.25mm,vmargin=25.4mm,footskip=30pt]{geometry}
\usepackage{enumitem,titlesec}
\usepackage[hidelinks,bookmarksnumbered]{hyperref}
\hypersetup{
  pdftitle={The equivalence of rationality and C2-cofiniteness for unitary vertex operator algebras},
  pdfauthor={Chongying Dong, Li Ren, Feng Xu and Yiyi Zhu}
}
\setlist[enumerate]{font=\normalfont,leftmargin=2em,itemsep=1pt,parsep=0pt,topsep=4pt}
\titleformat{\section}{\large\bfseries}{\thesection}{.75em}{}
\titleformat{\subsection}{\normalsize\bfseries}{\thesubsection}{.7em}{}
\titlespacing*{\section}{0pt}{12pt plus 3pt minus 3pt}{5pt}
\titlespacing*{\subsection}{0pt}{10pt plus 3pt minus 2pt}{4pt}
\numberwithin{equation}{section}
\newtheorem{theorem}{Theorem}[section]
\renewcommand{\thetheorem}{\ifnum\value{section}=1 \else\thesection.\fi\arabic{theorem}}
\newtheorem{proposition}[theorem]{Proposition}
\newtheorem{lemma}[theorem]{Lemma}
\newtheorem{corollary}[theorem]{Corollary}
\theoremstyle{definition}
\newtheorem{remark}[theorem]{Remark}
\newcommand{\proofstep}[1]{\par\smallskip\noindent\emph{#1.}\enspace\ignorespaces}
\newcommand{\authorinfo}[4]{%
  \small\textsuperscript{#1}\,#2\\
  \small #3\quad\href{mailto:#4}{\texttt{#4}}%
}

\title{The equivalence of rationality and $C_2$-cofiniteness for unitary vertex operator algebras}
\author{%
  Chongying Dong\textsuperscript{1}\quad
  Li Ren\textsuperscript{2}\quad
  Feng Xu\textsuperscript{3}\quad
  Yiyi Zhu\textsuperscript{4}\\[1em]
  \authorinfo{1}
    {Department of Mathematics, University of California, Santa Cruz}
    {Santa Cruz, CA 95064, USA}
    {dong@ucsc.edu}\\[0.6em]
  \authorinfo{2}
    {Department of Mathematics, Sichuan University}
    {Chengdu 610064, China}
    {renl@scu.edu.cn}\\[0.6em]
  \authorinfo{3}
    {Department of Mathematics, University of California, Riverside}
    {Riverside, CA 92521, USA}
    {feng.xu@ucr.edu}\\[0.6em]
  \authorinfo{4}
    {School of Mathematics and Statistics, Guangdong University of Technology}
    {Guangzhou 510520, China}
    {yzhu51@gdut.edu.cn}%
}

\date{}

\begin{document}
\setlength{\baselineskip}{13.47pt}
\setlength{\abovedisplayskip}{7.8pt plus 2pt minus 3pt}
\setlength{\belowdisplayskip}{7.8pt plus 2pt minus 3pt}
\setlength{\abovedisplayshortskip}{0pt plus 2pt}
\setlength{\belowdisplayshortskip}{4.6pt plus 2pt minus 2pt}
% \begin{center}
%   \vspace*{8pt}
%   {\LARGE\bfseries The equivalence of rationality and $C_2$-cofiniteness\\
%   for unitary vertex operator algebras\par}
%   \vspace{10pt}
%    {\large Chongying Dong, Li Ren, Feng Xu and Yiyi Zhu\par}
%    \vspace{5pt}
%    December 2026\par
% \end{center}

\maketitle

\begin{abstract}
Let $V$ be a simple unitary vertex operator algebra. We prove that
$V$ is rational if and only if $V$ is $C_2$-cofinite. Moreover, both
conditions are equivalent to the algebraicity of the image of the
Virasoro element in Zhu's algebra $A(V)$. We also prove that every
irreducible $V$-module is unitary if $V$ is rational.
\end{abstract}

% ----------------------------------------------------------------------
\section{Introduction}\label{sec:1}
Let $V=(V,Y,\mathbf{1},\omega)$ be a simple unitary vertex operator
algebra over $\mathbb C$ with antilinear involution $\phi$ \cite{DL}.
In this paper we study two questions concerning the representation
theory of $V$. The first is whether rationality and $C_2$-cofiniteness
are equivalent for $V$. The second is whether every irreducible
$V$-module is unitary if $V$ is rational. We give affirmative answers
to both questions.

Recall that a vertex operator algebra of CFT type is regular if and
only if it is rational and $C_2$-cofinite \cite{ABD}. If $V$ is
rational, Zhu's algebra $A(V)$ \cite{Z} is finite dimensional and
semisimple \cite{DLM1}. If $V$ is $C_2$-cofinite, the finite
dimensionality of $A(V)$ follows from the natural epimorphism
\[
 V/C_2(V)\longrightarrow\operatorname{gr} A(V).
\]
Conversely, if $A(V)$ is finite dimensional, one still has to show
that the kernel of this epimorphism is finite dimensional. We show
that if $V$ is simple and unitary, the algebraicity of $[\omega]$
in $A(V)$ already implies that $V$ is $C_2$-cofinite. Here and below $[v]=v+O(V)$ for $v\in V$.

The main results of this paper are the following.

\begin{theorem}\label{thm:1.1}
Let $V$ be a simple unitary vertex operator algebra. The following conditions are
equivalent.
\begin{enumerate}[label=(\arabic*)]
  \item $V$ is rational.
  \item $A(V)$ is finite dimensional.
  \item $[\omega]$ is algebraic in $A(V)$.
  \item $V$ is $C_2$-cofinite.
  \item $V$ is regular.
\end{enumerate}
\end{theorem}

\begin{theorem}\label{thm:1.2}
Let $V$ be a simple rational unitary vertex operator algebra. Then every irreducible
$V$-module is unitary.
\end{theorem}
Under the assumption that $V$ is strongly rational, the conclusion
of Theorem~\ref{thm:1.2} was proved in \cite[Theorem~7.1]{OA}.
By Theorem~\ref{thm:1.1}, a simple rational unitary vertex operator
algebra is strongly rational. Thus Theorem~\ref{thm:1.2} also
follows from \cite{OA}. In Section~\ref{sec:11} we give another
proof by constructing on each irreducible $V$-module a positive
definite Hermitian form satisfying \eqref{eq:2.3} with respect to
the given involution $\phi$ of $V$.

In view of the results mentioned above, the proof of
Theorem~\ref{thm:1.1} reduces to the following two propositions.
Throughout this paper $V$ is a simple unitary vertex operator algebra.

\begin{proposition}\label{thm:1.3}
If $V$ is $C_2$-cofinite, then $V$ is regular. Moreover, the conformal weight of any
irreducible $V$-module inequivalent to $V$ is positive.
\end{proposition}

\begin{proposition}\label{thm:1.4}
If $[\omega]$ is algebraic in $A(V)$, then $V$ is $C_2$-cofinite.
\end{proposition}

\begin{proof}[Proof of Theorem~\ref{thm:1.1}]
The implication (1) $\Rightarrow$ (2) follows from
\cite[Theorem~8.1]{DLM1}. Clearly (2) implies (3).
By Propositions~\ref{thm:1.4} and~\ref{thm:1.3}, (3) implies (4)
and (4) implies (5). Finally, (5) implies (1) by definition.
\end{proof}

We now explain the main ideas in the proof of
Proposition~\ref{thm:1.3}. Assume that $V$ is $C_2$-cofinite and
let $P$ be the projective cover of $V$ in the category of
grading-restricted generalized $V$-modules. By \cite{Mc4,ENO,Sh},
the socle of $P$ is isomorphic to $V$. If $P$ is not isomorphic
to $V$, the canonical map from $P$ onto $V$ vanishes on the socle.
Thus $\dim P_{[0]}\ge2$, where $P_{[0]}$ is the generalized weight
zero subspace of $P$. We prove that $\dim P_{[0]}=1$ by studying
left multiplication by $[\omega]$ on $A(V)$. It follows that $V$ is
projective and hence, by rigidity, so is every object in the category.

Let $h$ be the smallest real part of the eigenvalues of $[\omega]$
on $A(V)$ and let $k+1$ be the largest size of a Jordan block for
an eigenvalue with real part $h$. Clearly $h\le0$ since $[\omega]$
acts as zero on $V_0$. Choose an eigenvalue $\lambda$ for which
this maximum is attained. We take an admissible $V$-module $M$ with
$M(0)$ equal to the generalized eigenspace $B_\lambda$ in $A(V)$. Using the left and right actions of $[\omega]$
on the $A(V)$-bimodule $A(\overline M)$, we obtain an estimate for
the partial sums of the coefficients of the product of two
intertwining operators in \eqref{eq:3.2}.

If $h<0$, these partial sums tend to zero. On the other hand, by
choosing an eigenvector of $L(0)$ in $M(0)$ and a suitable vector
in $M'(0)$, we obtain a sum of squared norms with a nonzero vacuum
term. This proves that $h=0$. We next choose a vector in $M(0)$
generating a Jordan block of size $k+1$ and put $b=-\log(1-x)$.
The estimate for the partial sums gives an upper bound of order
$b^k$ for the product as $x$ increases to one. For a suitable choice
of the vector in $M'(0)$, the vacuum term alone is a polynomial
in $b$ of degree $2k$ with positive leading coefficient. Thus $k=0$. The $L(1)$-commutator formula then shows
that zero is the only eigenvalue with real part zero and that its
eigenspace is one dimensional.

We next discuss Proposition~\ref{thm:1.4}. For related results under
additional assumptions see \cite{SZ,SY}. Suppose that $[\omega]$ is
algebraic and $V/C_2(V)$ is infinite dimensional. Set $u_0=\omega$
and $u_{j+1}=(u_j)_{-1}u_j$. After a change of variable the images
of the $u_j$ in $A(V)$ belong to the finite dimensional subalgebra
generated by $[\omega]$.

Using the nonzero homogeneous subspaces of $V/C_2(V)$ of arbitrarily
large weights, we construct linear functionals $\ell_\beta$ on $V$
such that $\ell_\beta(a\diamond b)\to0$ as $\beta\to0$, where
$\diamond$ is the circle product in the new variable. Thus for
$a_j=\ell_\beta(u_j)$ we have
\[
 a_l=\sum_{j<l}c_ja_j+o(1)
\]
for some fixed $l\ge1$ and $c_j$. On the other hand, unitarity gives
$|a_{j+1}|\ge |a_j|^2-o(1)$ for $0\le j<l$. These two relations are
incompatible since $a_0$ can be made arbitrarily large.

The $\ell_\beta$ are defined in terms of weighted traces of zero
modes on $V$. To estimate these traces we need the following result.

\begin{proposition}\label{thm:1.5}
If $[\omega]$ is algebraic in $A(V)$, then there is a constant $C_0>0$ such that
\begin{equation}\label{eq:1.1}
  \dim V_n\le2^{C_0\sqrt{n}}\qquad(n\ge1).
\end{equation}
\end{proposition}
If $V$ is strongly finitely generated, \eqref{eq:1.1} follows by
counting monomials. In general we use the permutation twisted
$V\otimes V$-module associated to $V$ and the transposition
\cite{BDM}. Its underlying vector space is $V$. The matrix
coefficient of $a\otimes b$ on the lowest weight space is a
pairing of two vectors of $V$ after a change of variable. Summing
the squared absolute values of these pairings over orthonormal
bases of the homogeneous subspaces gives the series $S(y)$ of
Section~\ref{sec:9}. We use positivity to estimate $S(y)$ and a
formal power series identity to relate $S(y)$ to the graded
dimension of $V$. In particular, we do not assume convergence of
the graded dimension. See also \cite[Section~7]{OA} for the use
of permutation twisted modules in the strongly rational case.

Finally, let $V$ be rational and $M$ an irreducible $V$-module.
We use an intertwining operator of type $\binom{V}{M\,M'}$, where
$M'$ is the contragredient module of $M$. Fixing a nonzero vector
in $M'(0)$ and using the Hermitian form on $V$, we obtain a
positive semidefinite Hermitian form on $M$ by a limiting process.
To show that this form is nonzero we consider $M$ and
$\overline{M'}$ simultaneously. The duality identity gives a nonzero
off-diagonal entry of a positive semidefinite matrix of order two.
It follows that both diagonal entries are positive. Invariance of
the form and irreducibility of $M$ then imply that the form is
positive definite.

This paper is organized as follows. We recall some basic results
in Section~\ref{sec:2} and prove Proposition~\ref{thm:1.3} in
Section~\ref{sec:3}. The criterion for the transcendence of
$[\omega]$ is given in Section~\ref{sec:4}. Using the estimates for
vertex operators in Section~\ref{sec:5}, we prove
Proposition~\ref{thm:1.4} under the assumption \eqref{eq:1.1} in
Sections~\ref{sec:6} and~\ref{sec:7}. Sections~\ref{sec:8}--\ref{sec:10}
are devoted to the proof of Proposition~\ref{thm:1.5}, completing
the proof of Theorem~\ref{thm:1.1}. Theorem~\ref{thm:1.2} is proved
in Section~\ref{sec:11}.
% ----------------------------------------------------------------------
\section{Preliminaries}\label{sec:2}
In this section we recall the definitions and results on $V$-modules
and $A(V)$-bimodules which will be used later. We follow the notation
of \cite{DR1,DR2}. In particular, we distinguish the degree of a
mode on a module from its index in a vertex operator.

Let $\mathbb Z_+$ be the set of nonnegative integers and let
$(M,Y_M)$ be a weak $V$-module. We write
\[
  Y_M(v,z)=\sum_{n\in\mathbb{Z}}v_nz^{-n-1},\qquad Y_M(\omega,z)=\sum_{n\in\mathbb{Z}}L(n)z^{-n-2}.
\]
An admissible $V$-module is a weak $V$-module $M=\bigoplus_{n\in\mathbb{Z}_{+}}M(n)$ such that for homogeneous $v\in V$,
\[
  v_mM(n)\subset M(n+\operatorname{wt}v-m-1).
\]
We understand that $M(n)=0$ for $n<0$. An ordinary $V$-module
$M=\bigoplus_{\lambda\in\mathbb C}M_\lambda$ is a weak $V$-module
such that $M_\lambda$ is the eigenspace of $L(0)$ with eigenvalue
$\lambda$, $\dim M_\lambda<\infty$ and $M_{\lambda+n}=0$ for
$n\in\mathbb Z$ sufficiently small. If $M$ is irreducible of
conformal weight $\lambda$, we take $M(n)=M_{\lambda+n}$ with
$M(0)\ne0$. Replacing $M_\lambda$ by the generalized eigenspace
$M_{[\lambda]}$ in the definition of an ordinary module gives the
notion of a grading-restricted generalized module.

Let $M'$ be the contragredient module. For the natural pairing between the restricted dual and
$M$ we have
\begin{equation}\label{eq:2.1}
  \langle Y_{M'}(v,z)f,w\rangle=\langle f,Y_M(e^{zL(1)}(-z^{-2})^{L(0)}v,z^{-1})w\rangle.
\end{equation}
We call $V$ rational if every admissible $V$-module is completely reducible, and regular if every weak
$V$-module is a direct sum of irreducible ordinary $V$-modules. Set
\[
  C_2(V)=\operatorname{span}_{\mathbb{C}}\{u_{-2}v\mid u,v\in V\},\qquad R_V=V/C_2(V).
\]
Then $V$ is $C_2$-cofinite if $\dim R_V<\infty$.

\subsection{The associative algebra and its bimodules}\label{sec:2.1}
Let $M$ be an admissible $V$-module. Recall that for $u\in V_d$
and $w\in M$ we have the following two products
\[
  u\circ w=\operatorname{Res}_z Y_M(u,z)w\frac{(1+z)^d}{z^2},\qquad u\ast w=\operatorname{Res}_z Y_M(u,z)w\frac{(1+z)^d}{z},
\]
and extend linearly. Let $O(M)$ be spanned by the $u\circ w$ and $A(M)=M/O(M)$. When $M=V$
these are $O_0(V)$ and $A_0(V)$ in the notation of \cite{DLM2}. The algebra $A(V)$ has identity $[\mathbf{1}]$ and $[\omega]$
is central. Moreover, on
\[
  \Omega(M)=\{w\in M\mid u_mw=0\text{ if }m>\operatorname{wt} u-1\}
\]
the element $[u]$ acts as $o(u)=u_{\operatorname{wt} u-1}$ \cite{Z,DLM2}. In particular, $M(0)$ is an $A(V)$-module for
admissible $M$.

For admissible $M$, $A(M)$ is an $A(V)$-bimodule with left action induced by $u\ast w$ and right action
induced by
\[
  w\ast u=\operatorname{Res}_z Y_M(u,z)w\frac{(1+z)^{d-1}}{z}
\]
by \cite{FZ} and \cite[Theorem 3.5]{DR1}. We point out that
$L(0)$ need not be semisimple on $M$. This is the reason for using
the above definition of $O(M)$. In particular, on taking $u=\omega$
and subtracting the two residues we obtain
\[
  \omega\ast w-w\ast\omega=(L(-1)+L(0))w.
\]
We will use both actions of $[\omega]$ in Section~\ref{sec:3}.

In the notation for intertwining operators in \cite[Section 4]{DR1}, the component of $Y_M(u,z)$ from
$M(s)$ to $M(t)$ is determined by
\[
  o^Y_{t,s}(u)=u_{\operatorname{wt} u-1-t+s}\big|_{M(s)}.
\]
It is convenient to set $o_m(u)=u_{\operatorname{wt}u-1-m}$ and
extend $o_m$ linearly to $V$. Thus $o_m(u)$ maps $M(s)$ to $M(s+m)$
and $o_{t-s}(u)|_{M(s)}=o^Y_{t,s}(u)$. In particular,
$o_0(u)=o(u)$ and $o_m(\omega)=L(-m)$.

\subsection{Unitarity}\label{sec:2.2}
Write $(\cdot,\cdot)$ for the invariant positive definite Hermitian form on $V$, linear in
the first variable, and $\phi$ for the antilinear involution. Normalize $(\mathbf{1},\mathbf{1})=1$. Put $H=L(0)$ and
$T=L(-1)$. Invariance \cite{DL} gives
\begin{equation}\label{eq:2.2}
  v^{\dagger}=e^{L(1)}(-1)^H\phi v,\qquad o_m(v)^{\ast}=o_{-m}(v^{\dagger}),\qquad L(m)^{\ast}=L(-m).
\end{equation}
For later use we give a proof that $V$ is of CFT type. Let $d$
be the smallest integer such that $V_d\ne0$ and take $0\ne u\in V_d$.
Since $L(1)u=0$, we have
\[
 \Vert Tu\Vert^2=(L(1)Tu,u)=2d\Vert u\Vert^2.
\]
Thus $d\ge0$. As $\mathbf1\in V_0$, we have $d=0$ and $TV_0=0$.
It follows from the $L(-1)$-derivative property that $Y(u,z)$ is
constant for $u\in V_0$. By locality $u_{-1}$ commutes with all the
modes. Choose an eigenvalue of $u_{-1}$ on $V_0$. The corresponding
eigenspace in $V$ is a nonzero ideal and hence is $V$. Applying
$u_{-1}$ to $\mathbf1$ gives $u\in\mathbb C\mathbf1$. Also
$L(1)V_1=0$ as $L(1)$ is the adjoint of $T$.

The invariant bilinear form $B_V(u,v)=(u,\phi v)$ identifies $V$ with $V'$. The involution is antiunitary,
since $\overline{(\phi u,\phi v)}$ is again invariant and normalized, and the corresponding endomorphism of $V$
fixes $\mathbf{1}$. For a module $M$ let $\bar{M}$ be its conjugate module with $u_j\bar{w}=\overline{(\phi u)_jw}$. Then $(\bar{M})'=\overline{M'}$.
Since $(\omega,\omega)=c/2$, we may assume $c>0$, the case $c=0$ giving $V=\mathbb{C}\mathbf{1}$.

Recall that a unitary structure on an ordinary $V$-module $M$ is a positive definite Hermitian
form $(\cdot,\cdot)_M$, linear in the first variable, such that
\begin{equation}\label{eq:2.3}
  \Bigl(Y_M(e^{zL(1)}(-z^{-2})^{L(0)}a,z^{-1})u,v\Bigr)_M=(u,Y_M(\phi a,z)v)_M
\end{equation}
for $a\in V$, $u,v\in M$ \cite[Definition 2.4]{DL}. The identity is coefficientwise, with $z$ fixed by conjugation.

We use $\Pi_n$ for projection onto weight $n$ of $V$ and $P_n=\sum^n_{j=0}\Pi_j$ for projection onto $V_{\le n}$. In
particular $P_nY(v,1)P_n=\sum_{|m|\le n}P_no_m(v)P_n$ is a finite matrix. We use the same notation for
other vertex operator algebras.

% ----------------------------------------------------------------------
\section{Regularity of a \texorpdfstring{$C_2$}{C2}-cofinite unitary vertex operator algebra}\label{sec:3}
In this section we assume that $V$ is $C_2$-cofinite. Our purpose
is to prove Proposition~\ref{thm:1.3}. As $A(V)$ is finite
dimensional and $[\omega]$ is in the center of $A(V)$, we have
\[
                    A(V)=\bigoplus_\lambda B_\lambda
\]
where $B_\lambda$ is the generalized eigenspace of left multiplication
by $[\omega]$ with eigenvalue $\lambda$. Each $B_\lambda$ is a
two-sided ideal of $A(V)$. By \cite{Z,DLM2} the eigenvalues are
precisely the conformal weights of the irreducible $V$-modules.
The main result in this section is the following.

\begin{theorem}\label{thm:3.1}
If $B_{\lambda}\ne0$ and $\operatorname{Re}\lambda\le0$, then $\lambda=0$. Moreover $B_0$ is one-dimensional and affords
the $A(V)$-module $V_0$.
\end{theorem}

We first show how Proposition~\ref{thm:1.3} follows from the theorem.

\begin{proof}[Proof of Proposition~\ref{thm:1.3} assuming Theorem~\ref{thm:3.1}]
As $V$ is simple, self-contragredient, $C_2$-cofinite and of CFT
type, the category of grading-restricted generalized $V$-modules is
a factorizable finite tensor category by \cite[Theorem 4.5]{Mc4}.
Let $\pi:P\longrightarrow V$ be the projective cover of $V$ in this
category. By \cite[Proposition 4.5]{ENO} the category is unimodular.
Since the socle of the projective cover of the unit is the
distinguished invertible object \cite[Lemma 5.5]{Sh}, we have an
imbedding $\iota:V\longrightarrow P$.

We claim that $\dim P_{[0]}=1$. In fact, $P$ has finite length.
Applying Theorem~\ref{thm:3.1} to its composition factors we see
that all the weights of $P$ have nonnegative real parts. Choose
$w\in P_{[0]}$ such that $\pi(w)=\mathbf1$. The submodule generated
by $w$ maps onto $V$ and hence is $P$ by the definition of a
projective cover. In a product of modes acting on $w$, move the
modes of negative degree to the right by the commutator formula.
The commutator terms have fewer factors. Since modes of negative
degree annihilate $P_{[0]}$, induction on the number of factors
shows that the terms of total degree zero are spanned by products
of zero modes acting on $w$. Thus
\[
                 P_{[0]}=A(V)w=B_0w.
\]
The last equality follows as $[\omega]$ acts nilpotently on
$P_{[0]}$ and invertibly on each $B_\lambda$ with $\lambda\ne0$.
The claim follows from Theorem~\ref{thm:3.1}.

In particular, $\iota(\mathbf1)$ is a nonzero multiple of $w$.
It follows that $\pi\iota$ is a nonzero endomorphism of $V$.
So $\pi$ splits and $V$ is projective. For any object $X$,
rigidity gives
\[
 \operatorname{Hom}(X,-)\simeq
 \operatorname{Hom}(V,-\boxtimes X^\ast)
\]
with the corresponding dual $X^\ast$. Since tensoring is exact,
every object is projective. This proves complete reducibility in
the category. By \cite[Proposition 2.11]{Mc2} every cyclic weak
$V$-module is grading restricted. As a weak module is the sum of
its cyclic submodules, it is a direct sum of irreducible ordinary
$V$-modules. This proves regularity. The assertion on the conformal
weights now follows from Zhu's correspondence, Theorem~\ref{thm:3.1}
and \cite[Corollary 5.10]{Mi}.
\end{proof}

We now turn to the proof of Theorem~\ref{thm:3.1}. Let $p(X)$ be
the monic minimal polynomial of $[\omega]$ in $A(V)$ and set
\[
             h=\min\{\operatorname{Re}\mu\mid p(\mu)=0\}.
\]
Clearly $h\le0$ as $[\omega]$ acts as zero on $V_0$. Choose a root
$\lambda$ with $\operatorname{Re}\lambda=h$ of largest multiplicity
among such roots and denote its multiplicity by $k+1$. We will
first prove $h=k=0$ and then determine $B_\lambda$ for each root
with real part zero.

For this purpose we regard $B_\lambda$ as a left $A(V)$-module.
The advantage of using $B_\lambda$ is that the nilpotency index of
$[\omega]-\lambda[\mathbf1]$ on this module is exactly $k+1$.

By \cite[Theorem 4.1]{DLM2} with $n=0$, there is an admissible module $M=\bigoplus_{n\ge0}M(n)$ generated
by $M(0)=B_{\lambda}$ with the left regular action. Thus $M$ is finitely generated. By $C_2$-cofiniteness, $M$
is grading restricted and of finite length, and the same is true of its contragredient and conjugate
modules \cite{Hu,Mc2}. All these modules are $C_1$-cofinite \cite[Proposition 2.9 and Section 4]{Hu}. In
particular, the quotient of each by the span of $a_{-1}v$ for $\operatorname{wt}a>0$ is finite dimensional. On
$M(n)=M_{[\lambda+n]}$ write $H=\lambda+n+N$. The nilpotent part $N$ commutes with the modes and
$N^{k+1}=0$ on $M$ since $M$ is generated by $M(0)$. Moreover
$N^kM(0)\ne0$. We use the same letter $N$ for the corresponding
nilpotent operators on the other modules.

\subsection{A product of intertwining operators}\label{sec:3.1}
We would like to use the positive definite Hermitian form on $V$
although there is no such form given on $M$. The contragredient
module $M'$ enables us to do this. We first construct an
intertwining operator with inputs in $M,M'$ and values in the
completion of $V$. We then pair its homogeneous components using
the form on $V$. In order to apply the Jacobi identity, we allow
the four vectors in the resulting matrix coefficient to vary
independently.

Let $C_M$ be the creation intertwining operator
given by $C_M(v,z)a=e^{zT}Y_M(a,-z)v$. Put $J=H-\lambda-N$ on $M$. We use the intertwining
operator $I_M$ of type $\binom{V}{MM'}$ determined by
\begin{equation}\label{eq:3.1}
  B_V(I_M(v,z)y,a)=\langle y,C_M(e^{zL(1)}(-1)^Jz^{-2H}v,z^{-1})a\rangle.
\end{equation}
Indeed $A_0(C_M)$ of \cite[Proposition 3.46]{HLZ2} has the factor $e^{\pi iH}$. Precomposing on $M$ with the module
automorphism $e^{-\pi i(\lambda+N)}$ gives \eqref{eq:3.1}. Specialization at one for a single intertwining operator
means taking each output component with $\log1=0$.

Put $s=1-x$ and $\partial=x(1-x)\mathrm{d}/\mathrm{d}x$. For $u\in\bar{M},v\in M,y\in M',t\in(\bar{M})'$ put
\begin{equation}\label{eq:3.2}
  F(t,u,v,y)=\sum_{n\ge0}x^n\langle t,C_{\bar{M}}(s^{H-\bar{\lambda}}u,1)\Pi_nI_M(s^{H-\lambda}v,1)y\rangle\in\mathbb{C}[[x]],
\end{equation}
where $V$ is the intermediate module. On level $j$ the powers of $s$ have the form $s^j\sum^k_{i=0}N^i(\log s)^i/i!$,
using the formal series $\log s=-\sum_{l\ge1}x^l/l$. The factors involving $s$ serve two purposes. They make
the coefficients in the reduction below polynomials in $x$. On the lowest homogeneous subspaces
they retain precisely $s^N$, which will detect the multiplicity $k+1$. Let $\mathcal{L}$ be the $\mathbb{C}[x]$-span of all
the series \eqref{eq:3.2}. Use $H_u,T_v$, and similar subscripts for operations on the indicated input.

\begin{proposition}\label{thm:3.2}
The $\mathbb{C}[x]$-module $\mathcal{L}$ is finite free and stable under $\partial$. The endomorphism $D$
induced by $\partial$ on $\mathcal{L}/s\mathcal{L}$ satisfies $p(2h-D)=0$.
\end{proposition}

There are two assertions in the proposition. Finite generation gives
a system of differential equations for a finite number of matrix
coefficients. The second assertion relates this system at $x=1$
to the original action of $[\omega]$. It is this relation which
will give the estimate in Lemma~\ref{thm:3.3}.

\begin{proof}
By the $H$-conjugation property, the product in \eqref{eq:3.2} is the expansion of
\[
  \langle t,C_{\bar{M}}(s^{H-\bar{\lambda}}u,1)I_M(x^Hs^{H-\lambda}v,x)x^Hy\rangle.
\]
Indeed, the $H$-conjugation formula gives
\[
 I_M(x^Hw,x)x^Hy=x^HI_M(w,1)y.
\]
On projecting onto $V_n$ the right hand side is $x^n\Pi_nI_M(w,1)y$.
Thus all powers of $\log x$ cancel. We may take $w=s^{H-\lambda}v$
since this is a finite sum of vectors with coefficients in
$\mathbb C[[x]]$. Using $\lambda+\bar\lambda=2h$ and the
$L(-1)$-derivative property we get
\begin{equation}\label{eq:3.3}
  \partial F=F\circ\bigl(s(H_v+H_y)-x(H_u+H_v-2h)+T_v\bigr).
\end{equation}
For the last term use $xsTx^Hs^{H-\lambda}=x^Hs^{H-\lambda}T$. Hence $\partial\mathcal{L}\subset\mathcal{L}$. Since $\partial s=-xs$, it also preserves
$s\mathcal{L}$.

\proofstep{Finite generation}
Take $a\in V_d$ with $d>0$ and $L(1)a=0$. In moving a field from one
input to the others we may restrict to these $a$, since $V_d=TV_{d-1}\oplus(\ker L(1)\cap V_d)$ by adjunction and
$(Ta)_{-m}=ma_{-m-1}$. For a rational function $f(z)$ over $\mathbb{C}(x)$ with poles only at $1,x,0,\infty$, denote
its coefficients in $z-p$ by $f_{p,j}$ for $p=1,x,0$, and in $z$ at infinity by $f_{\infty,j}$. The Jacobi identity for
the two intertwining operators gives
\begin{equation}\label{eq:3.4}
  \begin{aligned}
    &\sum_{p=1,x,0}\sum_j f_{p,j}\lambda^{j+1-d}_p F\circ(a_j)_p \\
    &\qquad =(-1)^d\sum_j f_{\infty,j}F\circ(a_{2d-2-j})_{\infty},\qquad(\lambda_1,\lambda_x,\lambda_0)=(s,xs,x).
  \end{aligned}
\end{equation}
Here $(a_j)_p$ acts on the entry at $p$. The entries at
$\infty,1,x,0$ are $t,u,v,y$, respectively.

We give the details of \eqref{eq:3.4}. For an intertwining operator
$\mathcal Y$ at $p$, the Jacobi identity gives
\[
 \begin{aligned}
 &\operatorname{Res}_z\bigl(f_{>}(z)Y(a,z)\mathcal Y(b,p)
       -f_{<}(z)\mathcal Y(b,p)Y(a,z)\bigr)\\
 &\qquad=\operatorname{Res}_w f(p+w)\mathcal Y(Y(a,w)b,p)
       =\sum_j f_{p,j}\mathcal Y(a_jb,p).
 \end{aligned}
\]
Here the two vertex operators act on the target and the second
input module, respectively. In $f_{>}$ and $f_{<}$ we expand the
factors $(z-p)^i$ in powers of $p/z$ and $z/p$, respectively.
The other factors are expanded in the same way on the two sides
of $p$. The formula follows first for $(z-p)^iz^k$ by taking
residues in the Jacobi identity and then by linearity and expansion.

Apply this formula first to $C_{\bar M}$ at $1$ and then to $I_M$
at $x$. In both calculations the expansion between the two
operators is in powers of $z$ and $x/z$. Thus the two middle
terms cancel. These operations are well defined coefficientwise.
Indeed, after the above $H$-conjugation, a term containing
$\Pi_n I_M$ has a factor $x^n$. For a fixed power of $x$ only
finitely many $n$ and powers of $x/z$ occur, since the coefficients
of $f$ have only finite order poles at $x=0$. For these $n$ the
remaining positive powers of $z$ in the residue are bounded by
truncation on $V_n$.

The residue at zero acts on $x^Hy$. At the three finite points
we use $[H,a_j]=(d-j-1)a_j$, so that
\[
 a_j\lambda_p^{H-\mu}=\lambda_p^{j+1-d}\lambda_p^{H-\mu}a_j
\]
for any scalar $\mu$. This gives the three factors in
\eqref{eq:3.4}. At infinity we transpose $a_j$ by \eqref{eq:2.1}
and obtain $(-1)^da_{2d-2-j}$ since $L(1)a=0$. For arbitrary
$a\in V_d$ the same argument replaces this transpose by
\[
 (-1)^d\sum_{b\ge0}\frac{1}{b!}(L(1)^ba)_{2d-2-j-b}.
\]
All four sums of local modes are finite on the given inputs.

Let $m\ge1$ and $l=m+d-1$. To remove $a_{-m}$ at each of the four points take the corresponding
function in the following table.
\[
  \begin{array}{c|l}
  p & f(z) \\ \hline
  1 & s^l(z-1)^{-m}z^{d-1} \\
  x & (xs)^l(z-x)^{-m} \\
  0 & (-1)^{d-1}x^lz^{-m}(z-1)^{d-1} \\
  \infty & (-1)^dz^{d-1+m}(z-1)^{d-1}
  \end{array}
\]
In each row the coefficient to be removed is one. All other terms have smaller total level, since
their local indices are larger than $-m$. All coefficients are polynomials in $x$. For example at $x$
in the first row, taking $i$ derivatives from $z^{d-1}$ and $j-i$ from $(z-1)^{-m}$ contributes a constant
times $x^{j-i}s^i$ after multiplication by $(xs)^{j+1-d}$. In the third row the same calculation interchanges
the roles of $x,s$. In the second row the powers of $s^{-1},x^{-1}$ from expanding at $1,0$ are cancelled by
$s^l,x^l$, respectively. In the last row the zeros at $0,1$ have orders at least $d-1$, which also supplies
the needed factors when expanding at $x$. The other expansions follow
directly from the table.

To finish the induction, choose in each of the four modules a finite
set of homogeneous representatives for its quotient by $C_1$.
A vector of level larger than all these levels is a sum of vectors
$a_{-1}w$ with $\operatorname{wt}a>0$. On writing $a$ as a sum of
$T^i b$ with $L(1)b=0$, the derivative property gives
$(T^i b)_{-1}=i!\,b_{-i-1}$. The preceding calculation reduces
each of the resulting products to products of smaller total level.
Thus finitely many levels suffice. Each level is finite dimensional,
so $\mathcal L$ is finitely generated over $\mathbb C[x]$. It is
torsion free as a submodule of $\mathbb C[[x]]$ and hence is free.

\proofstep{The action of $[\omega]$ at $x=1$}
Put $w=(z-x)/s$ and take $f(z)=s^{d-1}g(w)$ in \eqref{eq:3.4},
where $g\in\mathbb C[w,w^{-1},(w-1)^{-1}]$ has degree at infinity
at most $d-2$. We use the formula for arbitrary $a\in V_d$.
As $w-1=(z-1)/s$, we have
\[
 f_{1,j}=s^{d-1-j}g_{1,j},\qquad f_{x,j}=s^{d-1-j}g_{0,j}.
\]
Thus the coefficients of the local modes at $1$ and $x$ in
\eqref{eq:3.4} are $g_{1,j}$ and $x^{j+1-d}g_{0,j}$, respectively.

To consider the other two points it suffices by partial fractions
to take $g(w)=w^i(w-1)^k$ with $i+k\le d-2$. Then
\[
 f(z)=s^{d-1-i-k}(z-x)^i(z-1)^k.
\]
Since $d-1-i-k\ge1$, the coefficients at zero and infinity belong
to $s\mathbb C[x,x^{-1}]$. The same is true after multiplication
by $x^{j+1-d}$ at zero. Only finitely many of these coefficients
occur for fixed $t,u,v,y$. Multiplying the identity by a sufficiently
large power of $x$ therefore gives an equality in $\mathcal L$.
Modulo $s\mathcal L$ the terms at zero and infinity vanish and
multiplication by $x=1-s$ is the identity. Fix $t,y$ and denote
the class of $F(t,u,v,y)$ by $\Psi(u,v)$. We obtain
\begin{equation}\label{eq:3.5}
  \sum_j g_{1,j}\Psi(a_ju,v)+\sum_j g_{0,j}\Psi(u,a_jv)=0.
\end{equation}
This calculation takes place in a quotient of a $\mathbb{C}[x]$-module. It requires no specialization of $F$ at
$x=1$.

We identify the two actions of $A(V)$ in \eqref{eq:3.5}, cf. the contracted tensor product in \cite{Liu}. Since $M$
is generated by $M(0)$, it is spanned by products of modes of positive degree applied to $M(0)$. This
follows by commuting modes of negative degree to the right and using the zero modes on $M(0)$.
Taking $g=w^i$ for $i\le d-2$ in \eqref{eq:3.5} moves $a_i$ from $v$ to $u$. Hence it suffices to take $v\in M(0)$.

For such $v$ the choices $g=w^d/(w-1)^2$ and $g=w^{d-1}/(w-1)$ give, respectively,
\[
  \Psi(a\circ u,v)=0,\qquad\Psi(u\ast a,v)=\Psi(u,o(a)v).
\]
Indeed the expansions at zero begin with $w^d$ and $-w^{d-1}$, and $a_jv=0$ for $j\ge d$. Thus $\Psi$ induces
a map
\[
  A(\bar{M})\otimes_{A(V)}M(0)\longrightarrow\mathcal{L}/s\mathcal{L}.
\]
Note that in forming this tensor product we have used the right
action of $A(V)$ on $A(\bar M)$. We still have the left action of
$A(V)$ on the first factor.

The images of these maps as $t,y$ vary span the quotient. For $a=\omega$ and $g=1$ we get $\Psi(u,Tv)= -\Psi(Tu,v)$.
Using \eqref{eq:3.3} and the two actions in Section~\ref{sec:2} we now have
\[
  \begin{aligned}
    (2h-D)\Psi(u,v)&=\Psi(Hu,v)+\Psi(u,Hv)-\Psi(u,Tv) \\
    &=\Psi((H+T)u+u\ast\omega,v)=\Psi(\omega\ast u,v).
  \end{aligned}
\]
Left multiplication by $[\omega]$ on $A(\bar{M})$ is annihilated by $p$. This proves the proposition.
\end{proof}

\subsection{An estimate for the partial sums}\label{sec:3.2}
For $F=\sum_{j\ge0}f_jx^j\in\mathcal L$ set
$S_n(F)=\sum_{j=0}^n f_j$ and $\ell_n=1+\sum_{i=1}^n1/i$.
We consider the partial sums since their generating function
$F/(1-x)$ occurs in the differential equation
$x\,dF/dx=(\partial F)/(1-x)$.

\begin{lemma}\label{thm:3.3}
For each $F\in\mathcal{L}$ there is a constant $C_F$ such that
\[
  |S_n(F)|\le
  \begin{cases}
   C_F(1+n)^{-a} & h<0,\ \text{for some rational }a>0,\\
   C_F\ell_n^k & h=0.
  \end{cases}
\]
\end{lemma}

\begin{proof}
Let $F$ be the column whose entries form a free basis of
$\mathcal L$. By Proposition~\ref{thm:3.2} we can write
$\partial F=A(x)F$ with $A(x)=\sum_{i=0}^dA_ix^i$. Put $A=A(1)$.
Then $A$ represents $D$ up to transposition and $p(2h-A)=0$.
Thus each eigenvalue of $A$ is of the form $2h-\mu$ with $p(\mu)=0$
and has real part at most $h$. Write $S_n=S_n(F)$, with $S_n=0$
for $n<0$. Comparing the coefficients of $x^n$ in
$x\,dF/dx=A(x)F/(1-x)$ gives
\begin{equation}\label{eq:3.6}
  n(S_n-S_{n-1})=\sum^d_{i=0}A_iS_{n-i}.
\end{equation}
For large $n$ move $A_0(S_n-S_{n-1})$ to the left. Since $\Vert(n-A_0)^{-1}\Vert\le2/n$ for $n\ge2\Vert A_0\Vert+1$, this
bounds $\Vert S_n-S_{n-1}\Vert$ by $(C/n)\max_{1\le i\le d+1}\Vert S_{n-i}\Vert$. Using it again for the differences from $S_{n-1}$ on
the right of \eqref{eq:3.6} gives
\begin{equation}\label{eq:3.7}
  S_n=(1+A/n)S_{n-1}+R_n,\qquad \Vert R_n\Vert\le\frac{C}{n^2}\max_{1\le i\le 2d+2}\Vert S_{n-i}\Vert.
\end{equation}

In a scaled Jordan basis we may take $\Vert1+A/n\Vert\le1+(h+\eta)/n$ for all large $n$, with any fixed
$\eta>0$. Indeed make the superdiagonals at most $\eta/2$ and use $|1+\mu/n|^2=1+2\operatorname{Re}\mu/n+|\mu|^2/n^2$. If
$h<0$ choose $\eta=-h/2$ and $0<a<-h/2$ rational. Induction in \eqref{eq:3.7} gives $\Vert S_n\Vert\le C'(1+n)^{-a}$.
Indeed after division by $C'(1+n)^{-a}$ the bound at the next step is $1+(h/2+a)/n+O(n^{-2})$, which
is at most one for large $n$. This binomial estimate also follows by raising to a fixed integer power.
Enlarge $C'$ for the initial steps.

For $h=0$ take $\eta=1/4$. The same induction gives $\Vert S_n\Vert\le C'(1+n)^{1/2}$, so $\Vert R_n\Vert\le C''n^{-3/2}$.
For $n\ge m$ sufficiently large,
\[
  \left\Vert\prod^n_{i=m}(1+A/i)\right\Vert\le C\ell^k_n.
\]
On blocks with strictly negative real part each factor has norm at most one in a suitable fixed
basis. On a block $it+Q$ with $t\in\mathbb{R}$, $Q^{k+1}=0$ by Proposition~\ref{thm:3.2} and the choice of $\lambda$. The squared
modulus of the product of the scalars $1+it/j$ is at most $\prod^n_{j=m}(1+t^2/j^2)\le\exp(t^2\sum_{j\ge1}j^{-2})$.
After removing the scalar factors we are left with the product of
$1+Q/(j+it)$. The coefficient of $Q^i$ in this product has modulus
at most $\ell_n^i/i!$ and $Q^{k+1}=0$. This proves the product
estimate. Iterating \eqref{eq:3.7} from a fixed sufficiently large
$m$ now gives
\[
 \Vert S_n\Vert\le C\ell_n^k
 \left(\Vert S_{m-1}\Vert+\sum_{j=m}^n\Vert R_j\Vert\right)
 \le C'\ell_n^k
\]
as $\sum_{j\ge m}j^{-3/2}<\infty$. Finally, multiplication by $x^i$
replaces $S_n$ by $S_{n-i}$. This proves the result for every
element of $\mathcal L$.
\end{proof}

\subsection{The action on the lowest homogeneous subspace}\label{sec:3.3}
We can now make the special choice of the four vectors mentioned
at the beginning of Section~\ref{sec:3.1}. This is where the
unitarity of $V$ enters the proof of Theorem~\ref{thm:3.1}.

For $v\in M(0),y\in M'(0)$ put $u=\bar{v}$
and $a_n(v,y)=\Pi_nI_M(v,1)y$. By \eqref{eq:3.1} and $L(1)v=0$ we have the formal identity
\begin{equation}\label{eq:3.8}
  F(\bar{y},u,v,y)=\sum_{n\ge0}x^n\Vert a_n(s^Nv,y)\Vert^2,\qquad a_0(v,y)=y(v)\mathbf{1}.
\end{equation}
In a squared norm of a polynomial, conjugation fixes $\log s$. In fact for $a\in V_n$, conjugating
$B_V(I_M(v,1)y,\phi a)$ gives $\bar{y}(C_{\bar{M}}(\bar{v},1)a)$. This proves \eqref{eq:3.8} coefficientwise.

\begin{proposition}\label{thm:3.4}
We have $h=0$ and $k=0$.
\end{proposition}

\begin{proof}
If $h<0$ take a nonzero $v\in M(0)$ with $Nv=0$ and $y(v)\ne0$. Every partial sum in \eqref{eq:3.8} is
at least $|y(v)|^2$, contrary to Lemma~\ref{thm:3.3}. Thus $h=0$.

Suppose that $k>0$. Choose $v\in M(0)$ and $y\in M'(0)$ with
$y(N^kv)\ne0$. We cannot apply the preceding argument directly,
since the expansion of $s^N$ may introduce negative coefficients.
Instead we will use the positivity of each squared norm for real
$0<x<1$. We first justify the convergence in \eqref{eq:3.8}.
In \eqref{eq:3.2} replace $u,v$ in the lowest homogeneous
subspaces by $s^{-N}u,s^{-N}v$, respectively. This cancels the
two factors $s^N$. Since $N^{k+1}=0$, the resulting series is
a finite sum of terms $(\log s)^iF_i$ with $F_i\in\mathcal L$.
By Lemma~\ref{thm:3.3} the coefficients of each $F_i$ have at
most polynomial growth, as they are differences of consecutive
partial sums. The coefficients of $\log(1-x)$ are bounded.
A finite product of series of polynomial growth again has
coefficients of polynomial growth by convolution.

Taking $u=\bar v$, $t=\bar y$ and then replacing $v$ by $N^iv$
in this argument shows that $\Vert a_n(N^iv,y)\Vert^2$ has at
most polynomial growth in $n$ for $0\le i\le k$. By the
Cauchy--Schwarz inequality the same is true of the mixed inner
products. We can therefore expand the finite sum
$s^Nv=\sum_{i=0}^k(\log s)^iN^iv/i!$ inside \eqref{eq:3.8}
and evaluate the identity for $0<x<1$ with absolute convergence.

Put $b=-\log(1-x)$. The term of degree zero in the sum of squares gives
\begin{equation}\label{eq:3.9}
  \big|y(e^{-bN}v)\big|^2\le F(\bar{y},\bar{v},v,y)=(1-x)\sum_{n\ge0}S_n(F)x^n\le C(1+b)^k.
\end{equation}
For the last inequality, use Lemma~\ref{thm:3.3} and
\[
  \ell_n\le2+\log(n+1)\le2+b+(1-x)(n+1),\qquad(1-x)^{k+1}\sum_{n\ge0}(n+1)^kx^n\le k!.
\]
The second estimate follows from $(n+1)^k\le k!\binom{n+k}{k}$. The left side of \eqref{eq:3.9} is a polynomial in
$b$ of degree $2k$ with positive leading coefficient $|y(N^kv)/k!|^2$. Letting $x$ increase to one gives a
contradiction.
\end{proof}

\begin{proof}[Proof of Theorem~\ref{thm:3.1}]
Now $h=k=0$. Thus every root with real part zero is simple and can
serve as $\lambda$ in the preceding argument. For any such root, put $a_n=a_n(v,y)$. Lemma~\ref{thm:3.3} and \eqref{eq:3.8}
give
\begin{equation}\label{eq:3.10}
  \sum^m_{n=0}\Vert a_n\Vert^2\le C_{v,y}\quad \text{for every }m.
\end{equation}
Both inputs of $I_M$ have weight $\lambda$ and are killed by $L(1)$. In the $L(1)$ commutator the term $2\lambda z$
cancels the contribution of $z^{-2\lambda}$ under $z^2\partial_z$ in $I_M(v,z)y=z^{-2\lambda}\sum_{n\ge0}a_nz^n$. Thus
\[
  L(1)a_{n+1}=na_n.
\]
Since $L(1)^{\ast}=T$ and $[L(1),T]=2H$, induction from $L(1)V_1=0$ gives
\[
  \Vert L(1)|_{V_{n+1}}\Vert^2=\Vert T|_{V_n}\Vert^2\le\Vert L(1)|_{V_n}\Vert^2+2n\le n(n+1).
\]
Consequently
\[
  n\Vert a_n\Vert^2\le(n+1)\Vert a_{n+1}\Vert^2\qquad(n>0).
\]
It follows that the sequence $n\Vert a_n\Vert^2$, $n\ge1$, is
nondecreasing. If $a_d\ne0$ for some $d>0$, then
\[
 \sum_{n=d}^m\Vert a_n\Vert^2
 \ge d\Vert a_d\Vert^2\sum_{n=d}^m\frac1n,
\]
contrary to \eqref{eq:3.10}. Thus the only possible nonzero
component of $I_M(v,1)y$ is its vacuum component.

For $a\in V_d$ with $d>0$, \eqref{eq:3.1} now gives
\[
  0=B_V(a_d(v,y),a)=(-1)^dy(o(a)v).
\]
Here $y$ is in the bottom degree, so only the zero mode contributes in $y(e^TY_M(a,-1)v)$. Taking
$a=\omega$ gives $\lambda=0$. Thus every positive-weight state acts trivially on $M(0)=B_0$ by its zero mode.
As $A(V)$ is spanned by $[\mathbf1]$ and the $[a]$ with
$\operatorname{wt}a>0$, its action on $B_0$ is by scalars. On the
other hand, $B_0$ is a unital direct summand of $A(V)$ and its left
regular action is faithful. We conclude that $\dim B_0=1$ and that
$B_0$ affords the same representation as $V_0$.
\end{proof}

This completes the proof of Proposition~\ref{thm:1.3}.

% ----------------------------------------------------------------------
\section{The algebraicity of \texorpdfstring{$[\omega]$}{[omega]} in \texorpdfstring{$A(V)$}{A(V)}}\label{sec:4}
We now study the converse problem. In this and the following
sections we no longer assume that $V$ is $C_2$-cofinite. Set
\[
       A_\omega=\{p([\omega])\mid p(X)\in\mathbb C[X]\}\subset A(V).
\]
Recall that $[\omega]$ is algebraic if and only if $\dim A_\omega$
is finite. We will give a criterion for $A_\omega$ to be infinite
dimensional in terms of the zero modes of vectors of $V$ acting on
$V$ itself.

We explain the difficulty in using the zero modes. On the lowest
homogeneous subspace $M(0)$ of an admissible module $M$ the map
$a\mapsto o(a)$ gives a representation of $A(V)$. In particular,
$o(\omega)$ is zero on $V_0$. In order to make $o(\omega)=L(0)$
large we have to use $V_n$ with $n$ large. But $V_n$ need not be an
$A(V)$-module under the action of the zero modes. We first determine
exactly what happens to the two products defining $A(V)$ on $V_n$.

\subsection{Zero modes of the two products}\label{sec:4.1}
On $M(0)$ we have $o(a\ast b)=o(a)o(b)$ and $o(a\circ b)=0$.
The additional terms in the first identity on $V_n$ have a useful
positivity property when $a$ is replaced by $b^\dagger$.

\begin{lemma}\label{thm:4.1}
For $a,b\in V$ the following identities hold on each $V_n$.
\begin{align}
  o(a\ast b)&=o(a)o(b)+\sum_{m>0}\bigl(o_m(a)o_{-m}(b)+o_m(b)o_{-m}(a)\bigr),\label{eq:4.1}\\
  o(a\circ b)&=\sum_{m>0}m\bigl(o_m(a)o_{-m}(b)-o_m(b)o_{-m}(a)\bigr).\label{eq:4.2}
\end{align}
In particular
\begin{equation}\label{eq:4.3}
  o(a^{\dagger}\ast a)=o(a)^{\ast}o(a)+\sum_{m>0}\bigl(o_{-m}(a)^{\ast}o_{-m}(a)+o_m(a)o_m(a)^{\ast}\bigr).
\end{equation}
\end{lemma}

\begin{proof}
By linearity we can assume that $a\in V_d$ and $b\in V_e$. Set
$r=i-k$ and $s=d+e-r-2$, so that $o(a_rb)=(a_rb)_s$. By the
iterate formula we have
\[
 (a_rb)_s=\sum_{j\ge0}(-1)^j\binom rj
       \bigl(a_{r-j}b_{s+j}-(-1)^r b_{r+s-j}a_j\bigr).
\]
We multiply this equality by $\binom di$ and sum on $i$ from $0$ to
$d$, taking $k=1,2$ respectively. The degrees of the left factors
on the right hand side are $d+k-1-i+j$ and $1-d+j$. Recording
degree $m$ by $x^m$, we see that the coefficients of
$o_m(a)o_{-m}(b)$ and $o_m(b)o_{-m}(a)$ have generating functions
\[
  \begin{aligned}
    &\sum^d_{i=0}\binom{d}{i}x^{d+k-1-i}(1-x)^{i-k}=x^{k-1}(1-x)^{-k}, \\
    &-\sum^d_{i=0}\binom{d}{i}(-1)^{i-k}x^{1-d}(1-x)^{i-k}=(-1)^{k+1}x(1-x)^{-k}.
  \end{aligned}
\]
For $k=1$ these are $1/(1-x)$ and $x/(1-x)$. For $k=2$ they
are $x/(1-x)^2$ and $-x/(1-x)^2$. This gives \eqref{eq:4.1}
and \eqref{eq:4.2}. The sums are finite on each $V_n$ since
$o_{-m}(v)V_n=0$ for $m>n$. Taking $a^\dagger,a$ in
\eqref{eq:4.1} and using \eqref{eq:2.2} proves \eqref{eq:4.3}.
\end{proof}

For example, $\omega^{\dagger}=\omega$ and $\omega\ast\omega=L(-2)\omega+2T\omega+2\omega$. Thus \eqref{eq:4.3} at $a=\omega$ reads
\[
  o(L(-2)\omega)=L(0)^2+2L(0)+2\sum_{m>0}L(-m)L(m).
\]
In particular $o(L(-2)\omega)\ge L(0)^2$ on each $V_n$. The use of $a^{\dagger}$ lets us repeat the argument even when
$L(1)a\ne0$.

\subsection{A change of variable}\label{sec:4.2}
We will use a different description of $O(V)$ when we take traces
in Section~\ref{sec:7}. We give the change of variable explicitly
as the normalization is important in comparing the two formulas
of Lemma~\ref{thm:7.2}.

For a formal power series $f(z)=a_1z+a_2z^2+\cdots$, $a_1\ne0$, denote
the change of variable on $V$ by $\mathcal{U}(f)$. We take $\mathcal{U}(\alpha z)=\alpha^H$ and $\mathcal{U}(z+\eta z^{j+1})=1+\eta L(j)$ modulo
$\eta^2$ for $j>0$. Composition acts in the same order. For later use recall that
\begin{equation}\label{eq:4.4}
  \mathcal{U}(f)Y(a,z)\mathcal{U}(f)^{-1}=Y\bigl(\mathcal{U}(f(z+y)-f(z))a,f(z)\bigr),
\end{equation}
where the coordinate on the right is a series in $y$. The Virasoro commutator formula gives this
equality for an infinitesimal change and hence, by formal differentiation, for the flow of $z^{j+1}\partial_z$. A
dilation followed by these flows gives any prescribed finite number of coefficients of $f$, by matching
them successively. This proves \eqref{eq:4.4} coefficientwise.

Recall Zhu's second vertex operator $Y[a,z]=Y(e^{zH}a,e^z-1)$ \cite{Z,DR2}. Put $\nu=2\pi i$, $f(z)= e^{\nu z}-1$,
$\mathcal{S}=\mathcal{U}(f)$ and
\[
  a\diamond b=\operatorname{Res}_z Y(a,z)b\frac{\nu^2e^{\nu z}}{(e^{\nu z}-1)^2}.
\]
Since $f(z+y)-f(z)=e^{\nu z}f(y)$, \eqref{eq:4.4} gives
$\mathcal S Y(a,z)\mathcal S^{-1}=Y[\mathcal S a,\nu z]$.
To see the effect on the residue, take a homogeneous component
$u$ of $\mathcal S a$ of weight $d$. On putting $w=e^{\nu z}-1$
we have $e^{\nu zd}=(1+w)^d$ and
$\nu^2e^{\nu z}dz/(e^{\nu z}-1)^2=\nu\,dw/w^2$. Thus the
contribution of $u$ is $\nu u\circ(\mathcal S b)$. Summing
over the components gives
\begin{equation}\label{eq:4.5}
  \mathcal{S}(a\diamond b)=\nu(\mathcal{S}a)\circ(\mathcal{S}b).
\end{equation}
As $\mathcal S$ is invertible, $\mathcal S^{-1}O(V)$ is spanned
by the vectors $a\diamond b$. Thus a relation
$\sum_i c_i[\mathcal S v_i]=0$ in $A(V)$ is equivalent to an
equality in $V$ of the form
\[
              \sum_i c_iv_i=\sum_j a^j\diamond b^j
\]
with finitely many summands. It is this last equality to which we
will apply the functionals defined below.

\subsection{A criterion for the transcendence of \texorpdfstring{$[\omega]$}{[omega]}}\label{sec:4.3}
Let $w_1,\ldots,w_s$ be orthonormal homogeneous vectors in $V$ and
let $p_i\ge0$ with $\sum_i p_i=1$. For a linear operator $X$ on
$V$ set
\[
                   \tau(X)=\sum_{i=1}^s p_i(Xw_i,w_i).
\]
In particular $\tau(X^\ast X)\ge|\tau(X)|^2$ whenever the adjoint
is defined. For $\beta>0$ set
\[
  \ell_{\beta}(a)=\beta^{\operatorname{wt}a}\tau(o(a))
\]
for homogeneous $a$, and extend linearly to $V$. The average may depend on $\beta$.

\begin{proposition}\label{thm:4.2}
Suppose that for arbitrarily large $K$ there is a sequence $\beta\downarrow0$ and a choice of
$\tau$ for each $\beta$ satisfying the following conditions.
\begin{enumerate}[label=(\roman*)]
  \item For $a\in V$, $|\ell_{\beta}(a)|\le C_{a,K}$, and $\ell_{\beta}(\omega)\ge K/3$.
  \item For $a,b\in V$, $\ell_{\beta}(a\diamond b)\longrightarrow0$.
\end{enumerate}
Then $[\omega]$ is transcendental in $A(V)$.
\end{proposition}

\begin{proof}
Let $u_0=\omega$, $u_{j+1}=(u_j)_{-1}u_j$ and $d_j=2^{j+1}$.
Then $u_j\in V_{d_j}$ and $\phi u_j=u_j$. We will use two
properties of this sequence.

First we claim that $x_j=[\mathcal S u_j]\in A_\omega$ for all $j$.
Both $u_j$ and $\mathcal S u_j$ belong to the Virasoro vertex
operator subalgebra generated by $\omega$. For $v\in V_d$ we have
\[
  [Tv]=-d[v],\qquad[L(-2)v]=([\omega]+d[\mathbf{1}])\ast[v].
\]
Indeed, the first equality follows from $v\circ\mathbf1\in O(V)$
and the second from $\omega\ast v=L(-2)v+2Tv+dv$. For $m\ge3$ the
residue of $Y(\omega,z)v(1+z)^2/z^{m-1}$ belongs to $O(V)$
\cite{Z}. Hence
\[
        [L(-m)v]+2[L(1-m)v]+[L(2-m)v]=0.
\]
Induction first on $m$ and then on the length of a Virasoro
monomial proves the claim.

Suppose that $[\omega]$ is algebraic. Since $A_\omega$ is finite
dimensional, there exist $l\ge1$ and $c_i\in\mathbb C$ such that
$x_l=\sum_{i<l}c_ix_i$. We fix this relation before choosing $K$.
By \eqref{eq:4.5}, $u_l-\sum_{i<l}c_iu_i$ is a fixed finite sum of
$\diamond$ products. Set $a_j=\ell_\beta(u_j)$. For fixed $K$ we
obtain from (ii), as $\beta$ tends to zero,
\begin{equation}\label{eq:4.6}
  a_l=\sum_{i<l}c_ia_i+o(1).
\end{equation}
Secondly, the component of $u_j^\dagger\ast u_j$ of weight $2d_j$
is exactly $u_{j+1}$. In fact, $d_j$ is even and $\phi u_j=u_j$,
so the top component of $e^{L(1)}(-1)^H\phi u_j$ is $u_j$.
If $w$ is any of the remaining components of the product, say of
weight $s<2d_j$, then
\[
      \beta^{2d_j}\tau(o(w))
      =\beta^{2d_j-s}\ell_\beta(w)=O_K(\beta)
\]
by (i). Applying $\tau$ to \eqref{eq:4.3} and using the
Cauchy--Schwarz inequality we obtain
\[
  |a_{j+1}|\ge\beta^{2d_j}\tau(o(u_j)^{\ast}o(u_j))-O_K(\beta)\ge|a_j|^2-O_K(\beta)\qquad(0\le j<l).
\]
Take $K>6$ and then choose $\beta$ so small that the errors in
\eqref{eq:4.6} and in the above $l$ inequalities are all at most
one. As $|a_0|\ge K/3>2$, induction gives
$|a_0|<|a_1|<\cdots<|a_l|$. Comparing the upper bound for
$|a_l|$ in \eqref{eq:4.6} with its lower bound gives
\[
  |a_{l-1}|^2\le2+|a_{l-1}|\sum_{i<l}|c_i|,\qquad|a_{l-1}|\ge K/3.
\]
The first inequality bounds $|a_{l-1}|$ in terms of the fixed $c_i$
alone, while the second holds for arbitrarily large $K$. This is
a contradiction.
\end{proof}

\subsection{The growth assumption}\label{sec:4.4}
We proceed to apply Proposition~\ref{thm:4.2}. Assume that
$\dim R_V=\infty$ where $R_V=V/C_2(V)$. Under the additional
assumption \eqref{eq:1.1} we construct the functionals in
Section~\ref{sec:6} and verify (ii) in Section~\ref{sec:7}.
It will follow that $[\omega]$ is transcendental. We first give
an important special case in which the additional assumption is
automatic.

\begin{lemma}\label{thm:4.3}
If $V$ is strongly finitely generated, then \eqref{eq:1.1} holds.
\end{lemma}

\begin{proof}
Let $l$ be the number of homogeneous strong generators of positive weight. Ordered monomials
in their negative modes span $V$. Indeed, filter the monomials by the sum of the weights
of their entries. In commuting two modes the terms involving $a_jb$, $j\ge0$, lower this sum since
$\operatorname{wt}(a_jb)<\operatorname{wt}a+\operatorname{wt}b$. On writing $a_jb$ as a sum of negative mode monomials in the generators,
their sums of weights are at most $\operatorname{wt}(a_jb)$. The iterate formula expands their modes without
increasing this sum. Induction on the sum, followed by ordering the factors, proves the assertion.

Set $P(q)=\prod_{m\ge1}(1-q^m)^{-1}$. For $0<q<1$,
\begin{equation}\label{eq:4.7}
  \log P(q)=\sum_{j\ge1}\frac{q^j}{j(1-q^j)}\le\frac{1}{1-q}\sum_{j\ge1}\frac{1}{j^2},
\end{equation}
since $1-q^j\ge jq^{j-1}(1-q)$. Counting the monomials gives $\dim V_n\le q^{-n}P(q)^l$. Take $q= e^{-1/\sqrt{n}}$.
\end{proof}

We remark that finite generation in the sense of \cite{DZ} allows
nonnegative modes. Thus the counting argument in Lemma~\ref{thm:4.3}
does not by itself settle the general case. We will prove the
required estimate \eqref{eq:1.1} directly from the algebraicity of
$[\omega]$ in Sections~\ref{sec:8}--\ref{sec:10}.

% ----------------------------------------------------------------------
\section{Estimates for vertex operators}\label{sec:5}
Let $a\in V_d$. In order to apply Proposition~\ref{thm:4.2} we
have to estimate $\tau(o(a))$ for the functional $\tau$ to be
defined in Section~\ref{sec:6}. For a homogeneous vector $u$ we
have
\[
                     (o(a)u,u)=(Y(a,1)u,u).
\]
The right hand side is a matrix coefficient and involves only the
component of $Y(a,1)u$ of weight $\operatorname{wt}u$. This
observation explains why we study vertex operators in this section.

We will obtain two estimates. The first one is
\[
     \Vert P_nY(a,\pm1)P_n\Vert\le C_d(1+n)^d\Vert a\Vert
\]
and is a consequence of the stronger estimate \eqref{eq:5.15}.
This will suffice for the terms at the upper limit of a finite
trace. For the trace itself there is a difficulty. The weights
which occur are of order $\beta^{-2}$, so this estimate gives
$\beta^{-2d}$ instead of $\beta^{-d}$, as required in (i) of
Proposition~\ref{thm:4.2}. For this reason we obtain a second
estimate, \eqref{eq:5.17}, in which the vector $u$ is retained.
It reduces the problem to estimating the action of certain
Virasoro operators on $u$.

The idea in both estimates is to express the same four-point
function as an inner product in two different ways. The
Cauchy--Schwarz inequality then reduces the estimates to the
case of a pair of vectors $u,\phi u$. We first establish a
lower bound for a Virasoro operator which will occur in this
calculation. Neither the algebraicity of $[\omega]$ nor the
growth condition \eqref{eq:1.1} is assumed in this section.

\subsection{A lower bound}\label{sec:5.1}
For a Laurent polynomial $f(w)=\sum f_jw^j$ put
$\mathsf T(f)=\sum f_jL(j)$. The following lower bound involves
only $L(0),L(\pm2)$ and $L(\pm4)$. We use it in the proof of
Lemma~\ref{thm:5.2} to obtain an upper bound for $(HX,X)$.

\begin{lemma}\label{thm:5.1}
Let $\sigma=(w-w^{-1})/(2i)$ and $b=\sigma^2$. On $V$ one has $\mathsf{T}(b^2)\ge-C_c\operatorname{id}$ where $c$ is the
central charge.
\end{lemma}

\begin{proof}
We first prove the result for the Heisenberg vertex operator
algebra and its Fock modules. We then pass to an arbitrary
unitary Virasoro representation of integral central charge.
The last step is to increase the central charge to an integer
by taking a tensor product.

Let $[a_j,a_k]=j\delta_{j+k,0}$, $a_j^\ast=a_{-j}$ and let
the charge $a_0$ be real. Set
$L(n)=\tfrac12\sum_j:a_{n-j}a_j:$ where the negative indices
are put on the left, and $A_m=\sum_j b_ja_{m+j}$. As $b_{-j}=b_j$
is real, we have
\[
  \mathsf{T}(b^2)=\tfrac{1}{2}A^{\ast}_0A_0+\sum_{m>0}A^{\ast}_mA_m-\tfrac{1}{2}\sum_{j>0}j^2b^2_j\operatorname{id}.
\]
In fact the normal ordering correction for $m\ge0$ is
$\sum_{j>m}(j-m)b_j^2$, with a factor $1/2$ for $m=0$.
For each fixed $j>0$ the sum of the coefficients is
$j/2+\sum_{m=1}^{j-1}(j-m)=j^2/2$. All the sums are finite on
each vector. Since $b_0=1/2$, $b_{\pm2}=-1/4$ and the other
$b_j$ are zero, the scalar subtracted is $1/8$. For $k$ bosons
we obtain the lower bound $-k/8$.

Any unitary nonnegatively graded Virasoro representation of integral central charge $k\ge1$ with
finite dimensional levels and weights in $h+\mathbb{Z}_{+}$, $h\ge0$, has the same bound. It decomposes orthogonally
into irreducible highest weight representations, by taking at each weight the complement
of all earlier descendants. A cyclic highest weight summand is irreducible since the orthogonal
complement of a proper submodule contains its generator. Every highest weight $h'\ge0$ occurs for
$k$ bosons, taking charge $\sqrt{2h'}$ on the first one and zero on the others. The cyclic summands agree
isometrically since their Gram matrices are determined by $k,h'$ and the norm of the generator.

Finally take an integer $k>c+1$ and choose $s\in\mathbb{R}$ with $1+12s^2=k-c$. On a charge zero
Fock space put
\[
  \widetilde{L}(j)=L(j)+isja_j+\tfrac{1}{2}s^2\delta_{j,0}\operatorname{id}.
\]
The relation $[L(j),a_l]=-la_{j+l}$ gives the Virasoro relations of central charge $1+12s^2$ and the
adjoints are unchanged in form. Tensor $V$ with this representation and use the integral charge
bound for the sum of the two actions. On $v\otimes\mathbf{1}$ the second summand contributes $\tfrac{1}{2}s^2(b^2)_0\Vert v\Vert^2$ to
the quadratic form. This proves the lemma.
\end{proof}

\subsection{Two expansions of a vacuum matrix coefficient}\label{sec:5.2}
We recall how to compute the inner product of two products of
vertex operators applied to the vacuum. Let $g$ be a M\"obius
transformation regular at zero and set $g_0(y)=g(y)-g(0)$. For
short we denote the insertion $Y(\mathcal U(g_0)u,g(0))$ by
$(g,u)$. In particular,
\[
  \mathcal{U}\biggl(\frac{\lambda y}{1+\mu y}\biggr)=\lambda^He^{-\mu L(1)}.
\]
The rational vacuum matrix coefficient of several insertions is invariant under a common M\"obius
transformation of the coordinates, by the $L(-1),L(0),L(1)$ commutator formulas. At infinity we
use $1/y$ as coordinate and the invariant bilinear form $B_V$.

For distinct $g_1(0),g_2(0)$ in the open unit disc write
\[
  \mathcal{X}(g_1,g_2;u,v)=Y(\mathcal{U}((g_1)_0)u,g_1(0))Y(\mathcal{U}((g_2)_0)v,g_2(0))\mathbf{1},
\]
where each homogeneous component is defined by rationality. In computing the Hermitian product
of two such vectors, reflect the two insertions of the second vector by $(g,u)\mapsto(1/\bar{g},\phi u)$, with
coefficients conjugated in $\bar{g}$. Indeed, for $g(y)=z+y$, $z$ real and nonzero, the coordinate of
the reflected insertion relative to $1/z$ is $-z^{-2}y/(1+z^{-1}y)$. Its action is $(-z^{-2})^He^{-z^{-1}L(1)}= e^{zL(1)}(-z^{-2})^H$.
This is exactly the adjoint formula. Using $\bar{z}$ in place of $z$ and composing with the
local change of variable proves the rule in general.

For completeness, if $X=\mathcal{X}(g_1,g_2;u,v)$, replace $g_1,g_2$ in the first vector by $tg_1,tg_2$. The
rational four-point coefficient obtained by reflection has expansion $\sum_{j\ge0}\Vert\Pi_jX\Vert^2t^j$ at $t=0$. This
follows first with distinct formal radii by adjunction and then for each component by rationality.
Its possible nonzero finite poles are ratios of an exterior point to an interior point and hence have
modulus greater than one. Thus this series and its derivatives converge absolutely at $t=1$. In
particular both $\Vert X\Vert^2$ and $(HX,X)$ are defined. The same calculation applies to mixed products.
An insertion of a fixed $L(j)$ is also allowed since $\Vert L(j)|_{V_l}\Vert\le C_j(1+l)$ by adjunction and the
Virasoro commutator, inducting in steps of $|j|$ for $j\ne0$.

We now apply this calculation to four points on the real axis.
The unit circle separates the two interior points from the two
exterior points. The imaginary axis, on the other hand, separates
the two points on the right from those on the left.

Put $\varphi(y)=(1-y)/(1+y)$, $\psi(y)=\varphi(r\varphi(y))$, where $0<r<1$. We shall use the two vectors
\[
  X_r(u,v)=\mathcal{X}(r\varphi,-r\varphi;u,v),\qquad Z_r(u)=\mathcal{X}(\psi,-\psi;u,\phi u).
\]
The four-point coefficient for $\Vert X_r(u,v)\Vert^2$ has the four insertions
\begin{equation}\label{eq:5.1}
  (r\varphi,u),\quad(-r\varphi,v),\quad(1/(r\varphi),\phi u),\quad(-1/(r\varphi),\phi v).
\end{equation}
The map $w=\varphi(z)$ takes the right half-plane onto the disc. The coordinates of the right pair
become $\psi,-\psi$, and those of the left pair become $1/\psi,-1/\psi$. It follows that
\[
  \Vert X_r(u,v)\Vert^2=(Z_r(u),Z_r(\phi v)).
\]
Taking $v=\phi u$ gives $\Vert X_r(u,\phi u)\Vert=\Vert Z_r(u)\Vert$. Put $F_r(u)=\Vert X_r(u,\phi u)\Vert^{1/2}$. By Cauchy--Schwarz
and the vacuum component of $X_r(u,\phi u)$, respectively,
\begin{equation}\label{eq:5.2}
  \Vert X_r(u,v)\Vert\le F_r(u)F_r(\phi v),\qquad F_r(u)\ge\Vert u\Vert.
\end{equation}
For the second assertion the map $z\mapsto\varphi(z/r)$ takes the two coordinates to $y,1/y$, giving $(u,u)$. In
particular
\begin{equation}\label{eq:5.3}
  D_n(r)=\max_{\substack{u,v\in V_{\le n}\\ \Vert u\Vert=\Vert v\Vert=1}}
      \Vert X_r(u,v)\Vert=\max_{\substack{u\in V_{\le n}\\ \Vert u\Vert=1}}F_r(u)^2.
\end{equation}
The maxima exist by finite dimensionality.

\subsection{The action of the Virasoro algebra}\label{sec:5.3}
Set $X=X_r(u,\phi u)$, $Z=Z_r(u)$, $D=\Vert X\Vert=F_r(u)^2$
and $E=(HX,X)$. We want to estimate $D$ by using only the
components $\Pi_jX$ with $j$ small. For this purpose we observe
that
\begin{equation}\label{eq:5.4}
  \Vert(1-P_m)X\Vert^2=\sum_{j>m}\Vert\Pi_jX\Vert^2\le\frac{1}{m+1}\sum_{j>m}j\Vert\Pi_jX\Vert^2\le\frac{E}{m+1}
\end{equation}
for $m\ge0$. In particular, if $u\ne0$ and $m+1>2E/D^2$, at
least one half of $D^2$ is accounted for by the first $m+1$
components. It remains to estimate $E$ and these components.
In estimating $E$ it is important that the operators acting on
$u$ preserve $V_{\le n}$. Thus we have to eliminate $L(-1)$.

\begin{lemma}\label{thm:5.2}
For $0<r\le1/8$ there is an operator $A_r=\sum_{j\ge0}(-1)^ja_j(r)L(j)$ such that
\begin{align}
   &E\le C\bigl(F_r(u)^4+F_r(u)^3F_r(A_ru)\bigr),\label{eq:5.5}\\
   &|a_b(r)|+\sum^l_{j=b}|a_{j+1}(r)-a_j(r)|\le Cr^22^{-rb}\qquad(0\le b\le l).\label{eq:5.6}
\end{align}
All constants are independent of $u$ and $r$.
\end{lemma}

\begin{proof}
We divide the proof into three steps. We first eliminate $L(-1)$
by comparing the actions of $L(k)$ and $L(0)$. We then compute a
constant term in the two coordinates of Section~\ref{sec:5.2} to
obtain \eqref{eq:5.5}. Finally we estimate the coefficients of $A_r$.

\proofstep{Elimination of $L(-1)$}
Let $u\in V_{\le n}$ and $v=\phi u$. For $k\ge0$ we have
\[
  L(k)X=r^kX_r(B_ku,v)+(-r)^kX_r(u,B_kv),\qquad B_k=\sum_{j\ge-1}b_{k,j}L(j),
\]
where
\[
  \sum_{j\ge-1}b_{k,j}y^{j+1}=\frac{\varphi(y)^{k+1}}{\varphi'(y)}=-\frac{(1-y)^{k+1}}{2(1+y)^{k-1}}.
\]
Indeed apply the Jacobi identity to the residue of $z^{k+1}Y(\omega,z)$ at the two points. The two pullbacks
of the vector field give the indicated coefficients. There is no Schwarzian term for these coordinates.
This computation is an identity of residues against finite energy vectors. Since $B_0=(L(1)- L(-1))/2$,
for even $k\ge2$ we have
\begin{equation}\label{eq:5.7}
  (L(k)-r^kH)X=r^k\{X_r((B_k-B_0)u,v)+X_r(u,(B_k-B_0)v)\}.
\end{equation}
The coefficient $b_{k,-1}$ is $-1/2$ for every $k$. Thus $B_k-B_0$ preserves $V_{\le n}$.

Let $l_j=(X_r(L(j)u,\phi u),X)$. The antiunitary $(-1)^H\phi$ interchanges the two marked points and
fixes $X$. The two terms in braces in \eqref{eq:5.7} therefore give conjugate coefficients against $X$. In
particular the even modes have real expectations. For $0<a<1$ put $e^{i\theta_a}=(1+ia)/(1-ia)$,
$c_a=2a^2/(1+a^2)^2$ and $C(a)=\sum_{l\ge1}(-a^2)^l(B_{2l}-B_0)$. The coefficient of $L(j)$ in $C(a)$ is the
coefficient of $x^j$ in
\begin{equation}\label{eq:5.8}
  \begin{aligned}
   &-\frac{1-x^2}{2x}\biggl(\frac{1}{1+a^2\varphi(x)^2}-\frac{1}{1+a^2}\biggr)\\
   &\qquad =-c_a\frac{1-x^2}{1+2x\cos\theta_a+x^2}=-c_a\left(1+2\sum_{j\ge1}(-1)^j\cos(j\theta_a)x^j\right).
  \end{aligned}
\end{equation}
Here we may first use a formal variable $a$ and sum geometrically. Each coefficient of $x^j$ is then
rational in $a$ and is evaluated by substitution. Only $L(0),\ldots,L(n)$ can act nontrivially on $u$. It
follows that for $0<a<1$,
\[
  \operatorname{Re}(X_r(C(a)u,v),X)=-c_ap_u(a),\qquad p_u(a)=\operatorname{Re}l_0+2\sum^n_{j=1}(-1)^j\cos(j\theta_a)\operatorname{Re}l_j.
\]
These expressions are rational in $a$ since $\cos\theta_a=(1-a^2)/(1+a^2)$.

\proofstep{Estimate of $(HX,X)$}
Write $\mathscr L(z)=z^2Y(\omega,z)$ and $W(z)=(\mathscr L(z)X,X)$.
For $l\ge1$ put
\[
 d_l=\operatorname{Re}(X_r((B_{2l}-B_0)u,v),X).
\]
Taking the inner product of \eqref{eq:5.7} with $X$ and using
$L(2l)^\ast=L(-2l)$ gives
\[
 (L(2l)X,X)=(L(-2l)X,X)=r^{2l}(E+2d_l).
\]
In the annulus $r<|z|<1/r$ the coefficient of $z^{-j}$ in $W(z)$
is $(L(j)X,X)$. Taking the average at $iy$ and $-iy$ eliminates
the odd modes. Thus for $r<y<1/r$ we have
\[
 \frac{W(iy)+W(-iy)}2
 = E+\sum_{l\ge1}\bigl((-r^2y^2)^l+(-r^2/y^2)^l\bigr)(E+2d_l).
\]
For $0<a<1$ we have
\[
 \sum_{l\ge1}(-a^2)^l=-\frac{a^2}{1+a^2},\qquad
 \sum_{l\ge1}(-a^2)^ld_l
 =\operatorname{Re}(X_r(C(a)u,v),X)=-c_ap_u(a)
\]
by \eqref{eq:5.8}. Taking $a=ry,r/y$ gives
\begin{equation}\label{eq:5.9}
  \frac{W(iy)+W(-iy)}{2}=J(y)E-2\bigl(c_{ry}p_u(ry)+c_{r/y}p_u(r/y)\bigr),\qquad J(y)=1- \sum_{a=ry,r/y}\frac{a^2}{1+a^2}.
\end{equation}
The two terms in the sum are counted with multiplicity. Both sides
are rational functions of $y$ and have no poles for $y>0$. Hence
\eqref{eq:5.9} holds for all $y>0$.

Now make the change of variable $w=\varphi(z)$ in the vacuum
matrix coefficient defining $W(z)$. As in Section~\ref{sec:5.2},
the four insertions in \eqref{eq:5.1} give $Z$ and its reflection
since $v=\phi u$. As $L(1)\omega=0$ and $H\omega=2\omega$, the
insertion of $Y(\omega,z)$ becomes $\varphi'(z)^2Y(\omega,w)$.
Also
\[
 \frac{z\varphi'(z)}{\varphi(z)}=-\frac{2z}{1-z^2}
 =\frac{w-w^{-1}}2=i\sigma.
\]
Taking $z=iy$ we obtain
\begin{equation}\label{eq:5.10}
  W(iy)=\frac{(iy)^2\varphi'(iy)^2}{\varphi(iy)^2}(\mathscr{L}(w)Z,Z)=-\sigma^2(\mathscr{L}(w)Z,Z).
\end{equation}
In particular, $w$ is on the unit circle and $\varphi(-iy)=w^{-1}$.

For a rational function $R(w)$ without poles on the unit circle write
\[
  \operatorname{ct}R=\frac{1}{2\pi}\int^{2\pi}_0  R(e^{i\theta})d\theta.
\]
This is its Laurent constant term in the annulus containing the circle. For $(\mathscr{L}(w)Z,Z)$ the
coefficients are $(L(j)Z,Z)$ at $w^{-j}$ by the mode expansion in the separating annulus. Multiply
\eqref{eq:5.10} by $\sigma^2$ and take the constant term, averaging also over $w\mapsto w^{-1}$ which replaces $y$ by $-y$.
Lemma~\ref{thm:5.1} gives
\[
  \operatorname{ct}\biggl(\sigma^2\frac{W(iy)+W(-iy)}{2}\biggr)=-\Bigl(\mathsf{T}(\sigma^4)Z,Z\Bigr)\le C_cD^2.
\]
Here one applies the lemma to $P_mZ$ and uses the absolute convergence proved above. On $|w|=1$
we have $\sigma^2=4y^2/(1+y^2)^2$. Consequently
\[
  \sigma^2(1-J(y))\le4r^2,\qquad\sigma^2(c_{ry}+c_{r/y})\le8r^2,\qquad\operatorname{ct}(\sigma^2J)\ge\tfrac{1}{2}-4r^2.
\]
Set
\[
  a_j(r)=(2-\delta_{j,0})\operatorname{ct}\biggl(\sigma^2 \sum_{a=ry,r/y}c_a\cos(j\theta_a)\biggr).
\]
Thus $A_r=\sum_{j\ge0}(-1)^ja_j(r)L(j)$ gives
$\operatorname{Re}(X_r(A_ru,v),X)$ for the constant term of the
two $p_u$ terms multiplied by $\sigma^2$, before the factor $-2$.
Since $\tfrac12-4r^2>0$ for $0<r\le1/8$, we obtain
\[
 E\le C\bigl(D^2+\Vert X_r(A_ru,\phi u)\Vert D\bigr)
   \le C\bigl(F_r(u)^4+F_r(A_ru)F_r(u)^3\bigr)
\]
by \eqref{eq:5.2}. This proves \eqref{eq:5.5}.

\proofstep{Estimate of the coefficients of $A_r$}
In the integral defining $a_j(r)$ the substitution $y\mapsto1/y$
interchanges the two terms and preserves the circular measure.
In the first term put $v=e^{i\theta}=(1+iry)/(1-iry)$. Since
$w=(1-iy)/(1+iy)$, the absolute values of the differentials of
the arguments of $w$ and $v$ are $2|dy|/(1+y^2)$ and
$2r|dy|/(1+r^2y^2)$, respectively. Thus the factor multiplying
$\cos(j\theta)$ in the new integral is
\[
 \sigma^2 c_{ry}\frac{1+r^2y^2}{r(1+y^2)}
 =\frac{8ry^4}{(1+y^2)^3(1+r^2y^2)}
 =\frac{8r^3\sin^4(\theta/2)\cos^4(\theta/2)}
 {(r^2\cos^2(\theta/2)+\sin^2(\theta/2))^3}.
\]
Denote this last function by $B(v)$. As $B(v)=B(v^{-1})$, we
have $a_j(r)=4[v^j]B(v)$ for $j\ge1$, where the Laurent expansion
is taken in the annulus containing the unit circle. Put
$q=(1-r)/(1+r)$. Since
\[
 r^2\cos^2(\theta/2)+\sin^2(\theta/2)
 =\frac{(1+r)^2}4(1-qv)(1-q/v),
\]
the only possible poles of $B(v)$ in $\mathbb C^\times$ are $q$
and $q^{-1}$, of order at most three. The polynomial part has
degree at most one. The principal parts at $0$ and $q$ contribute
only negative powers of $v$. Expanding $(1-qv)^{-k}$ for
$1\le k\le3$ therefore gives
\[
 a_j(r)=q^jP_r(rj)\qquad(j\ge2)
\]
for a polynomial $P_r$ of degree at most two.

We show that the coefficients of $P_r$ are bounded by $Cr^2$.
We already have $|a_j(r)|\le Cr^2$ from the definition of $a_j(r)$
and the bound on $\sigma^2(c_{ry}+c_{r/y})$. Set $M=\lceil1/r\rceil$.
For $j=2,2+M,2+2M$ the numbers $q^{-j}$ are bounded independently
of $r$, since $q^{-1}\le1+3r$. The three numbers $rj$ lie in a
fixed bounded interval and their successive differences are
$rM\ge1$. Interpolation at these three points proves the assertion.
Consequently, for $j\ge2$,
\[
 \begin{aligned}
 |a_{j+1}(r)-a_j(r)|
 &\le q^j\bigl((1-q)|P_r(rj)|+q|P_r(rj+r)-P_r(rj)|\bigr)\\
 &\le Cr^3(1+rj)^2 2^{-2rj}\le C'r^3 2^{-rj},
 \end{aligned}
\]
where we have used $1-q\le2r$ and $q^{-1}\ge(1+r)^2\ge2^{2r}$.
The same estimate for $P_r$ gives $|a_b(r)|\le Cr^2 2^{-rb}$
for $b\ge2$. Summing the geometric series and using
$1-2^{-r}\ge r/2$ gives \eqref{eq:5.6} for $b\ge2$. For $b=0,1$
use also $|a_j(r)|\le Cr^2$ for $0\le j\le2$.
\end{proof}

\subsection{A uniform bound on finite sums of weight spaces}\label{sec:5.4}
We first apply Lemma~\ref{thm:5.2} to a unit vector $u$ at which
the maximum in \eqref{eq:5.3} is attained. In this case
$F_r(A_ru)\le D_n(r)^{1/2}\Vert A_rP_n\Vert$. To estimate
$\Vert A_rP_n\Vert$ we use the bound for the first differences
in \eqref{eq:5.6}. Thus it suffices to estimate sums of consecutive
Virasoro modes.

Let $n\ge1$. For $1\le J\le n$ write $R$
for the largest norm $\Vert\sum_{j\in I}L(j)P_n\Vert$ over subintervals $I$ of $[0,J]$. Then
\begin{equation}\label{eq:5.11}
  R\le CnJ.
\end{equation}
Indeed, let $X=\sum^d_{j=b}L(j)$ for $[b,d]\subset[m,2m)$ with
$d\le J$. For $m\le s\le n$, $X$ maps $V_{\le s}$ into
$V_{\le s-m}$ and $XP_s=0$ for $0\le s<m$. Taking adjoints gives
\[
  \Vert XP_s\Vert^2\le\Vert X^{\ast}P_{s-m}\Vert^2
  \le\Vert XP_{s-m}\Vert^2+\Vert P_{s-m}[X,X^{\ast}]P_{s-m}\Vert.
\]
To see the size of the commutator, write $l=d-b+1$. The
Virasoro relations give
\[
 [X,X^\ast]=(b+d)\sum_{|k|<l}(l-|k|)L(k)
              +\frac c{12}\sum_{j=b}^d(j^3-j)\operatorname{id}.
\]
Indeed, for $0\le k<l$ the coefficient of $L(k)$ is
$\sum_{j=b}^{d-k}(2j+k)=(b+d)(l-k)$, and the coefficients for
$-k$ and $k$ agree. The central term is $O(m^4)$. Summation by
parts on either side of zero, using adjoints for the negative
indices after compression, bounds the commutator term by
$Cm^2(R+m^2)$. Iterating at most $1+n/m$ times gives
$\Vert XP_n\Vert^2\le Cnm(R+m^2)$. Split at powers of two and sum the square roots to obtain $R\le n+C\sqrt{nJ(R+J^2)}$,
proving \eqref{eq:5.11} since $J\le n$. Removing $(-1)^j$ by conjugation with $(-1)^H$ and
using \eqref{eq:5.6} on intervals of length $\lceil1/r\rceil$ gives
\[
  \Vert A_rP_n\Vert\le Crn.
\]
For the interval starting at $b$ use \eqref{eq:5.11} up to $\min(n,b+\lceil1/r\rceil)$ and sum $Cr^22^{-rb}n(b+\lceil1/r\rceil)$. For
a maximizing unit vector in \eqref{eq:5.3} we now have
\begin{equation}\label{eq:5.12}
  E\le C(1+rn)D_n(r)^2,
\end{equation}
by \eqref{eq:5.5} and $F_r(A_ru)\le D_n(r)^{1/2}\Vert A_ru\Vert$.

We next estimate the first few components of $X$. The point of
the following lemma is that its right hand side contains only the
first power of $D_n(r)$, whereas the sum of the squares of all the
components for a maximizing pair is $D_n(r)^2$.

\begin{lemma}\label{thm:5.3}
Fix $0<\epsilon<1/8$, $r=\epsilon/(1+n)$ and let $\Pi_e$ be the projection onto $V_e$. For each fixed
$e$ and all unit vectors $u_1,u_2\in V_{\le n}$,
\[
  \Vert\Pi_eX_r(u_1,u_2)\Vert^2\le C_eD_n(r).
\]
\end{lemma}

\begin{proof}
Pair with a unit vector $a\in V_e$. Applying $z\mapsto\varphi(z/r)$ to the three-point function gives $r^e$
times the vacuum matrix coefficient with coordinates and labels
\begin{equation}\label{eq:5.13}
  (y,u_1),\quad(1/y,u_2),\quad(-\varphi(y),\phi a).
\end{equation}
Indeed $\varphi(1/(ry))=-\varphi(ry)$. Put $s=1/2$, $t=rs$, $k=(1-t)/(1+t)$. Dilate \eqref{eq:5.13} by $k$. The first
two labels become $k^Hu_1,k^{-H}u_2$ in their original coordinates, and the third coordinate becomes
$-k\varphi$. The norms of the first two labels are at most $1,k^{-n}$, respectively, and $k^{-n}$ is bounded
independently of $n$.

Apply the Cauchy--Schwarz inequality at the unit circle to separate the point at infinity. After
squaring we obtain the factor $k^{-2n}$ and a four-point function with coordinates
\[
  y,\quad1/y,\quad-k\varphi(y),\quad-1/(k\varphi(y)).
\]
Apply $z\mapsto r\varphi(z)$ and separate at the unit circle again. The norm of the inside vector is at most
$D_n(r)$. The two outside coordinates after reflection are
\[
  \pm\frac{t+y}{r(1+ty)}=\pm s\varphi(\eta_t(y)),\qquad\eta_t(y)=-\frac{(1-t^2)y}{2t+(1+t^2)y}.
\]
Writing $\eta_t(y)=\lambda y/(1+\mu y)$, we have
$|\lambda|,|\mu|\le1/t$. By $[L(1),L(-1)]=2H$ and induction,
$\Vert L(1)|_{V_j}\Vert\le2j$. Consequently
\[
 \Vert\mathcal U(\eta_t)|_{V_e}\Vert
 \le\sum_{j=0}^e\binom ej|\lambda|^{e-j}(2|\mu|)^j
 \le(3/t)^e.
\]
The second application of the Cauchy--Schwarz inequality therefore gives
\[
  |(X_r(u_1,u_2),a)|^2\le r^{2e}k^{-2n}D_n(r)(3/t)^{2e}D_e(s).
\]
Since $r/t=2$, taking the supremum over $a$ proves the assertion.
\end{proof}

\begin{proposition}\label{thm:5.4}
There are constants $C,A\ge1$ such that
\begin{equation}\label{eq:5.14}
  D_n(r)\le C2^{C\lceil rn\rceil}\qquad(0<r\le1/8).
\end{equation}
For $a\in V_d$ and the same range of $r$,
\begin{equation}\label{eq:5.15}
  \Vert P_nY(a,\pm1)P_n\Vert\le C(A/r)^d2^{C\lceil rn\rceil}\Vert a\Vert.
\end{equation}
In particular this is bounded by $C_d(1+n)^d\Vert a\Vert$ on choosing $r=1/(8(1+n))$.
\end{proposition}

\begin{proof}
\proofstep{The case of bounded $rn$} First take $r=\epsilon/(1+n)$ as in Lemma~\ref{thm:5.3}, and a maximizing $u$ in \eqref{eq:5.3}. By \eqref{eq:5.12}, $E/D^2$
has a bound independent of $n$. Choose $m$ greater than twice this bound, independently of $n$. By
\eqref{eq:5.4}, $\Vert(1-P_m)X\Vert^2\le(HX,X)/(m+1)\le D_n(r)^2/2$. Lemma~\ref{thm:5.3} yields
\[
  D_n(r)^2/2\le\sum^m_{e=0}\Vert\Pi_eX\Vert^2\le D_n(r)\sum^m_{e=0}C_e.
\]
Thus $D_n(\epsilon/(1+n))$ is bounded independently of $n$.

\proofstep{Passage to arbitrary $r$}
For a maximizing pair at $r$, at least half of the squared norm
is in weights at most $2C(1+rn)$ by \eqref{eq:5.12}. Dilation by
$1/2$ multiplies the component of weight $e$ by $2^{-e}$. Hence
\[
  D_n(r)\le\sqrt{2}2^{2C(1+rn)}D_n(r/2).
\]
Repeat until $r\le\epsilon/(1+n)$. The number of steps is $O(1+rn)$ and the sum of the new values of
$rn$ is at most $2rn$. Monotonicity in $r$ gives \eqref{eq:5.14}.  

\proofstep{The matrix coefficient of $Y(a,-1)$}
In \eqref{eq:5.13} replace $-\varphi(y)$ by $-1+y$ by acting
on the third label with the germ $\varphi(1-y)$. On $V_d$ this action has norm at most $A^d_0$ by the same
binomial estimate as in Lemma~\ref{thm:5.3}. For each weight $e\le d$ in the resulting label, reversing the
first change of coordinate of that lemma gives the factor $r^{-e}$. Cauchy--Schwarz over the weights
and \eqref{eq:5.14} give \eqref{eq:5.15} at $-1$, with $\sqrt{d+1}$ absorbed in $A^d$. Rotation gives the other sign.
\end{proof}

For comparison with polynomial energy bounds, see \cite[Section 5.2]{HT} under the integrability
hypothesis. Here \eqref{eq:5.15} alone gives $\Vert a_ju\Vert\le C_a(1+|j|)^d\Vert(1+H)^du\Vert$ for $a\in V_d$. Indeed for $u\in V_l$
take $n=l+d+|j|+1$ and use the last assertion of Proposition~\ref{thm:5.4}. For different $l$ the outputs
are orthogonal. The dependence on $d$ in the first bound of \eqref{eq:5.15} will be essential in Section~\ref{sec:8}.

\subsection{An estimate on each vector}\label{sec:5.5}
We return to an arbitrary $u\in V_{\le n}$. In the preceding
proof we replaced $F_r(A_ru)$ by a bound involving the maximum
over $V_{\le n}$. We now keep $F_r(A_ru)$ and apply the same
argument successively to $u,A_ru,A_r^2u,\ldots$. For this purpose
we need the following version of Lemma~\ref{thm:5.3}, in which $r$
is independent of the weights occurring in $u$.

\begin{lemma}\label{thm:5.5}
There is a constant $B>1$ such that for all $0<r\le1/8$, $u\in V$ and $e\ge0$,
\[
  \Vert\Pi_eX_r(u,\phi u)\Vert\le B^{e+1}\Vert u\Vert F_r(u).
\]
\end{lemma}

\begin{proof}
Take a unit vector $a\in V_e$. In \eqref{eq:5.13} use $u,\phi u$ for the first two labels and replace the third
coordinate by
\[
  h_{\alpha}(y)=-\varphi(r(\alpha+y)).
\]
Write $Q(\alpha)$ for this vacuum matrix coefficient with third label $\phi a$. It is rational and regular for
$|\alpha|\le s_0=1/100$, and $Q(0)=(X_r(u,\phi u),a)$. For $\operatorname{Re}\alpha>0$ the third point is inside the unit circle.
Cauchy--Schwarz separates the point at infinity and bounds $|Q(\alpha)|^2$ by $\Vert u\Vert^2$ times the four-point
function with coordinates $y,1/y,h_{\alpha},1/\bar{h}_{\alpha}$ and labels $u,\phi u,\phi a,a$. Apply $z\mapsto r\varphi(z)$ and cut again
at the unit circle. After reflection, the last two coordinates are $\bar{\alpha}+y,-\alpha-y$. Their labels are
$a,\phi a$. Consequently
\[
  |Q(\alpha)|^2\le\Vert u\Vert^2F_r(u)^2\bigl\Vert\mathcal{X}(\bar{\alpha}+y,-\alpha-y;a,\phi a)\bigr\Vert.
\]
For $\operatorname{Re}\alpha<0$ first reflect the original configuration. The reflected third coordinate is $h_{-\bar{\alpha}}(-y)$ and
the same estimate applies with the conjugate label.

On $|\alpha|=s_0$ put $x=|\operatorname{Re}\alpha|>0$. A disc automorphism takes the two displayed centers to $s,-s$
with $c_1x\le s\le c_2x$ and $s<1/8$. Indeed, first move the second point to zero by $(z-b)/(1-\bar{b}z)$,
rotate the first to the positive axis, and solve $2s/(1+s^2)$ equal to its image. The norm is unchanged
because a disc automorphism commutes with circle reflection. In the new coordinates write the
two germs as $\pm s\varphi(\eta_{\pm}(y))$. The automorphisms just used have bounded first two derivatives
and first derivative bounded away from zero at the centers. Thus $\eta_{\pm}(y)=\lambda y/(1+\mu y)$ with
$|\lambda|+|\mu|\le C/x$, using the respective coefficients. By the binomial estimate in Lemma~\ref{thm:5.3} the
norm in the last display is at most $(C/x)^{2e}D_e(s)$. By \eqref{eq:5.14}, $D_e(s)\le C^{e+1}_3$. On $|\alpha|=s_0$ the
polynomial $(1+\alpha^2/s^2_0)^e$ has modulus $(2x/s_0)^e$. It cancels the factor $x^{-e}$ in the bound for $|Q(\alpha)|$.
The resulting bound also holds at $\alpha=\pm is_0$ by continuity. By the maximum modulus principle
applied to $(1+\alpha^2/s^2_0)^eQ(\alpha)$, $|Q(0)|\le B^{e+1}\Vert u\Vert F_r(u)$. Taking the supremum over $a$ proves the
lemma.
\end{proof}

The factorial in the following estimate will be used in
Section~\ref{sec:6} when we sum the estimates for the powers of
$A_r$. In particular the constants are independent of the number
of powers which occur.

\begin{proposition}\label{thm:5.6}
There are $C_1,C_2>0$ such that for each $0<r\le1/8$ and $n\ge1$ some integer
$J=J(r,n)$ gives the following bound for all $u\in V_{\le n}$,
\begin{equation}\label{eq:5.16}
  F_r(u)\le C_1\sum^J_{j=0}\frac{C^j_2}{j!}\Vert A^j_ru\Vert.
\end{equation}
In particular, for $a\in V_d$,
\begin{equation}\label{eq:5.17}
  |(Y(a,1)u,u)|\le C_dr^{-d}\Vert a\Vert\Vert u\Vert F_r((-1)^Hu).
\end{equation}
\end{proposition}

\begin{proof}
For $u\ne0$, by \eqref{eq:5.4} at least half the squared norm of $X$ lies in weights at most $m=\lfloor2E/D^2\rfloor$.
By Lemma~\ref{thm:5.5} and \eqref{eq:5.5},
\[
  F_r(u)^4\le2\sum^m_{e=0}B^{2(e+1)}\Vert u\Vert^2F_r(u)^2,\qquad m\le C\biggl(1+\frac{F_r(A_ru)}{F_r(u)}\biggr).
\]
Hence for some integer $B_0>1$, if $F_r(A_ru)\le(j+1)F_r(u)$ then $F_r(u)\le B^{j+2}_0\Vert u\Vert$. Choose $J$ so
large that $J!>D_n(r)^{1/2}\Vert A_rP_n\Vert^J$. For $u\ne0$ there is a first $j<J$ for which
\[
  F_r(A^{j+1}_r  u)\le(j+1)F_r(A^j_ru).
\]
Otherwise $F_r(A^J_ru)>J!F_r(u)\ge J!\Vert u\Vert$, contrary to \eqref{eq:5.3}. Up to this first $j$ the reverse inequalities
give $j!F_r(u)\le F_r(A^j_ru)$. Applying the preceding bound to $A^j_ru$ now gives
\[
  F_r(u)\le\frac{B^{j+2}_0}{j!}\Vert A^j_ru\Vert.
\]
Summing over the possible $j$ gives \eqref{eq:5.16} with
$C_1=B_0^2$ and $C_2=B_0$. To obtain \eqref{eq:5.17} first take
the matrix coefficient at $-1$. As in the proof of \eqref{eq:5.15},
the inverse change in \eqref{eq:5.13} produces a sum over
$0\le e\le d$ with factors $r^{-e}$. Lemma~\ref{thm:5.5} bounds
the $e$th projection by $B^{e+1}\Vert u\Vert F_r(u)$. Since
$r^{-e}\le r^{-d}$, the finite sum is bounded by
$C_dr^{-d}\Vert a\Vert\Vert u\Vert F_r(u)$. Conjugating by
$(-1)^H$ and using $(-1)^Ha=(-1)^da$ gives \eqref{eq:5.17}.
\end{proof}

% ----------------------------------------------------------------------
\section{Weighted traces of zero modes}\label{sec:6}
We now come to the construction of the linear functionals in
Proposition~\ref{thm:4.2}. Throughout this section and the next
we assume \eqref{eq:1.1} and $\dim R_V=\infty$. Thus we can choose
arbitrarily large $N$ such that
\[
                  V_N\ominus (C_2(V)\cap V_N)\ne0.
\]
We do not assume that $[\omega]$ is algebraic.

Let us explain the choice of the trace. On the above space $L(0)$
acts as $N$. A normalized trace on this space would therefore give
the desired large value on $\omega$. But in commuting two modes
under the trace one has to pass from one homogeneous subspace to
another. For this purpose the ordinary trace with weight $q^{L(0)}$
is particularly convenient, since a mode of degree $m$ changes the
weight in the trace by a factor $q^m$. We would like to retain this
property, up to a small error, and at the same time give the largest
weight in the trace to the above complement. We accomplish this
by introducing a second grading of $V$.

\subsection{A filtration of \texorpdfstring{$V$}{V} and the space \texorpdfstring{$V/C_2(V)$}{V/C2(V)}}\label{sec:6.1}
In a monomial $u^1_{-m_1}\cdots u^k_{-m_k}\mathbf1$ with $m_i\ge1$,
the difference between its weight and the sum of the weights of
the $u^i$ is $\sum_i(m_i-1)$. This difference is positive precisely
when some $m_i\ge2$. This suggests the following filtration
(cf.~\cite{Li}). Let $G_b$ be spanned by $\mathbf1$ and the vectors
\[
  u^1_{-m_1}\cdots u^k_{-m_k}\mathbf{1},\qquad m_i\ge1,\quad u^i\text{ homogeneous of positive weight},\quad\sum_i\operatorname{wt} u^i\le b.
\]
Set $G_b=0$ for $b<0$. Define $B$ to be $b$ on $G_b\ominus G_{b-1}$, taking orthogonal differences in each
homogeneous space. Then $0\le B\le H$ and $[H,B]=0$. We write $\mathsf{P}\{B=b\}$ for the corresponding
projection and use a similar notation for the other diagonal operators.

\begin{lemma}\label{thm:6.1}
For $a\in V_d$ and $m\in\mathbb{Z}$,
\[
  \mathsf{P}\{B=b'\}o_m(a)\mathsf{P}\{B=b\}=0\quad \text{ if }|b'-b|>d.
\]
Moreover $\dim(\ker(H-n)\cap\ker(B-n))$ equals $\dim(V/C_2(V))_n$.
\end{lemma}

\begin{proof}
We first show that $o_m(a)G_b\subset G_{b+d}$. For a negative
ordinary mode of $a$ this follows from the definition of $G_{b+d}$.
For a nonnegative mode we commute it to the right. In a commutator
with a mode of $u^i$ the new vector is of the form $a_j u^i$,
$j\ge0$, of weight at most $d+\operatorname{wt}u^i-1$. Induction
on the length of the monomial proves the inclusion, since
nonnegative modes annihilate the vacuum.

Thus a nonzero matrix entry requires $b'\le b+d$. Apply the same
argument to $o_m(a)^\ast=o_{-m}(a^\dagger)$. Each homogeneous
component of $a^\dagger$ has weight at most $d$. Hence $b\le b'+d$,
which proves the first assertion.

Clearly $G_n\cap V_n=V_n$. We claim that
\[
                    G_{n-1}\cap V_n=C_2(V)\cap V_n.
\]
Indeed, in a monomial of weight $n$ belonging to the spanning set
of $G_{n-1}$, some $m_i\ge2$. Moving this mode to the left, all
the commutator terms again have a mode with index at most $-2$.
For $s\ge2$ the derivative property gives
$u_{-s}v=(T^{s-2}u)_{-2}v/(s-1)!$. This proves one inclusion.
Conversely, if $a_{-2}b$ has weight $n$ with $a,b$ homogeneous,
then $\operatorname{wt}a+\operatorname{wt}b=n-1$. Writing
$b=b_{-1}\mathbf1$ proves the reverse inclusion, with the vacuum
factor omitted if $b$ has weight zero. Taking the orthogonal
complement in $V_n$ proves the second assertion.
\end{proof}

For example $L(-3)\mathbf{1}=\omega_{-2}\mathbf{1}$ has weight three but belongs to $G_2$. Its class vanishes. The state
$L(-2)\mathbf{1}=\omega$ has weight two and survives, since $C_2(V)\cap V_2=TV_1$ and $L(1)\omega=0$.

\subsection{The choice of the trace}\label{sec:6.2}
Fix $K>0$ sufficiently large. Take a sequence of positive integers
$N$ tending to infinity such that $(R_V)_N\ne0$. We want
$\beta^2N=K$, since $o(\omega)=H$ and $\operatorname{wt}\omega=2$.
Accordingly we set
\[
  \beta=(K/N)^{1/2},\qquad q=e^{-\beta},\qquad U=\lceil\beta^{-4}\rceil,\qquad f_N(b)=b-|b-N|.
\]
We take $N$ sufficiently large that $\beta<1$ and $N<U/4$. Put $D_N=H-f_N(B)$ and define
\begin{equation}\label{eq:6.1}
  Z=\operatorname{Tr}_{V_{\le U}}q^{D_N},\qquad\tau(X)=Z^{-1}\operatorname{Tr}_{V_{\le U}}(q^{D_N}P_UXP_U).
\end{equation}
Products of modes in this formula are taken before compression. On the joint eigenspace with
$H=l$ and $B=b$ we have
\[
  D_N=(l-b)+|b-N|\ge|l-N|.
\]
In particular, $D_N=(H-B)+|B-N|$ is a sum of two commuting
nonnegative operators. By Lemma~\ref{thm:6.1},
\[
 \ker D_N=\ker(H-N)\cap\ker(B-N)
          = V_N\ominus(C_2(V)\cap V_N).
\]
Thus $Z\ge1$. This is the first property of the trace we need.
For the second, let $a\in V_d$. A nonzero entry of $o_m(a)$ from
the space with degrees $(l,b)$ to the space with degrees
$(l+m,b')$ changes $D_N$ by
\[
                         m+f_N(b)-f_N(b').
\]
Since $|f_N(b)-f_N(b')|\le2|b-b'|\le2d$, the difference between
this change and $m$ is bounded independently of $m$ and $N$.
We will use this fact both in estimating the traces and in
commuting two modes in Section~\ref{sec:7}.

The main estimate in this section is the following.

\begin{proposition}\label{thm:6.2}
For each $a\in V_d$ the traces in \eqref{eq:6.1} satisfy
\begin{equation}\label{eq:6.2}
  |\tau(o(a))|\le C_{a,K}\beta^{-d}.
\end{equation}
\end{proposition}

We give the proof of Proposition~\ref{thm:6.2} at the end of the
section. Together with the first inequality of the next lemma,
it gives condition (i) of Proposition~\ref{thm:4.2}. The second
inequality will be used to estimate products of Virasoro modes.

\begin{lemma}\label{thm:6.3}
For all sufficiently large $K$ and then all sufficiently large $N$,
\[
  \beta^2\tau(H)\ge K/3,\qquad\tau(H^p)^{1/p}\le C_K(\beta^{-2}+p\beta^{-1})\quad(p\in\mathbb{Z},p\ge1).
\]
\end{lemma}

\begin{proof}
On $H\le N/2$ we have $D_N\ge N/2$, so
\[
  \tau(\mathsf{P}\{H\le N/2\})\le(N+1)2^{C_0\sqrt{N}}e^{-\beta N/2}\le1/3
\]
by \eqref{eq:1.1}, $Z\ge1$ and $\beta N=\sqrt{KN}$. Indeed we
choose $K$ so that $\sqrt K/2>C_0\log2$ and then take $N$
sufficiently large. Thus
$\tau(H)\ge (N/2)(1-1/3)=N/3$.

For the upper bound take $L$ large in terms of $C_0,K$. Since
$N=K\beta^{-2}$, for $l\ge L\beta^{-2}$ we have
$C_0\sqrt l\log2+\beta N\le\beta l/2$. Consequently
\[
  \tau(\mathsf{P}\{H=l\})\le2^{C_0\sqrt{l}}e^{-\beta(l-N)}\le e^{-\beta l/2}.
\]
For $j\ge0$ it follows that
\[
 \tau(\mathsf P\{H\ge L\beta^{-2}+2j\beta^{-1}\})
 \le (U+1)e^{-L/(2\beta)}e^{-j}\le2^{-j}
\]
for all sufficiently small $\beta$. On the $j$th of these
successive intervals $(H-L\beta^{-2})_+$ is at most
$2(j+1)/\beta$. Thus
\[
 \tau\big((H-L\beta^{-2})_+^p\big)
 \le (2/\beta)^p\sum_{j\ge0}(j+1)^p2^{-j}
 \le (2/\beta)^p2^{p+1}p!.
\]
For the last inequality use $(j+1)^p\le p!\binom{j+p}p$.
The result follows by the triangle inequality.
\end{proof}

\subsection{Estimates for Virasoro modes}\label{sec:6.3}
By \eqref{eq:5.16} and \eqref{eq:5.17}, it suffices to bound
the weighted mean of $F_r(u)$ over an orthonormal basis, with
$r$ a small fixed multiple of $\beta$. The $j$th term in
\eqref{eq:5.16} involves $\Vert A_r^ju\Vert/j!$. We will estimate
its mean by using $\tau((A_r^j)^\ast A_r^j)^{1/2}$. In doing so
we have to keep track of the dependence on $j$.

The following elementary observation is useful. The weighted trace
can be written as a positive linear combination of ordinary traces
on an increasing sequence of subspaces. On these subspaces we
can use the usual inequalities for finite matrices.

Put $E_n=P_U\mathsf{P}\{D_N\le n\}$, so $E_n=0$ for $n<0$ and $E_n=P_U$ for $n\ge R=U+N$. For $0\le n<R$
let $w_n=(1-q)q^n/Z$ and put $w_R=q^R/Z$. We have
\[
  \tau(Y)=\sum^R_{n=0}w_n\operatorname{Tr}(E_nYE_n),\qquad\sum^R_{n=0}w_n\dim E_nV=1.
\]
Indeed for $0\le k\le R$ the total weight of $n\ge k$ is $q^k/Z$. Consequently, for any increasing
nonnegative sequence $b_n$, zero for $n<0$ and constant from $R$ on,
\begin{equation}\label{eq:6.3}
  \sum^R_{n=0}w_nb_{n+j}\le q^{-j}\sum^R_{n=0}w_nb_n\qquad(j\in\mathbb{Z}).
\end{equation}
This follows by decomposing $b$ as a nonnegative combination of the sequences $\mathbf{1}_{\{n\ge k\}}$, $0\le k\le R$.

For a finite matrix $A$, possibly rectangular, put $|A|_p=(\operatorname{Tr}((A^{\ast}A)^{p/2}))^{1/p}$ for $1\le p<\infty$. This is
the $\ell^p$ norm of the singular values $s_i(A)$ in decreasing order. We recall the two matrix inequalities
we use,
\[
  |A+B|_p\le|A|_p+|B|_p,\qquad|A_1\cdots A_j|_2\le\prod^j_{l=1}|A_l|_{2j}.
\]
Here is a short verification. The norm of the $k$th exterior power of $A$ is the product of its first $k$
singular values, by singular value decomposition. Hence for $a_i=s_i(A_1\cdots A_j)$ and $b_i=\prod_ls_i(A_l)$
we have $\prod_{i\le k}a_i\le\prod_{i\le k}b_i$. Taking logarithms after dividing by $t^k$ and maximizing over $k\ge0$ gives
$\sum_i\log^{+}(a_i/t)\le\sum_i\log^{+}(b_i/t)$ for $t>0$, with zero terms omitted. Integrating against $r^2t^{r-1}dt$
gives $\sum_ia^r_i\le\sum_ib^r_i$ for $r>0$. For $r=2$ scalar H\"older gives the product inequality. For $r=1$
it gives $|\operatorname{Tr}(B^{\ast}A)|\le|B|_{p'}|A|_p$ with $1/p+1/p'=1$, using the operator norm for $p'=\infty$. The
supremum over $|B|_{p'}\le1$ is $|A|_p$ by choosing the same singular vectors and using scalar duality.
This gives the triangle inequality. Projections can only decrease each singular value.

For finite sums and products of modes and $p\ge1$ put
\[
  \Vert X\Vert^p_{p,N}=\sum^R_{n=0}w_n|XE_n|^p_p.
\]
For instance $\Vert X\Vert^2_{2,N}=\tau(X^{\ast}X)$, and for $p\ge2$, $\Vert X\Vert_{p/2,N}\le\Vert X\Vert_{p,N}$ by scalar Cauchy--Schwarz on
the singular values with weights $w_n$, including zero singular values.

If $X$ preserves $P_UV$ and lowers $D_N$ by at least $a>0$ integral, then $XE_n=E_{n-a}XE_n$. In
particular $|XE_n|_p=|E_nX^{\ast}E_{n-a}|_p\le|X^{\ast}E_{n-a}|_p$. Since the projections $E_n$ increase, we may apply
\eqref{eq:6.3} to $b_n=|X^{\ast}E_n|^p_p$ with $j=-a$. This gives
\begin{equation}\label{eq:6.4}
  \Vert X\Vert_{p,N}\le q^{a/p}\Vert X^{\ast}\Vert_{p,N}.
\end{equation}
For $p\ge2$ the identity $XX^{\ast}=[X,X^{\ast}]+X^{\ast}X$ gives
\[
  |X^{\ast}E_n|^2_p=|E_nXX^{\ast}E_n|_{p/2}\le|[X,X^{\ast}]E_n|_{p/2}+|XE_n|^2_p.
\]
Use the weighted $\ell^{p/2}$ triangle inequality followed by \eqref{eq:6.4} to get
\begin{equation}\label{eq:6.5}
  (1-q^{2a/p})\Vert X^{\ast}\Vert^2_{p,N}\le\Vert[X,X^{\ast}]\Vert_{p/2,N}.
\end{equation}
Thus the factor $1-q^{2a/p}$ in \eqref{eq:6.5} is obtained from
the decrease in the $D_N$ degree. In applying this estimate we
group together the $L(j)$ for which $m\le j<2m$. Each of these
operators decreases $D_N$ by at least $m-4$.

\begin{lemma}\label{thm:6.4}
Let $p\ge2$ and $J\ge1$ be integers. For an interval $I$ of integers in $[0,J]$ and either
choice of sign,
\[
  \Vert\sum_{j\in I}L(\pm j)\Vert_{p,N}\le C_K\bigl(\beta^{-2}+J^2+pJ/\beta\bigr).
\]
\end{lemma}

\begin{proof}
Denote the maximum of the left sides over $I$ and the two signs by $R_p$. For $[b,d]\subset[m,2m)\cap [1,J]$
put $X=\sum^d_{j=b}L(j)$. By Lemma~\ref{thm:6.1}, $X$ lowers $D_N$ by at least $m-4$. For $m\ge8$, \eqref{eq:6.4} and
\eqref{eq:6.5} give
\[
  \Vert X\Vert^2_{p,N}\le\Vert X^{\ast}\Vert^2_{p,N}\le C(1+p/(\beta m))\Vert[X,X^{\ast}]\Vert_{p/2,N}\le C(m^2+pm/\beta)(R_p+m^2).
\]
Indeed, take $a=m-4\ge m/2$ in \eqref{eq:6.5} and use
$(1-q^{2a/p})^{-1}\le1+p/(2a\beta)$, which follows from
$e^x\ge1+x$. The commutator calculation in the proof of
\eqref{eq:5.11}, together with
$\Vert Y\Vert_{p/2,N}\le\Vert Y\Vert_{p,N}$, gives
$\Vert[X,X^\ast]\Vert_{p/2,N}\le Cm^2(R_p+m^2)$.

For $0\le j<8$ we use $\Vert L(\pm j)u\Vert\le C\Vert(1+H)u\Vert$.
Squaring and restricting to $E_nV$ gives the corresponding
inequality for the positive matrices
$E_nL(\pm j)^\ast L(\pm j)E_n$ and $CE_n(1+H)^2E_n$. Comparing
their eigenvalues and using Lemma~\ref{thm:6.3} gives
$\Vert L(\pm j)\Vert_{p,N}\le C_K(\beta^{-2}+p/\beta)$.
Splitting an interval at the powers of two, the remaining
contributions are bounded by the sum of
$C(m+\sqrt{pm/\beta})\sqrt{R_p+J^2}$ over powers of two
$m\le J$. Consequently
\[
  R_p\le C_K(\beta^{-2}+p/\beta)+C(J+\sqrt{pJ/\beta})\sqrt{R_p+J^2},
\]
To finish the proof set $D=J+\sqrt{pJ/\beta}$. Using
$\sqrt{R_p+J^2}\le\sqrt{R_p}+J$ and
$CD\sqrt{R_p}\le R_p/2+C^2D^2/2$, we get the desired bound
as $D^2\le2(J^2+pJ/\beta)$ and $J\ge1$.
\end{proof}

\begin{proof}[Proof of Proposition~\ref{thm:6.2}]
Let $r=\epsilon\beta$ where $0<\epsilon\le1/8$ will be chosen
independently of $N$. By \eqref{eq:5.6} the first coefficient and
the total variation of the coefficients on the $l$th consecutive
interval of length $\lceil1/r\rceil$ are bounded by $Cr^22^{-l}$.
The sign $(-1)^j$ is removed by conjugation with $(-1)^H$, which
commutes with the projections $E_n$. Summation by parts and
Lemma~\ref{thm:6.4} give
\begin{equation}\label{eq:6.6}
  \Vert A_r\Vert_{p,N}\le C_Kr^2\sum^U_{l=0}2^{-l}\Bigl(\beta^{-2}+(l+1)^2/r^2+p(l+1)/(r\beta)\Bigr)\le C'_K(1+\epsilon p).
\end{equation}
The terms with index above $U$ vanish on $P_UV$. Every term preserves $P_UV$ and raises $D_N$ by at
most four. Thus for $j\ge1$,
\[
  A^j_rE_n=(E_{n+4j}A_rE_{n+4j})^jE_n,\qquad|A^j_rE_n|_2\le|A_rE_{n+4j}|^j_{2j}
\]
by the matrix product inequality above. The first equality follows by inserting $E_{n+4j}$ between
successive factors, since after $i$ factors the image is in $E_{n+4i}V$. Squaring, summing with weights
$w_n$, and applying \eqref{eq:6.3} with shift $4j$ gives
\[
  \tau((A^j_r)^{\ast}A^j_r)^{1/2}\le q^{-2j}\Vert A_r\Vert^j_{2j,N}\le\bigl(C''_K(1+2\epsilon j)\bigr)^j.
\]
All constants here are independent of $\epsilon$ and $j$.

On a joint orthonormal eigenbasis of $B,H$ in $V_{\le U}$ denote the probability weights of $\tau$ by $p_u$.
With $J=J(r,U)$ in \eqref{eq:5.16}, Cauchy--Schwarz gives
\[
  \sum_up_uF_r(u)\le C_1\left(1+\sum^J_{j=1}\frac{\bigl(C_2C''_K(1+2\epsilon j)\bigr)^j}{j!}\right).
\]
Choose $\epsilon$ so small that $6C_2C''_K\epsilon<1/4$.
Since $j!\ge(j/3)^j$, the $j$th summand is bounded by
\[
       \left(3C_2C''_K/j+6C_2C''_K\epsilon\right)^j\le2^{-j}
\]
for $j$ sufficiently large, independently of $J$ and $N$.
It follows that $\sum_u p_uF_r(u)\le C_K$. Now $u$ is
homogeneous, so $F_r((-1)^Hu)=F_r(u)$ and
$(Y(a,1)u,u)=(o(a)u,u)$. By \eqref{eq:5.17},
\[
 |\tau(o(a))|
 \le\sum_u p_u|(Y(a,1)u,u)|
 \le C_dr^{-d}\Vert a\Vert\sum_u p_uF_r(u)
 \le C_{a,K}\beta^{-d}.
\]
This proves the proposition.
\end{proof}

% ----------------------------------------------------------------------
\section{The circle product and \texorpdfstring{$C_2$}{C2}-cofiniteness}\label{sec:7}
We continue to assume \eqref{eq:1.1} and $\dim R_V=\infty$.
By Proposition~\ref{thm:6.2} and Lemma~\ref{thm:6.3} the functionals
$\ell_\beta$ constructed in Section~\ref{sec:6} satisfy (i) of
Proposition~\ref{thm:4.2}. It remains to prove that
$\ell_\beta(a\diamond b)$ tends to zero for $a,b\in V$.

We indicate how the change of variable in Section~\ref{sec:4.2}
arises. The leading term of $a\diamond b$ is $a_{-2}b$.
By \eqref{eq:4.2} its zero mode can be expressed, up to terms of
lower weight, as a sum of products of two modes of opposite degrees.
Interchanging the two modes under the trace introduces the factor
$q^m/(1-q^m)$ and a commutator. The commutator is a sum of zero
modes of $a_jb$ for $j\ge0$. We will see that their coefficients
in the limit are precisely the negatives of the coefficients of
the regular part of $\nu^2e^{\nu z}/(e^{\nu z}-1)^2$. This accounts
for all the remaining terms of $a\diamond b$.

Write $\Vert X\Vert^2_{\tau}=\tau(X^{\ast}X)$ and $\ell_{\beta}(a)=\beta^d\tau(o(a))$ for $a\in V_d$. The next estimate uses the same star
product which gave successive squaring in Section~\ref{sec:4}.

\begin{lemma}\label{thm:7.1}
For $a\in V_d$,
\begin{equation}\label{eq:7.1}
  \sum_{m>0}(1+\beta m)\bigl(\Vert o_{-m}(a)\Vert^2_{\tau}+\Vert o_m(a)^{\ast}\Vert^2_{\tau}\bigr)\le C_{a,K}\beta^{-2d}.
\end{equation}
\end{lemma}

\begin{proof}
Apply $\tau$ to \eqref{eq:4.3}. Since every component of
$a^\dagger\ast a$ has weight at most $2d$, \eqref{eq:6.2}
gives the asserted bound without the factor $\beta m$. Apply the
same argument to $Ta$ of weight $d+1$. By the derivative property
$o_{\mp m}(Ta)=-(d\pm m)o_{\mp m}(a)$. Thus
\[
 \sum_{m>0}\bigl((d+m)^2\Vert o_{-m}(a)\Vert_\tau^2+
 (d-m)^2\Vert o_m(a)^\ast\Vert_\tau^2\bigr)
 \le C_{a,K}\beta^{-2d-2}.
\]
Now use $m^2\le2(d\pm m)^2+2d^2$ and $\beta m\le1+\beta^2m^2$.
\end{proof}

\subsection{Two scalar identities}\label{sec:7.1}
Recall that $q=e^{-\beta}$ and $U=\lceil\beta^{-4}\rceil$. Write $\zeta(l)=\sum_{j\ge1}j^{-l}$ for
$l>1$.

\begin{lemma}\label{thm:7.2}
For every fixed positive integer $l$ we have
\begin{equation}\label{eq:7.2}
  \lim_{\beta\downarrow0}\beta^{l+1}\sum^U_{m=1}\frac{m^lq^m}{1-q^m}=l!\zeta(l+1).
\end{equation}
Moreover, for $\nu=2\pi i$,
\begin{equation}\label{eq:7.3}
  \frac{\nu^2e^{\nu z}}{(e^{\nu z}-1)^2}=\frac{1}{z^2}+2\sum_{\substack{j\ge0\\ j\mathrm{\,even}}}(j+1)\zeta(j+2)z^j.
\end{equation}
\end{lemma}

\begin{proof}
The sum on the left of \eqref{eq:7.2}, including the factor $\beta^{l+1}$, is the Riemann sum of $x^l/(e^x-1)$
with step $\beta$ and last point $\beta U$. The function extends continuously to zero and is bounded by
$C_le^{-x/2}$ for $x\ge1$. Hence the tails of the sums are uniformly small. Expanding $(e^x-1)^{-1}$ as
$\sum_{k\ge1}e^{-kx}$ gives
\[
  \int^{\infty}_0 \frac{x^l}{e^x-1}dx=\sum_{k\ge1}\int^{\infty}_0  x^le^{-kx}dx=l!\sum_{k\ge1}k^{-l-1}.
\]
For \eqref{eq:7.3} use the partial fraction expansion $\pi^2/\sin^2(\pi z)=\sum_{m\in\mathbb{Z}}(z+m)^{-2}$. Indeed the difference
is entire and periodic and tends uniformly to zero as $|\operatorname{Im}z|\to\infty$ on $0\le\operatorname{Re}z\le1$. For the sum
this follows by splitting at $|m|=2+|\operatorname{Im}z|$. Liouville's theorem gives equality. Pair the terms
with indices $m,-m$ and expand at zero.
\end{proof}

\subsection{Commuting two modes under the trace}\label{sec:7.2}

\begin{proposition}\label{thm:7.3}
For $a,b\in V$, $\lim\limits_{\beta\downarrow0}\ell_{\beta}(a\diamond b)=0$ along the sequence in \eqref{eq:6.1}.
\end{proposition}

\begin{proof}
\proofstep{The contribution of $a_{-2}b$}

Take $a\in V_d,b\in V_e$. The component of $a\circ b$ of degree $d+e+1$ is $a_{-2}b$. By \eqref{eq:4.2} and \eqref{eq:6.2},
\begin{equation}\label{eq:7.4}
  \ell_{\beta}(a_{-2}b)=\beta^{d+e+1}\sum^U_{m=1}m\tau\bigl(o_m(a)o_{-m}(b)-o_m(b)o_{-m}(a)\bigr)+O(\beta).
\end{equation}
\proofstep{Interchanging two modes}
There are two sources of error in using cyclicity. The trace is
cut off at weight $U$ and its weight is $q^{D_N}$ instead of
$q^H$. We consider the two errors separately.

Write $A=o_m(a)$, $C=o_{-m}(b)$ and $G=q^{-f_N(B)}$. Cyclicity between the levels $h$ and $h+m$ gives
\begin{equation}\label{eq:7.5}
  q^m\tau(CA)=\tau(G^{-1}AGC)+E_m,\qquad E_m=\frac{q^m}{Z}\sum_{U-m<h\le U}\operatorname{Tr}_{V_h}(q^{D_N}CA).
\end{equation}
Indeed, for $h+m\le U$, the contribution on the left before division by $Z$ is
\[
  q^{h+m}\operatorname{Tr}_{V_h}(GCA)=q^{h+m}\operatorname{Tr}_{V_{h+m}}(AGC).
\]
This is the corresponding summand on the right since $q^{D_N}=q^HG$. For $h+m>U$ we have
$D_N+m>U-N$ on $V_h$. By \eqref{eq:5.15} the norms of the two modes between the indicated spaces are
bounded by fixed powers of $1+2U$. Thus, uniformly in $1\le m\le U$,
\[
  |E_m|\le C_{a,b,K}(1+U)^l2^{C_0\sqrt{U}}e^{-\beta(U-N)}=O(e^{-1/(2\beta^3)})
\]
for some constant $l$, by \eqref{eq:1.1} and $Z\ge1$.

Rearrange \eqref{eq:7.5} as
\[
  \tau(AC)=\frac{q^m\tau([C,A])}{1-q^m}-\frac{\tau((G^{-1}AG-A)C)+E_m}{1-q^m}.
\]
In a joint orthonormal basis for $H,B$, the nonzero entries of $A$ connect $B$ degrees differing by at
most $d$. Thus the entries of $G^{-1}AG-A$ are those of $A$ multiplied by numbers of modulus at most
$q^{-2d}-1\le C_d\beta$. Cauchy--Schwarz gives
\[
  |\tau((G^{-1}AG-A)C)|\le C_d\beta\Vert A^{\ast}\Vert_{\tau}\Vert C\Vert_{\tau}.
\]
Apply this argument with $a,b$ interchanged as well. As $\beta m/(1-q^m)\le1+\beta m$, the error from $G$
in \eqref{eq:7.4} is bounded, for the product $AC$, by
\[
  C_d\beta^{d+e+1}\sum^U_{m=1}(1+\beta m)\Vert o_m(a)^{\ast}\Vert_{\tau}\Vert o_{-m}(b)\Vert_{\tau}=O(\beta)
\]
by Cauchy--Schwarz and \eqref{eq:7.1}. The same holds in the other order. The sum of the boundary
errors is exponentially small, since the other factors are bounded by powers of $\beta^{-1}$.

\proofstep{Cancellation of the remaining terms} The mode formula gives
\[
  [o_{\pm m}(a),o_{\mp m}(b)]=\sum_{j\ge0}\binom{d-1\mp m}{j}o(a_jb).
\]
The first term in \eqref{eq:7.4} contributes $[o_{-m}(b),o_m(a)]$, and the second contributes $-[o_{-m}(a),o_m(b)]$.
Since $\operatorname{wt}(a_jb)=d+e-j-1$, the resulting coefficient of $\ell_{\beta}(a_jb)$ is
\[
  -\beta^{j+2}\sum^U_{m=1}\frac{mq^m}{1-q^m}\Biggl(\binom{d-1-m}{j}+\binom{d-1+m}{j}\Biggr).
\]
The polynomial obtained by multiplying the expression in parentheses
by $m$ has zero constant term. The coefficient of $m^{j+1}$ is
$(1+(-1)^j)/j!$. By \eqref{eq:7.2}, the term $m^l$ with
$1\le l\le j$ contributes $O(\beta^{j+1-l})$. The term of degree
$j+1$ has limit $-(1+(-1)^j)(j+1)\zeta(j+2)$. As only finitely
many $a_jb$ are nonzero for $j\ge0$ and their $\ell_\beta$ values
are bounded by \eqref{eq:6.2}, we obtain
\[
 \ell_\beta(a_{-2}b)
   =-2\sum_{\substack{j\ge0\\ j\ {\rm even}}}
        (j+1)\zeta(j+2)\ell_\beta(a_jb)+o(1).
\]
On the other hand, taking the residue in the definition of
$a\diamond b$ and using \eqref{eq:7.3} gives
\[
 a\diamond b=a_{-2}b+
      2\sum_{\substack{j\ge0\\ j\ {\rm even}}}(j+1)\zeta(j+2)a_jb.
\]
The two formulas give $\ell_\beta(a\diamond b)=o(1)$, as desired.
\end{proof}

We can now complete the proof of Proposition~\ref{thm:1.4} subject
to the growth condition \eqref{eq:1.1}.

\begin{corollary}\label{thm:7.4}
Suppose that $V$ satisfies \eqref{eq:1.1}. If $[\omega]$ is algebraic in $A(V)$, then $V$ is $C_2$-cofinite.
\end{corollary}

\begin{proof}
If $\dim R_V=\infty$, for each sufficiently large $K$ we have constructed the traces in \eqref{eq:6.1} for a
sequence of $N$ tending to infinity. Proposition~\ref{thm:6.2} and Lemma~\ref{thm:6.3} give (i) of Proposition~\ref{thm:4.2}, and
Proposition~\ref{thm:7.3} gives (ii). This contradicts algebraicity.
\end{proof}

In particular, by Lemma~\ref{thm:4.3} the proof is complete if
$V$ is strongly finitely generated. We have used the assumption
$\dim R_V=\infty$ only to choose the sequence of $N$ in
Section~\ref{sec:6.2}. In the next three sections we assume the
algebraicity of $[\omega]$ and prove \eqref{eq:1.1} independently
of the construction of the traces.

% ----------------------------------------------------------------------
\section{Positivity of a two-point function}\label{sec:8}
We begin the proof of Proposition~\ref{thm:1.5}. We first explain
how the problem of estimating $\dim V_n$ leads to a question on
the positivity of a two-point function.

Let $g$ be the transposition of the two factors of $V\otimes V$.
The $g$-twisted $V\otimes V$-module associated to $V$ has a one
dimensional lowest weight space. Its matrix coefficient on this
space gives a linear functional on $(V\otimes V)^{\langle g\rangle}$.
Denote by $f_n$ the vector representing the restriction of this
functional to the homogeneous subspace of weight $n$. The series
\[
                     S(y)=\sum_{n\ge0}\Vert f_n\Vert^2y^n
\]
will be related to the graded dimension of $V$ in
Theorem~\ref{thm:10.1}. In Section~\ref{sec:9} we express a
matrix whose entries involve $S(y)$ as a matrix of vacuum
expectations of products of two vertex operators, one at $1$
and the other at $-1$. Its positivity is the main ingredient in
the estimate for $S(y)$.

The question we consider in this section can be stated for any
simple unitary vertex operator algebra $A$. If two commuting
operators are positive, their product is positive. We would like
to apply this elementary fact to the two vertex operators. There
is a difficulty in doing this. We know positivity on finite sums
of homogeneous subspaces, but inserting a projection between the
two vertex operators can destroy locality.

Let $A$ be a simple unitary vertex operator algebra of central charge $c_A$. For $a,b\in A$ put
\[
  \Phi(a,b)=(Y(a,1)Y(b,-1)\mathbf{1},\mathbf{1})
\]
by rationality. For $D>1$ set
\[
  \widehat{A}_D=\{a\in\textstyle\prod_{d\ge0}A_d\mid |a|_D=\sum_{d\ge0}D^d\Vert\Pi_da\Vert<\infty\}.
\]
The estimates below extend $\Phi$ and the compressed vertex operators in the next proposition to $\widehat{A}_D$
by absolute convergence for $D$ sufficiently large.

For $0\le t<1$ consider the changes of variable at $p=\pm1$ given by
\begin{equation}\label{eq:8.1}
  \rho(z)^2=\frac{z^2+t}{1+tz^2},\quad\rho(p)=p,\quad R_p(t)=\mathcal{U}(\rho(p+y)-p),\quad\epsilon=\rho'(p)=\frac{1-t}{1+t}.
\end{equation}
Note that $R_{-1}(t)=\sigma R_1(t)\sigma$ for $\sigma=(-1)^H$.

\begin{proposition}\label{thm:8.1}
There is a $D>1$ with the following property. Let $a_{ij},b_{ij}\in\widehat{A}_D$ for $1\le i,j\le m$.
Suppose that for $t$ arbitrarily close to one, both matrices
\[
  \bigl(P_nY(R_1(t)a_{ij},1)P_n\bigr)_{i,j},\qquad\bigl(P_nY(R_{-1}(t)b_{ij},-1)P_n\bigr)_{i,j}
\]
are positive semidefinite on $\mathbb{C}^m\otimes A_{\le n}$ for every $n$. Then $\bigl(\Phi(a_{ij},b_{ij})\bigr)_{i,j}$ is positive semidefinite.
\end{proposition}

To see what has to be proved, suppose first that the two matrices
were bounded positive operators $\mathcal X,\mathcal Y$ whose
entries commute with one another across the two matrices. Let them
act on separate copies of $\mathbb C^m$ and on the same space of
vectors. For $\zeta=\sum_i c_ie_i\otimes e_i\otimes v$ we would have
\[
 \sum_{i,j}\bar c_i c_j(X_{ij}Y_{ij}v,v)
 =(\mathcal X\mathcal Y\zeta,\zeta)
 =(\mathcal Y\mathcal X^{1/2}\zeta,\mathcal X^{1/2}\zeta)\ge0.
\]
In fact it suffices that the last equality hold in the limit on
the particular vectors used to compute the vacuum expectation.

We construct finite matrices for which this argument works. The
main idea is to write a weight $h$ as $i+j$ and let the modes of
the first and second vertex operators change $i$ and $j$,
respectively. Locality then gives the simple identity
\eqref{eq:8.7}. Lemma~\ref{thm:8.2} allows us to interchange the
two matrices and Lemma~\ref{thm:8.3} recovers the vacuum expectation.
We first give the estimates needed to pass to the limit. It is
important that the constants in the exponential bounds in the
weights of $a,b$ be independent of $t$.

\subsection{Changing the coordinate}\label{sec:8.1}
We first estimate the action of $R_p(t)$ on a homogeneous vector.
As $t$ tends to one the derivative $\epsilon$ tends to zero. We
will use the factor $\epsilon^e$ on the component of weight $e$ to
offset the factor $r^{-e}$ in \eqref{eq:5.15}. More precisely,
for $a\in A_d$ and $0\le e\le d$ we have
\begin{equation}\label{eq:8.2}
  \Vert\Pi_eR_p(t)a\Vert\le\epsilon^eC^d\Vert a\Vert.
\end{equation}
We give the details since the estimate is needed for all $d$.
Write $\rho(p+y)-p=\epsilon k(y)$. Then
$k(y)=y+\sum_{j>0}k_jy^{j+1}$ with $|k_j|\le C_1^j$ uniformly in
$t$. Indeed, in the binomial expansion one can first use
$\rho(z)^2-1=(1-t)(z^2-1)/(1+tz^2)$ and cancel the factor
$1-t$ against the one in $\epsilon$. The remaining series at
$p$ have a common positive radius of convergence. For
$k_s(y)=s^{-1}k(sy)$ use $\dot{k}_s\circ k^{-1}_s=\sum_{j>0}c_js^{j-1}y^{j+1}$. Lagrange inversion gives $|c_j|\le C^j_2$.
Indeed in $[y^i](y/k(y))^m$ the binomial expansion is bounded by $C^{i+m}_3$, which suffices for the inverse
and the composition. Conjugate the action of $k_s$ by $\eta^{-H}$ on the left and $\eta^H$ on the right. Its
formal derivative is left multiplication by $\sum_{j>0}c_js^{j-1}\eta^jL(j)$, whose sum of coefficient norms on
$A_{\le d}$ is at most $C_4(1+d)$ for fixed small $\eta>0$. Here $\Vert L(j)P_d\Vert\le C(j+1)^2(1+d)$ by adjunction
and the commutator in steps of $j$. In the coefficient recursion, a word of length $m$ has denominator
the product of the successive partial sums of its positive indices, at least $m!$. Only $m\le d$ occurs.
The bound follows by summing $(C_4(1+d))^m/m!$, undoing the conjugation and applying $\epsilon^H$.

Let $a_t=R_p(t)a$. For fixed $\alpha>0$, take $r=\delta\epsilon$ in \eqref{eq:5.15}, with $\delta>0$ sufficiently small in terms
of $\alpha$. The factor $\epsilon^e$ in \eqref{eq:8.2} cancels the factor $\epsilon^{-e}$ for the component of weight $e$. Summing over
$0\le e\le d$ gives
\begin{equation}\label{eq:8.3}
  \Vert P_nY(a_t,p)P_n\Vert\le C_{\alpha}B^d_{\alpha}2^{\alpha\epsilon n}\Vert a\Vert.
\end{equation}
This is unchanged by conjugation with $z^H$ for $|z|=1$.

For $a\in A_d,b\in A_e$, transformed at $1,-1$ respectively, use the rational product
\[
  C_t(z)=z^HY(a_t,1)z^{-H}Y(b_t,-1),\qquad D_t(z)=((1+z)/2)^lC_t(z),\qquad l=d+e.
\]
The coefficient of $z^m$ in the first field is $o_m(a_t)$.
As the weights in $a_t,b_t$ are at most $d,e$, respectively,
$(1+z)^l$ clears the pole at $z=-1$. Thus the two orders of the
fields give the same coefficients in $D_t(z)$. In the order
displayed, the degree of the left mode is at most $n$ after
projection onto $A_{\le n}$, since the intermediate weight is
nonnegative. In the reverse order the right mode has degree at
least $-n$. It follows that $P_nD_t(z)P_n$ is a Laurent polynomial
with powers from $-n$ to $n+l$. We claim that for every $\alpha>0$
and $|z|=1$,
\begin{equation}\label{eq:8.4}
  \Vert P_nD_t(z)P_n\Vert+\frac{\Vert P_nzD'_t(z)P_n\Vert}{1+n+l}\le C_{\alpha}B^{d+e}_{\alpha} 2^{\alpha\epsilon n}\Vert a\Vert\Vert b\Vert.
\end{equation}
In fact put $m=n+l+1$. Insert $P_{4m}$ between the two fields in the original order. Coefficients
through the range $[-2m,2m]$ are unchanged since the intermediate weight is determined by the
first shift. On this finite product use the multiplier $2(1-|k|/(2m))_{+}-(1-|k|/m)_{+}$ on the
powers $z^k$. It is one on $[-m,m]$, zero outside $[-2m,2m]$ and increases the supremum by at most
three. Each triangular multiplier is an average of rotations with kernel $|1+\cdots+z^{m-1}|^2/m$ for
the respective length. Its integral for normalized circle measure is one. Apply \eqref{eq:8.3} with a smaller
exponent and absorb $2^{O_{\alpha}(\epsilon l)}$ into $B^{d+e}_{\alpha}$. The multiplier commutes with $z\partial_z$ and differentiation of
the finite product costs a factor at most $Cm$ from the two powers of $z^H$ and the scalar factor.
This proves \eqref{eq:8.4}. At $t=0$, $n=0$, $z=1$ we obtain the promised bound $|\Phi(a,b)|\le CB^{d+e}\Vert a\Vert\Vert b\Vert$.

\subsection{The vacuum vector in the new coordinate}\label{sec:8.2}
The change of variable \eqref{eq:8.1} fixes $1$ and $-1$, but it
changes the vacuum vector. We now determine the corresponding
vector $\xi_t$ and show that its components of weight greater than
$U/\epsilon$ make a uniformly small contribution when $U$ is large.

Put $P=L(-2)/2$, $Q=L(2)/2$, $D_0= H/2+c_A/16$
and
\[
  \xi_t=(1-t^2)^{c_A/16}\sum_{j\ge0}\frac{t^j}{j!}P^j\mathbf{1}.
\]
We claim that $\Vert\xi_t\Vert=1$ and that for some $C,\gamma>0$ independent of $t$,
\begin{equation}\label{eq:8.5}
  \Vert(1-P_n)\xi_t\Vert\le C2^{-\gamma\epsilon n},\qquad(C_t(1)\xi_t,\xi_t)=\Phi(a,b).
\end{equation}
Indeed $P^{\ast}=Q$, $[Q,P]=2D_0$ and $[D_0,P]=P$ give
\[
  QP^j\mathbf{1}=j(c_A/8+j-1)P^{j-1}\mathbf{1},\qquad\sum_{j\ge0}\frac{\Vert P^j\mathbf{1}\Vert^2}{(j!)^2}x^j=(1-x)^{-c_A/8}.
\]
Take $x=t^2$ for the norm. For the tail replace $t^2$ by $(1+t^2)/2$ in the sum. The squared tail is at
most $2^{c_A/8}(2t^2/(1+t^2))^{\lfloor n/2\rfloor}$. This gives the first assertion since $2t^2/(1+t^2)\le1-\epsilon$.

To prove the second assertion put $s=\operatorname{arctanh}t$
and $\mathcal U_t=\exp(s(P-Q))$. These expressions are first
understood formally. Since $P^\ast=Q$ we have
$\mathcal U_t^\ast\mathcal U_t=1$. Moreover the above formula
for $QP^j\mathbf1$ gives
\[
 Qe^{tP}\mathbf1
   =\left(\frac{c_A}{8}t+t^2P\right)e^{tP}\mathbf1 .
\]
Using $dt/ds=1-t^2$, we obtain
$d\xi_t/ds=(P-Q)\xi_t$ and $\xi_0=\mathbf1$. Hence
$\mathcal U_t\mathbf1=\xi_t$. The vector field corresponding
to $P-Q$ is $(z^{-1}-z^3)/2$. The square $w$ of its flow
satisfies $dw/ds=1-w^2$, giving precisely
\eqref{eq:8.1}. At each fixed point $p$ the commutator with $Y(a,p)$ acts on $a$ by
\[
  \sum_{j\ge0}\Biggl([y^{j+1}]\frac{(p+y)^{-1}-(p+y)^3}{2}\Biggr)L(j).
\]
Consequently conjugation by $\mathcal{U}_t$ acts on the two entries by $R_1(t)$ and $R_{-1}(t)$. This also holds in the
rational product, since the commutator acts on the two factors separately before specialization at
$1,-1$. This proves the second identity in \eqref{eq:8.5} formally. For fixed $a,b$ the coordinate coefficients are
rational in $t$ with denominators powers of $1+t$. The original products compressed at weight $n$ have
polynomial growth in $n$, by the preceding multiplier argument using \eqref{eq:5.15} with $r=1/(8(n+1))$.
Thus the scalar series is absolutely convergent for $0\le t<1$.

For $U\ge1$ put $n=\lfloor U/\epsilon\rfloor$ and $\xi=P_n\xi_t$. We obtain the uniform estimate
\begin{equation}\label{eq:8.6}
  |(C_t(1)\xi,\xi)-\Phi(a,b)|\le CB^{d+e}2^{-\gamma U/2}\Vert a\Vert\Vert b\Vert.
\end{equation}
To see this, add the remaining weights in blocks of length $\lceil1/\epsilon\rceil$. A block starting at $j$ paired
with itself or all preceding weights contributes at most $CB^{d+e}2^{-(\gamma-\alpha)\epsilon j}\Vert a\Vert\Vert b\Vert$, by \eqref{eq:8.4} and \eqref{eq:8.5}.
Take $\alpha<\gamma/2$ and sum the geometric series.

\subsection{Splitting a weight into two integers}\label{sec:8.3}
We next deal with the problem concerning locality mentioned at
the beginning of this section. In a matrix entry of a product
we want the initial and final indices to determine the intermediate
index. We therefore keep the two changes of weight separate.

For each $h\ge0$ take a copy of $A_h$ for every pair
$(i,j)\in\mathbb Z^2$ with $i+j=h$. The indices $i,j$ need not
be nonnegative. Let $S$ send the copy at $(i,j)$ identically
onto that at $(i+1,j-1)$. In the following calculation $S$
denotes this shift. Denote by $X$ and $Y$ the matrices obtained
from $Y(a_t,1)$ and $Y(b_t,-1)$, respectively, by assigning the
mode of degree $m$ in the first field to the map from $(i,j)$ to
$(i+m,j)$, and that of degree $m$ in the second field to the map
from $(i,j)$ to $(i,j+m)$.
Both matrices commute with $S$. Each entry of either ordered product is defined with just one
intermediate pair of indices. For labels of weights $d,e$ before the coordinate change, locality says
exactly
\begin{equation}\label{eq:8.7}
  (XY-YX)(1+S)^{d+e}=0
\end{equation}
as a matrix on finite inputs. Indeed the entry for a fixed change of $i$ is the corresponding Laurent
coefficient of the commutator used in $C_t(z)$. Multiplying on the right by $S$ shifts this coefficient
by one. For example, for a normalized Heisenberg current at $1,-1$ the two vacuum coefficients
are the expansions of $-z/(1+z)^2$ at infinity and at zero. Multiplication by $(1+z)^2$ gives $-z$ in
both orders.

Fix $R\ge1$ and put $f_R(k)=\min(1,(2-\epsilon|k|/R)_{+})$, $J_R=f_R(i)f_R(j)$. Use the finite box
$|\epsilon i|,|\epsilon j|\le2R$, with projection $P^{\square}_R$. Define finite matrices, extended by zero, by
\[
  X_R=P^{\square}_Rf_R(i)Xf_R(i)P^{\square}_R,\qquad Y_R=P^{\square}_Rf_R(j)Yf_R(j)P^{\square}_R.
\]
At fixed $j$ the first is just a weighted compression of the original field. The same holds at fixed $i$ for
the second. The two preserve matrix positivity and have norms bounded by \eqref{eq:8.3} with $n=\lfloor4R/\epsilon\rfloor$.
For example, in a product from $(i,j)$ to $(i',j')$ the intermediate index in $XY$ must be $(i,j')$, and
in $YX$ it must be $(i',j)$. An intermediate weight below zero contributes zero in either calculation.
Thus
\begin{equation}\label{eq:8.8}
  X_RY_R=J_RXYJ_R,\qquad Y_RX_R=J_RYXJ_R.
\end{equation}
Indeed the four cutoff factors in either product are exactly $f_R(i)f_R(j)f_R(i')f_R(j')$.

\begin{lemma}\label{thm:8.2}
Let $v=v_{\epsilon}$ be a family in the original box of bounded norm with $\Vert(1-S)v\Vert=o(1)$
as $\epsilon$ decreases to zero. For fixed $R$ and any fixed word $W$ in matrices $X_R,Y_R$ formed from a fixed
finite list of labels in $\widehat{A}_D$,
\[
  \Vert[X_R,Y_R]Wv\Vert=o(1).
\]
\end{lemma}

\begin{proof}
We first check that a fixed product $W$ preserves the property
of being nearly invariant under $S$. The projection in the index
which is kept fixed has a sharp boundary. To avoid this boundary,
replace $P^{\square}_R$ on both sides of $X_R$ by $f_{3R}(j)$,
and on both sides of $Y_R$ by $f_{3R}(i)$. Denote the resulting
matrices by $\widetilde X_R,\widetilde Y_R$. They leave the
original box invariant and
equal the original matrices on it. On the whole space their norms are uniformly bounded and
their commutators with $S$ have norm $O_R(\epsilon)$, by the first differences of the cutoffs and \eqref{eq:8.3} on
the enlarged box. These bounds hold on $\widehat{A}_D$ by choosing $D$ larger than the exponential base in
\eqref{eq:8.3}. Hence, commuting $S$ successively past the factors
of a fixed word $W$ and using the first difference estimate also
for $J_R$, we obtain
\[
 \Vert(1-S)J_RWv\Vert\le
 C_{R,W}\bigl(\Vert(1-S)v\Vert+\epsilon\Vert v\Vert\bigr)=o(1).
\]
Put $w=J_RWv$.

First let $a,b$ be homogeneous and put $l=d+e$. As $S$ is isometric, $B=(1+S)/2$ is a contraction.
By telescoping,
\[
  \Vert w-B^lw\Vert\le\sum^{l-1}_{j=0}\Vert B^j(1-B)w\Vert\le\tfrac{l}{2}\Vert(1-S)w\Vert.
\]
For small $\epsilon$, $w$ and $B^lw$ lie where $J_{4R}=1$. The commutator with cutoff $4R$ annihilates the second
vector by \eqref{eq:8.7} and \eqref{eq:8.8}. It is uniformly bounded on their difference. Multiply the result on the
left by $J_R$ to prove the assertion. For general entries, first retain finitely many weights in the two
entries of the commutator. Their discarded parts have arbitrarily small norm uniformly in $\epsilon$ for
fixed $R$ by \eqref{eq:8.3}. This proves the lemma.
\end{proof}

\subsection{Recovering the two-point coefficient}\label{sec:8.4}
For each $h$ we distribute the vector $\Pi_h\xi$ among the copies
of $A_h$ with coefficients $p_i$ independent of $h$. We require
$\sum_i|p_i|^2=1$ and a small first difference. The first condition
preserves the norm and the second allows us to apply
Lemma~\ref{thm:8.2}.

Fix $U,W\ge1$, $n=\lfloor U/\epsilon\rfloor$ and $L=\lceil W/\epsilon\rceil$. In the
first index choose a unit vector $p=(p_i)$ with $p_i$ proportional to $(1-|i|/L)_{+}$. Then $\Vert(1-S)p\Vert\le C/L$,
where $S$ shifts this index by one. With $\xi$ as in \eqref{eq:8.6} use the vector
\[
  v_{i,h-i}=p_i\Pi_h\xi\quad(0\le h\le n),\qquad v_{i,h-i}=0\quad(h>n).
\]
We have $J_Rv=v$ for $R=2(U+W+1)$, and $\Vert(1-S)v\Vert\le C/L$.

\begin{lemma}\label{thm:8.3}
For $a\in A_d,b\in A_e$, with constants independent of $U,W$, the expectation $(X_RY_Rv,v)$
differs from $\Phi(a,b)$ by at most
\begin{equation}\label{eq:8.9}
  CB^{d+e}\biggl(2^{-\gamma U/2}+2^{\alpha U}\frac{U+1}{W}\biggr)\Vert a\Vert\Vert b\Vert+o(1)
\end{equation}
for some fixed $\alpha>0$. Here $o(1)$ is for fixed $U,W,a,b$ as $\epsilon$ decreases to zero.
\end{lemma}

\begin{proof}
On the first input replace $v$ by $2^{-l}(1+S)^lv$, $l=d+e$. The cost is $o(1)$ by the norm bounds
for the box. The new input is still in $J_R=1$ for small $\epsilon$. Equation \eqref{eq:8.8} identifies the result with
the constant term of
\[
  |p(z)|^2(D_t(z)\xi,\xi),\qquad p(z)=\sum_ip_iz^i,\qquad|z|=1.
\]
For clarity, an entry of degree $k$ in the first index contributes
the factor $\sum_i p_i p_{i+k}$ after pairing with $v$. This is
$[z^{-k}]|p(z)|^2$ on the unit circle. The extra shift
$2^{-l}(1+S)^l$ multiplies the Laurent series by $2^{-l}(1+z)^l$
and so gives exactly $D_t(z)$. Moreover
\[
 \operatorname{ct}|p(z)|^2=\sum_i p_i^2=1,\qquad
 \operatorname{ct}|(1-z)p(z)|^2
     =\sum_i |p_i-p_{i-1}|^2\le C/L^2.
\]

By \eqref{eq:8.4}, integrating the derivative along the shorter arc from $1$ to $z$, we get
\[
  \Vert P_n(D_t(z)-D_t(1))P_n\Vert\le C_{\alpha}B^{d+e}_{\alpha} 2^{\alpha U}(1+n+l)|1-z|\Vert a\Vert\Vert b\Vert.
\]
Since $\operatorname{ct}(|1-z||p(z)|^2)\le C/L$ by Cauchy--Schwarz, this gives the second error in \eqref{eq:8.9}, using $\epsilon l\le1$
for small $\epsilon$ at fixed $d,e$. Finally $D_t(1)=C_t(1)$ and \eqref{eq:8.6} gives the first error.
\end{proof}

\begin{proof}[Proof of Proposition~\ref{thm:8.1}]
Choose $D$ larger than the exponential bases in \eqref{eq:8.3}, \eqref{eq:8.9} and the bound
on $\Phi$, for the fixed exponents used above. Let $\mathcal{X}=(X_{R,ij})$ and $\mathcal{Y}=(Y_{R,ij})$ be the two positive
matrices just constructed. Let them act on the first and second copies of $\mathbb{C}^m$, respectively, and on
the same space of pairs of indices. For $c_1,\ldots,c_m\in\mathbb{C}$ put $\zeta=\sum_ic_ie_i\otimes e_i\otimes v$. Then
\[
  (\mathcal{X}\mathcal{Y}\zeta,\zeta)=\sum_{i,j}\bar{c}_ic_j(X_{R,ij}Y_{R,ij}v,v).
\]
Fix $U,W$ and hence $R=2(U+W+1)$. We let $\epsilon$ tend to zero
through the values in the hypothesis. By \eqref{eq:8.3}, with
$n=\lfloor4R/\epsilon\rfloor$, and the choice of $D$, there is an
$M_R$ independent of $\epsilon$ such that
\[
 0\le\mathcal X,\mathcal Y\le M_R\operatorname{id}.
\]
Also $\Vert\zeta\Vert^2\le\sum_i|c_i|^2$. For each positive
integer $k$ we have
\[
 [\mathcal X^k,\mathcal Y]\zeta
 =\sum_{j=0}^{k-1}\mathcal X^{k-1-j}
 [\mathcal X,\mathcal Y]\mathcal X^j\zeta.
\]
Each entry of $[\mathcal X,\mathcal Y]$ is a commutator of an
entry of the first matrix with an entry of the second, since the
two matrices act on different copies of $\mathbb C^m$. Applying
Lemma~\ref{thm:8.2} to each summand gives
$\Vert[p(\mathcal X),\mathcal Y]\zeta\Vert=o(1)$ for every fixed
polynomial $p$.

For any $\delta>0$ choose a polynomial $p$ such that
$|\sqrt{x}-p(x)|<\delta$ for $0\le x\le M_R$. The same polynomial
works for all $\epsilon$. By the spectral theorem,
\[
 \Vert[\mathcal X^{1/2},\mathcal Y]\zeta\Vert
 \le\Vert[p(\mathcal X),\mathcal Y]\zeta\Vert
       +2\delta M_R\Vert\zeta\Vert.
\]
Taking the upper limit as $\epsilon$ tends to zero and then letting
$\delta$ tend to zero we see that the left hand side tends to zero.
Thus
\[
 \begin{aligned}
 (\mathcal X\mathcal Y\zeta,\zeta)
 &=(\mathcal Y\mathcal X^{1/2}\zeta,\mathcal X^{1/2}\zeta)
   +([\mathcal X^{1/2},\mathcal Y]\zeta,\mathcal X^{1/2}\zeta)\\
 &=(\mathcal Y\mathcal X^{1/2}\zeta,\mathcal X^{1/2}\zeta)+o(1).
 \end{aligned}
\]
The first term on the right is nonnegative.

Still keeping $U,W$ fixed, we apply Lemma~\ref{thm:8.3} to the
homogeneous components of $a_{ij},b_{ij}$ of weights at most $k$.
By \eqref{eq:8.3} and the bound on $\Phi$, the contribution of the
omitted terms tends to zero as $k$ tends to infinity, uniformly in
$\epsilon$ for this $R$. We may therefore first take the upper
limit as $\epsilon$ tends to zero for each fixed $k$ and then let
$k$ tend to infinity. The sum of the bounds in \eqref{eq:8.9}
converges since $D>B$. It follows that
\[
 \operatorname{dist}\biggl(\sum_{i,j}\bar c_i c_j\Phi(a_{ij},b_{ij}),
 [0,\infty)\biggr)
 \le C\biggl(2^{-\gamma U/2}+2^{\alpha U}\frac{U+1}{W}\biggr),
\]
where $C$ is independent of $U,W$. For fixed $U$ let $W$ tend to
infinity. The distance is then at most $C2^{-\gamma U/2}$. Letting
$U$ tend to infinity proves the proposition.
\end{proof}

% ----------------------------------------------------------------------
\section{The module associated to a transposition}\label{sec:9}
In this section we apply Proposition~\ref{thm:8.1} to the fixed
point vertex operator algebra of $V\otimes V$ under the
transposition. The main result is Proposition~\ref{thm:9.3}, which
gives an upper bound for the series $S(y)$ introduced in the
preceding section. There are two parts to the proof. We first use
the twisted module to obtain positivity of the matrix in
\eqref{eq:9.8} for points in two small intervals. We then use this
local result to estimate $S(y)$ for every $0\le y<1$.

\subsection{An exponential bound}\label{sec:9.1}
Throughout this section we assume that $[\omega]$ is algebraic in
$A(V)$. We first show that $\dim V_n\le C^{n+1}$ for some $C>0$.
This weaker estimate will allow us to start with convergent series
near the origin.

Let $p_0(X)=\prod_{i=1}^s(X-\lambda_i)$ be a monic polynomial
annihilating $[\omega]$. Put $v_0=\mathbf1$ and
$v_i=(\omega-\lambda_i\mathbf1)\ast v_{i-1}$ for $1\le i\le s$.
Then $v_s\in O(V)$ and we can write $v_s=\sum_j a^j\circ b^j$,
a finite sum with homogeneous $a^j,b^j$. Let $\mathcal B$ consist
of $\omega,\mathbf1$, the homogeneous components of the $v_i$,
and the $a^j,b^j$. Set
\[
       D(n)=\sum_{a\in\mathcal B,\ m\ge1}o_m(a)V_{n-m}
       \subset V_n.
\]
By \eqref{eq:4.1}, for $w\in V_n$ we have
$o(v_i)w\equiv(n-\lambda_i)o(v_{i-1})w\pmod{D(n)}$.
Induction gives $o(v_s)w\equiv p_0(n)w\pmod{D(n)}$. On the other
hand, \eqref{eq:4.2} applied to $\sum_j a^j\circ b^j$ gives
$o(v_s)w\in D(n)$. Thus $V_n=D(n)$ whenever $p_0(n)\ne0$. For
all sufficiently large $n$ it follows that
\[
               \dim V_n\le|\mathcal B|\sum_{l<n}\dim V_l .
\]
Applying this inequality successively to the partial sums of the
dimensions proves the assertion.

\subsection{The transposition}\label{sec:9.2}
Put $\widetilde{V}=V\otimes V$, let $g$ interchange the two factors and let $U=\widetilde{V}^{\langle g\rangle}$. We
write $T_g(V)$ for the permutation twisted module obtained from $V$ in \cite{BDM}, and put $W=T_g(V)|_U$.
Recall that the fixed point algebra $U$ is of CFT type, simple and unitary. Indeed the invariant
form restricts and the orthogonal complement of an ideal is a submodule. The vacuum line belongs
to one summand since the decomposition is graded and $U_0=\mathbb{C}\mathbf{1}_U$. That summand generates $U$.

\begin{proposition}\label{thm:9.1}
The $U$-module $W$ is unitary and isomorphic to its contragredient. The Virasoro
operators are
\begin{equation}\label{eq:9.1}
  L^W(j)=\tfrac{1}{2}L(2j)+\tfrac{c}{16}\delta_{j,0}\operatorname{id}.
\end{equation}
\end{proposition}

\begin{proof}
Unitarity is \cite[Lemma 10.12]{Gu}. For clarity, with $s(a)=a\otimes\mathbf{1}+\mathbf{1}\otimes a$ the formula of \cite[Theorem 3.9]{BDM}, in the coordinates of \cite[Section 10]{Gu}, is
\begin{equation}\label{eq:9.2}
  Y_W(s(a),z)=\sum_{\nu=\pm}Y_V\bigl(\mathcal{U}((h_{\nu})_z)a,h_{\nu}(z)\bigr),\qquad h_{\nu}(z)=\nu\sqrt{z}.
\end{equation}
Here $(h_{\nu})_z(y)=h_{\nu}(z+y)-h_{\nu}(z)$. The formula for $s(\omega)$ gives the nonconstant modes in \eqref{eq:9.1}. The
central term in $[L^W(1),L^W(-1)]$ gives the constant shift. The coefficients of the two coordinate
series in $z^{1/2}$ are real. Since $\phi$ commutes with the Virasoro modes, it intertwines $W$ with its
conjugate for the involution $(\phi\otimes\phi)|_U$ on these generators. They generate $U$ by
\[
  s(a)_{-1}s(b)-s(a_{-1}b)=a\otimes b+b\otimes a.
\]
The conjugate is the contragredient by unitarity.
\end{proof}

Let $t_0\in W$ be the unit vector corresponding to $\mathbf{1}\in V$. It is primary of weight $h=c/16$ by
\eqref{eq:9.1}. Define
\[
  F(u)=(Y_W(u,1)t_0,t_0),\qquad F(u)=(u,f_n)\quad(u\in U_n),\qquad S(y)=\sum_{n\ge0}\Vert f_n\Vert^2y^n.
\]
Here $f_n\in U_n$, $f_0=\mathbf{1}_U$. Extend $F$ to $\widetilde{V}$ by the projection $(1+g)/2$. Put
\[
  Z_V(q)=\sum_{d\ge0}(\dim V_d)q^d,\qquad P(q)=\prod_{n\ge1}(1-q^n)^{-1}.
\]

The following calculation explains the use of a transposition.
The two branches of the square root turn the two tensor factors
into two insertions on $V$. Thus the norm of $f_n$ can be computed
entirely in terms of the change of variable on $V$.

The vectors $f_n$ are fixed by the real structure by Proposition~\ref{thm:9.1}. Also $\Vert f_n\Vert\le C^{n+1}$. Indeed
the covering formula gives for $a\in V_m,b\in V_l$
\begin{equation}\label{eq:9.3}
  (-\rho)^{m+l}F(a\otimes b)=(\mathcal{U}(f)a,\phi\mathcal{U}(f)b),\qquad f(z)=\frac{1-\sqrt{1-\rho z}}{1+\sqrt{1-\rho z}}.
\end{equation}
The two coordinates are $\sqrt{1-\rho z}$ and $-\sqrt{1-\rho z}$. Indeed, $Y_{\widetilde{V}}(a\otimes\mathbf{1},y)(\mathbf{1}\otimes b)=e^{yT}a\otimes b$ has
constant term $a\otimes b$. In the twisted product the two fields are evaluated on distinct branches, so
we may set $y=0$ in computing this term. A half turn interchanges the two branches without
changing the vacuum coefficient. The M\"obius map $(1-w)/(1+w)$ gives $f,1/f$, proving the
formula by invariance. At $\rho=1$ the argument of \eqref{eq:8.2} bounds both actions exponentially in the
input weights. Sum the squares in orthonormal bases and use the exponential dimension bound.

\subsection{Two insertions of the lowest weight vector}\label{sec:9.3}
Write $\mathbf{f}(x)=\sum_{n\ge0}f_nx^n$. For $k>0$ the
Virasoro identities give
\begin{equation}\label{eq:9.4}
  L(k)\mathbf{f}(x)=(-x)^k(x\partial_x+(k-1)h)\mathbf{f}(x),\qquad e^{xT}\mathbf{f}(x)=\mathbf{f}(-x).
\end{equation}
For the first identity use the contragredient of the creation operator $C(a,z)b=e^{zT}Y_W(b,-z)a$,
as in \cite[Proposition 3.46]{HLZ2}. On $t_0,t_0$ its value, up to the constant phase, is $z^{-2h}\mathbf{f}(-z)$ by
pairing with $U_n$ at $z=1$ and using weights. The $L(k)$ commutator for the primary $t_0$ gives
the formula. The second identity follows from $F(a)=F(e^{L(1)}(-1)^Ha)$ by invariance on $W$. In
particular $e^{uL(1)}\mathbf{f}(x)=\mathbf{f}(x/(1+ux))$.

For real $w,z$ less than and sufficiently close to one put $d=1-wz$, $\Delta=z-w^{-1}$ and
\begin{equation}\label{eq:9.5}
  X(w,z)=d^{-2h}e^{(z-1)T}\mathbf{f}(\Delta).
\end{equation}
Fix $D$ as in Proposition~\ref{thm:8.1} for $A=U$. The series for $d^{2h}X(w,z)$ converges absolutely in $\widehat{U}_D$. In
fact, $\Vert T|_{U_l}\Vert\le2(l+1)$ gives
\[
  |T^jf_n/j!|_D\le D^{n+j}2^j\binom{n+j}{j}C^{n+1}.
\]
It suffices to take $CD|\Delta|+2D|z-1|<1$. We may increase $D$ a fixed number of times by decreasing
the interval.

\begin{lemma}\label{thm:9.2}
For $z_1,\ldots,z_m$ in a sufficiently small interval $(1-\delta,1)$, the matrix
\[
  \bigl(P_nY(R_1(t)X(z_i,z_j),1)P_n\bigr)_{i,j}
\]
is positive semidefinite for all $n$ and all $0\le t<1$.
\end{lemma}

\begin{proof}
We first prove that for $w,z$ sufficiently close to one and
$0<w,z<1$ we have
\begin{equation}\label{eq:9.6}
 (C(t_0,z)a,C(t_0,w)b)_W=(Y(X(w,z),1)a,b)_U\qquad(a,b\in U).
\end{equation}
Here the inner product on the left is taken in the Hilbert space
completion of $W$. We will show that both sides of \eqref{eq:9.6},
multiplied by $d^{2h}$, are equal to the same matrix coefficient
on $W$. See also \cite[Proposition 3.10]{Te}.

\proofstep{The product on $W$}
Recall that $C(t_0,z)a=e^{zT}Y_W(a,-z)t_0$. We first regard $z,w$
as formal variables fixed by conjugation. Since $T^\ast=L(1)$ and
$[L(1),T]=2H$, we have
\[
 e^{wL(1)}e^{zT}=e^{(z/d)T}d^{-2H}e^{(w/d)L(1)},\qquad d=1-wz.
\]
This follows also by differentiating both sides with respect to $w$
and comparing their values at $w=0$. Moving $e^{wT}$ to the first
entry of the inner product and then $e^{(z/d)T}$ to the second,
we obtain
\[
 (C(t_0,z)a,C(t_0,w)b)_W
 =\bigl(d^{-H}e^{(w/d)L(1)}Y_W(a,-z)t_0,
         d^{-H}e^{(z/d)L(1)}Y_W(b,-w)t_0\bigr)_W.
\]
By the $L(1)$-conjugation formula,
\[
 e^{uL(1)}Y_W(a,x)e^{-uL(1)}
 =Y_W\left((1-ux)^{-2H}e^{uL(1)/(1-ux)}a,\frac{x}{1-ux}\right).
\]
Taking $u=w/d$ and $x=-z$ gives $1-ux=1/d$. Since $L(1)t_0=0$
and $Ht_0=ht_0$, it follows that
\[
 \begin{aligned}
 d^{-H}e^{(w/d)L(1)}Y_W(a,-z)t_0
 &=d^{-H}Y_W(d^{2H}e^{wL(1)}a,-zd)t_0\\
 &=d^{-h}Y_W(d^He^{wL(1)}a,-z)t_0.
 \end{aligned}
\]
Interchanging $w,z$ gives the corresponding formula for the second
entry. This accounts for the factor $d^{-2h}$ in \eqref{eq:9.5}.

Put $g(y)=dy/(1-wy)$. As $\Delta=-d/w$, we have
\[
 \begin{aligned}
 a'&=\mathcal U(g)a=d^He^{wL(1)}a,\\
 b'&=\mathcal U(g(1/y)-\Delta)\phi b
       =(-d/w^2)^He^{L(1)/w}\phi b.
 \end{aligned}
\]
Indeed $g(1/y)-\Delta=(-d/w^2)y/(1-y/w)$. By invariance of the
Hermitian form on $W$, the adjoint of $Y_W(d^He^{zL(1)}b,-w)$
is $Y_W(b',-1/w)$, since
\[
 e^{-wL(1)}(-w^{-2})^Hd^He^{zL(1)}\phi b
 =(-d/w^2)^He^{(d/w+z)L(1)}\phi b=b'.
\]
Thus
\begin{equation}\label{eq:9.7}
 d^{2h}(C(t_0,z)a,C(t_0,w)b)_W
 =\bigl(Y_W(b',-1/w)Y_W(a',-z)t_0,t_0\bigr)_W.
\end{equation}

We justify the convergence of this identity. For homogeneous $a,b$
of weights $i,j$, respectively, the components of weight $h+l$ in
the two creation operators contribute a multiple of
$z^{l-i}w^{l-j}$ to the inner product. Here $l$ is a nonnegative
integer since we are using the $U$-submodule generated by $t_0$.
On the right of \eqref{eq:9.7} the vectors $a',b'$ are finite sums
with Laurent polynomial coefficients in $w,z$. By rationality of
the product of two module vertex operators, the only possible
poles in the two insertion points are at zero, infinity and their
coincidence. Substituting $-1/w,-z$ gives a Laurent polynomial
in $w,z$ divided by a power of $1-wz$. Its expansion in $|wz|<1$,
multiplied by $d^{-2h}$, converges absolutely there for $w,z\ne0$.
By the formal calculation this is the series on the left of
\eqref{eq:9.6}. In particular, taking $b=a$ and $w=z$ proves that
$C(t_0,z)a$ has finite norm for $0<z<1$. The assertion for arbitrary
$a,b$ follows by linearity in $a$ and conjugate linearity in $b$.

\proofstep{The iterate on $W$}
Take $w,z$ so close to one that $0<d<1/2$. Then
\[
 -1/w=-z+\Delta,\qquad \frac{|\Delta|}{z}=\frac{d}{1-d}<1.
\]
By associativity of the module vertex operators the right hand
side of \eqref{eq:9.7} is
\[
 \bigl(Y_W(Y(b',\Delta)a',-z)t_0,t_0\bigr)_W
 =\sum_{n\ge0}(-z)^{-n}\bigl(\Pi_nY(b',\Delta)a',f_n\bigr)_U,
\]
since $(Y_W(u,-z)t_0,t_0)_W=(-z)^{-n}F(u)$ for $u\in U_n$.
We denote this sum by $(Y(b',\Delta)a',\mathbf f(-1/z))_U$.
Only the scalar series is meant here.

We record an estimate which will also be used below. For fixed
homogeneous components $a'_i,b'_j$ of $a',b'$ put
\[
 c_n=F\bigl((b'_j)_{i+j-n-1}a'_i\bigr).
\]
Then $(\Pi_nY(b'_j,\Delta)a'_i,f_n)_U=c_n\Delta^{n-i-j}$.
By associativity, $\sum_{n\ge0}c_n x^{n-i-j}$ is the expansion at
$x=0$ of the rational function
\[
 \bigl(Y_W(b'_j,1+x)Y_W(a'_i,1)t_0,t_0\bigr)_W.
\]
Its only possible finite poles are $0$ and $-1$. By partial
fractions $|c_n|\le C(1+n)^k$ for some $C,k$ depending on the two
vectors. This proves absolute convergence of the iterate, since
$|\Delta|/z<1$.

\proofstep{The matrix coefficient on $U$}
We now compute the right hand side of \eqref{eq:9.6}. As
$z-1=w^{-1}-1+\Delta$, the second identity in \eqref{eq:9.4} gives
\[
 d^{2h}X(w,z)=e^{(w^{-1}-1)T}\mathbf f(-\Delta).
\]
By the $L(-1)$-derivative property we have
\[
 d^{2h}(Y(X(w,z),1)a,b)_U
   =(Y(\mathbf f(-\Delta),w^{-1})a,b)_U.
\]
Indeed for each $f_n$ the translation gives the Taylor expansion
of $(Y(f_n,x)a,b)_U$ at $x=1$. The sum over $n$ and the Taylor
series converge absolutely for $w,z$ sufficiently close to one,
by the estimate following \eqref{eq:9.5} with $w^{-1}-1$ in place
of $z-1$, and \eqref{eq:5.15} with $r=1/8$.

To apply the change of variable to this last matrix coefficient,
replace $\Delta$ in $\mathbf f(-\Delta)$ by an independent variable
$s$. The three insertions are $a,\phi b,\mathbf f(-s)$ at
$0,\infty,w^{-1}$, respectively. The M\"obius transformation $g$
sends these three points to $0,\Delta,\infty$. The first two
local coordinates are $g(y)$ and $g(1/y)-\Delta$, giving $a'$ and
$b'$. The local coordinate at the third point is
\[
 k(y)=\frac1{g(w^{-1}+y)}=-\frac{w^2}{d}\frac{y}{1+wy}.
\]
Using $e^{uL(1)}\mathbf f(x)=\mathbf f(x/(1+ux))$, we get
\[
 \mathcal U(k)\mathbf f(-s)
 =(-w^2/d)^He^{-wL(1)}\mathbf f(-s)
 =\mathbf f\left(\frac{w^2s}{d(1+ws)}\right).
\]
Since $\phi f_n=f_n$, invariance of the vacuum matrix coefficient
under $g$ gives, coefficientwise in $s$,
\[
 (Y(\mathbf f(-s),w^{-1})a,b)_U
 =\left(Y(b',\Delta)a',
       \mathbf f\left(\frac{w^2s}{d(1+ws)}\right)\right)_U.
\]
Here conjugation fixes $s$. Equivalently, one can use the invariant
bilinear form on $U$ at infinity.

We claim that $s=\Delta$ can be substituted in this equality.
For the left hand side this follows from the preceding translation
estimate. On the right hand side take $a'_i,b'_j$ as above. The
sum of the absolute values of the terms obtained by expanding
$(1+ws)^{-n}$ is bounded at $s=\Delta$ by
\[
 |\Delta|^{-i-j}\sum_{n\ge0}|c_n|
 \left(\frac{w^2|\Delta|^2}{d(1-w|\Delta|)}\right)^n.
\]
As $w|\Delta|=d$, the expression in parentheses is $d/(1-d)<1$.
The polynomial bound on $|c_n|$ proves the claim. Finally
\[
 \frac{w^2\Delta}{d(1+w\Delta)}=-\frac1z.
\]
We have thus obtained exactly the iterate in \eqref{eq:9.7} after
applying associativity. This proves \eqref{eq:9.6}.

\proofstep{The change of variable at $1$}
We next determine $R_1(t)X(w,z)$. We first observe that for a
change of variable $l(y)$ with $l(0)=0$ and $l'(0)>0$,
\[
 \mathcal U(l)\mathbf f(-s)=
 \left(\frac{l'(0)l'(s)s^2}{l(s)^2}\right)^h\mathbf f(-l(s)).
\]
The expression in parentheses has constant term one. For a
dilation this follows from the grading. For
$l(y)=y+\eta y^{j+1}$, $j\ge1$, the coefficient of $\eta$ on the
right is
\[
 s^j\left(s\frac{d}{ds}+(j-1)h\right)\mathbf f(-s)
 =L(j)\mathbf f(-s)
\]
by \eqref{eq:9.4}. This proves the formula for the corresponding
flow by differentiation. The factors for two successive changes
multiply to give the factor for their composition by the chain
rule. The assertion now follows as in \eqref{eq:4.4}.
Applying \eqref{eq:4.4} to the vacuum also gives
\[
 \mathcal U(l)e^{uT}=e^{l(u)T}\mathcal U(l(u+y)-l(u)).
\]

Take $l(y)=\rho(1+y)-1$ and put $w'=\rho(w)$, $z'=\rho(z)$,
$d'=1-w'z'$ and $\Delta'=z'-(w')^{-1}$. The local change at $z$
is $l_z(y)=\rho(z+y)-\rho(z)$. Since $\rho(w^{-1})=\rho(w)^{-1}$,
we have
\[
 l_z(-\Delta)=-\Delta',\qquad
 l_z'(0)=\rho'(z),\qquad
 l_z'(-\Delta)=\rho'(w^{-1})=\frac{w^2}{(w')^2}\rho'(w).
\]
Using the preceding two formulas with $u=z-1$ and $s=-\Delta$
we obtain
\[
 \begin{aligned}
 R_1(t)e^{(z-1)T}\mathbf f(\Delta)
 &=e^{(z'-1)T}\mathcal U(l_z)\mathbf f(\Delta)\\
 &=\left(\rho'(z)\rho'(w^{-1})\frac{\Delta^2}{(\Delta')^2}\right)^h
   e^{(z'-1)T}\mathbf f(\Delta').
 \end{aligned}
\]
As $\Delta=-d/w$ and $\Delta'=-d'/w'$, the factor in parentheses
is $\rho'(w)\rho'(z)d^2/(d')^2$. It follows that
\[
 R_1(t)X(w,z)=\rho'(w)^h\rho'(z)^hX(w',z').
\]

We verify that the interval for $w,z$ can be chosen independently
of $t$. Write $\rho(1+y)=1+\epsilon k_t(y)$ as in the proof of
\eqref{eq:8.2}. The coefficients of $k_t$ are bounded exponentially
independently of $t$ and $k_t'(0)=1$. In particular, putting
$u=z-1$ and $v=w^{-1}-1$, we have
\[
 \rho'(z)\rho'(w^{-1})\frac{\Delta^2}{(\Delta')^2}
 =k_t'(u)k_t'(v)
 \left(\frac{k_t(u)-k_t(v)}{u-v}\right)^{-2}.
\]
The divided difference is defined also at $u=v$ and is uniformly
close to one for $|u|,|v|$ small. Thus the power $h$ is given by
its binomial expansion on a common neighborhood of $(0,0)$.
Moreover \eqref{eq:8.2} gives, for $a\in U_n$,
\[
 |R_1(t)a|_D\le C^n\Vert a\Vert\sum_{j=0}^n(D\epsilon)^j
 \le (2CD)^n\Vert a\Vert.
\]
The estimate following \eqref{eq:9.5}, with $2CD$ in place of $D$,
therefore gives absolute convergence on the left before division
by $d^{2h}$. On the right $z'-1=\epsilon k_t(u)$ and
$\Delta'=\epsilon(k_t(u)-k_t(v))$ are uniformly small. The same
estimate applies there. This justifies the formal identities above
on decreasing the interval once, independently of $t$.

Finally $z\le\rho(z)<1$ and $\rho'(z)>0$ for $0<z<1$ by
\eqref{eq:8.1}. For $a_1,\ldots,a_m\in U_{\le n}$ we obtain from
\eqref{eq:9.6}
\[
 \begin{aligned}
 &\sum_{i,j=1}^m(Y(R_1(t)X(z_i,z_j),1)a_j,a_i)_U\\
 &\qquad=\sum_{i,j=1}^m\rho'(z_i)^h\rho'(z_j)^h
   (C(t_0,\rho(z_j))a_j,C(t_0,\rho(z_i))a_i)_W\\
 &\qquad=\left\Vert\sum_{j=1}^m\rho'(z_j)^h
              C(t_0,\rho(z_j))a_j\right\Vert_W^2\ge0.
 \end{aligned}
\]
This proves the lemma.
\end{proof}

\subsection{A bound for the series of squared norms}\label{sec:9.4}
For real $z,w$ near $1$ and $x,v$ near $-1$, all in
$(-1,1)$, put
\begin{equation}\label{eq:9.8}
  K(z,x;w,v)=\frac{1}{((1-zw)(1-xv))^{2h}}S\biggl(\frac{(1-zw)(1-xv)}{(1-zv)(1-xw)}\biggr).
\end{equation}
Then $\bigl(K(z_i,x_i;z_j,x_j)\bigr)_{i,j}$ is positive semidefinite for every finite list of pairs $(z_i,x_i)$ in these intervals.

Indeed, apply Proposition~\ref{thm:8.1} to $a_{ij}=X(z_i,z_j)$ and $b_{ij}=\sigma X(-x_i,-x_j)$. Lemma~\ref{thm:9.2} gives the
hypothesis at $1$. Conjugation by $\sigma=(-1)^H$ gives it at $-1$. To compute $\Phi(X(w,z),\sigma X(-v,-x))$
put $a=z-1/w$, $b=x-1/v$ and $p=z-x$. After removal of the two scalar factors we have the
vacuum coefficient with labels $\mathbf{f}(a),\mathbf{f}(b)$ at $z,x$. Invariance and \eqref{eq:9.4} give
\[
  \Bigl(e^{pL(1)}(-p^{-2})^H\mathbf{f}(a),e^{p^{-1}L(1)}\mathbf{f}(b)\Bigr)=S\biggl(\frac{-ab}{(p-a)(p+b)}\biggr).
\]
Substitution gives \eqref{eq:9.8}, which is symmetric in the two pairs. These calculations hold first in
the four displacements from the two centers. The bound after \eqref{eq:9.5}, continuity of $\Phi$ on $\widehat{U}_D$ and
$\Vert f_n\Vert\le C^{n+1}$ give absolute convergence on decreasing the intervals.

\begin{proposition}\label{thm:9.3}
The series $S(y)$ converges for $0\le y<1$ and
\[
  S(y)\le C(1-y)^{-2h}.
\]
\end{proposition}

\begin{proof}
The difficulty is that the positivity of the matrix in
\eqref{eq:9.8} has been proved only for $z,w$ close to $1$ and
$x,v$ close to $-1$. At this point we do not even know that
$S(y)$ converges throughout $[0,1)$. We give the argument in
detail.

\proofstep{A change of parameters}
Fix $a<1$ sufficiently close to one and put
\[
  z(p)=\frac{a+p}{1+ap},\quad x(p)=\frac{-a+p}{1-ap},\quad r=\frac{2a}{1+a^2},\qquad y_0=1-r^2.
\]
We take $a$ so close to one that $S(2y_0)<\infty$. Substituting the pairs at $p,q$ in \eqref{eq:9.8} and multiplying
rows and columns by positive factors gives
\begin{equation}\label{eq:9.9}
  \mathcal{D}(p,q)=(1-pq)^{-4h}S\biggl(\frac{y_0}{1-r^2(p-q)^2/(1-pq)^2}\biggr).
\end{equation}
For example, $1-z(p)z(q)=(1-a^2)(1-pq)/((1+ap)(1+aq))$. The two specializations we need
are
\[
  \mathcal{D}(b,b)=(1-b^2)^{-4h}S(y_0),\qquad\mathcal{D}(p,0)=S\bigl(y_0/(1-r^2p^2)\bigr).
\]
The first expression only involves $S(y_0)$ and is defined for
all $0\le b<1$. The second is at present a power series near zero
with nonnegative coefficients. If the matrix of $\mathcal D$ were
known to be positive semidefinite on the entire interval, the
Cauchy--Schwarz inequality would give
\[
       \mathcal D(v,0)^2\le \mathcal D(0,0)\mathcal D(v,v)
                   = S(y_0)^2(1-v^2)^{-4h}.
\]
We prove this inequality for every Taylor polynomial of
$\mathcal D(v,0)$ using only positivity near zero. This will give
convergence and the required bound at the same time.

\proofstep{The inequality for Taylor coefficients}

Fix $0<v<1$ and write $M_{ij}(b)=[u^iw^j]\mathcal{D}(b+u,b+w)$ for $0\le b\le v$. Then $|M_{ij}(b)|\le C_vA^{i+j}$
with $A$ independent of $b$. Indeed, in the binomial majorant put $|u|=|w|=1/A$. For large $A$
the factor $1-pq$ is bounded below in absolute value by $1-v^2-2v/A-1/A^2$, and $(p-q)^2$ has
majorant $4/A^2$. The argument in $S$ is therefore majorized by $2y_0$.

Every finite principal submatrix of $M(0)$ is positive semidefinite. To see this, take the matrix
of \eqref{eq:9.9} on $0,t,\ldots,Jt$ and apply to rows and columns the differences
\[
  \frac{1}{i!t^i}\Biggl((-1)^{i-l}\binom{i}{l}\Biggr)_{0\le l\le i},\qquad0\le i\le J.
\]
They kill degrees below $i$ and give one in degree $i$. Letting $t\to0$ proves the assertion. Put
$c_i(0)=M_{i0}(0)$. By Cauchy--Schwarz, at $b=0$ we have
\begin{equation}\label{eq:9.10}
  \Biggl(\sum_ix_ic_i(b)\Biggr)^2\le S(y_0)\sum_{i,j}x_ix_jM_{ij}(b)
\end{equation}
for every finitely supported real sequence $(x_i)$.

\proofstep{Translation along the diagonal}
We have uniform estimates for the Taylor coefficients at $(b,b)$
as $b$ varies from $0$ to $v$. We use them to carry
\eqref{eq:9.10} from $0$ to $v$. In doing so the $c_i(b)$ will
be defined recursively, without assuming a value for
$\mathcal D(b,0)$.

Divide $[0,v]$ into finitely many steps of length $s<1/(2A)$. At each step put
\[
  T_{li}=\binom{i}{l}s^{i-l}\quad(i\ge l),\qquad T_{li}=0\quad(i<l),\qquad c(b+s)=Tc(b).
\]
Taylor expansion in the two variables gives $M(b+s)=TM(b)T^t$. To pass \eqref{eq:9.10} to $b+s$, apply
it at $b$ to a truncation of $T^tx$. All the sums converge absolutely since \eqref{eq:9.10} with a single nonzero
$x_i$ gives $|c_i(b)|\le C'_vA^i$ and $As<1/2$. Thus \eqref{eq:9.10} holds at every step.

\proofstep{Passage to the limit}

Let $Q$ be any Taylor polynomial at zero of $\mathcal{D}(p,0)$. The entries of $c(0)$ dominate the coefficients
of $Q$. Since $T$ is the translation matrix for polynomials and has nonnegative entries, those of $c(b)$
dominate the coefficients of $Q(b+p)$. At the last step \eqref{eq:9.10} gives
\[
  Q(v)\le c_0(v)\le\sqrt{S(y_0)\mathcal{D}(v,v)}=S(y_0)(1-v^2)^{-2h}.
\]
Let the degree of $Q$ tend to infinity. By nonnegativity we may sum first the binomial series for each
$(1-r^2v^2)^{-n}$. We get the same bound for $S(y)$ with $y=y_0/(1-r^2v^2)$. Since $1-v^2=y_0(1-y)/(r^2y)$,
this proves the assertion for $y_0<y<1$. For smaller $y$ use $S(y)\le S(y_0)$.
\end{proof}

% ----------------------------------------------------------------------
\section{The graded dimension}\label{sec:10}
We are now in a position to prove Proposition~\ref{thm:1.5}.
Recall that $Z_V(q)=\sum_{n\ge0}(\dim V_n)q^n$,
$P(q)=\prod_{n\ge1}(1-q^n)^{-1}$ and that
$S(y)=\sum_{n\ge0}\Vert f_n\Vert^2y^n$. We know from
Proposition~\ref{thm:9.3} that $S(y)\le C(1-y)^{-2h}$ for
$0\le y<1$. The question is how to use this information to
estimate $\dim V_n$.

We will give a formal identity relating $S(y)$ to $Z_V(q)$ and
an estimate for the change of variable $q=q(y)$ in this identity.
We first deduce the required bound for $\dim V_n$ from these two
results. Their proofs occupy the rest of the section.

\subsection{The proof of the growth estimate}\label{sec:10.1}
We first work in formal series, with $y=\rho^2$. Define the column $v$ and
the symmetric matrix $K$, indexed by positive integers, by
\[
  b_n=4^{-n}\binom{2n}{n},\quad v_n=\frac{b_n\rho^n}{\sqrt{n}},\quad K_{mn}=\frac{\sqrt{mn}}{m+n}b_mb_n\rho^{m+n}.
\]
In this section $K$ denotes this matrix only. Put
\begin{equation}\label{eq:10.1}
  R=v^t(1-K)^{-1}v,\quad q(y)=\frac{y^2}{256}e^{4R},\quad G(y)=\exp\left(\frac{1}{2}\sum_{j\ge1}\frac{\operatorname{Tr}K^{2j}}{j}\right).
\end{equation}
All powers of $\rho$ in these three expressions are even. For
example, in a term of $v^tK^jv$ the index at each position in the
product contributes twice to the exponent of $\rho$. The same is
true in a trace of a power of $K$. Thus only indices at most $d$
occur in the coefficient of $y^d$, and the series are well defined
formally. The following identity is the main result in this section.

\begin{theorem}\label{thm:10.1}
Let $c$ be the central charge of $V$. Then the following equality
holds in $\mathbb C[[y]]$.
\begin{equation}\label{eq:10.2}
  S(y)P(q(y))^c=G(y)^cZ_V(q(y)).
\end{equation}
\end{theorem}

We will need the following information on $q(y)$.

\begin{lemma}\label{thm:10.2}
The series $q(y)$ converges for $0\le y<1$ and $0\le q(y)\le y^2$. There is a constant
$C>0$ such that
\[
  q((1-2^{-3L})^2)\ge1-C/L\qquad(L\ge2,L\in\mathbb{Z}).
\]
\end{lemma}

\begin{proof}[Proof of Proposition~\ref{thm:1.5}]
The point of writing \eqref{eq:10.2} in this form is that all the
series occurring on either side have nonnegative coefficients.
Indeed, this is clear for $S(y)$ and $Z_V(q)$, and the series for
$R$, $\log G(y)$ and $\log P(q)$ have nonnegative coefficients
and zero constant terms. Recall that $c>0$. Since $G(0)=1$ we have,
coefficient by coefficient,
\[
           (\dim V_n)q(y)^n\le S(y)P(q(y))^c.
\]
By Proposition~\ref{thm:9.3} and Lemma~\ref{thm:10.2} the series
on the right converges for $0<y<1$. We may therefore use this
inequality for such $y$ without any assumption on the convergence
of $Z_V$.

Let $L$ be a sufficiently large integer. As $q(0)=0$,
Lemma~\ref{thm:10.2} and continuity give a $y$ with
$0<y\le(1-2^{-3L})^2$ and $q(y)=1-C/L$. Then
$1-y\ge2^{-3L}$ and hence
\[
 \log S(y)\le O(1)+6hL\log 2,\qquad
 \log P(q(y))\le \frac{L}{C}\sum_{j\ge1}\frac1{j^2}
\]
by Proposition~\ref{thm:9.3} and \eqref{eq:4.7}. Also
$-n\log q(y)\le 2Cn/L$ for $L\ge2C$. Consequently, for
$\dim V_n\ne0$,
\[
              \log\dim V_n\le C_1 L+C_2 n/L.
\]
Taking $L=\lceil\sqrt n\rceil$ gives \eqref{eq:1.1} for $n$
sufficiently large. Increasing the constant if necessary gives
the result for all $n\ge1$.
\end{proof}

\begin{proof}[Proof of Proposition~\ref{thm:1.4}]
Suppose that $[\omega]$ is algebraic in $A(V)$. By
Proposition~\ref{thm:1.5}, $V$ satisfies \eqref{eq:1.1}.
Corollary~\ref{thm:7.4} now gives $\dim V/C_2(V)<\infty$.
\end{proof}

\subsection{Proof of the formal identity}\label{sec:10.2}
We explain the idea of the proof of Theorem~\ref{thm:10.1}.
By \eqref{eq:9.3} the coefficient of $y^d$ in $S(y)$ is a sum of
squares of matrix coefficients of a change of variable. Since a
change of variable is given by Virasoro operators, this calculation
makes sense for any unitarizable representation of the Virasoro
algebra with the indicated grading. We show that the answer is a
linear combination of the dimensions of the first $d+1$ homogeneous
subspaces, with coefficients polynomial in the central charge.
It is therefore enough to determine these polynomials for positive
integral central charges. This is done by using tensor products of
Fock modules.

\begin{proof}[Proof of Theorem~\ref{thm:10.1}]
Set
\[
  f(z)=\frac{1-\sqrt{1-\rho z}}{1+\sqrt{1-\rho z}},\qquad f(z)=\frac{\rho z}{4}(1+f(z))^2,\qquad A_f=\mathcal{U}(f).
\]
The variable $\rho$ is fixed under conjugation in \eqref{eq:9.3}.

For any unitarizable Virasoro representation $M$ graded by nonnegative integers with finite
dimensional spaces define
\[
  \mathscr{S}_M(y)= \sum_{m,n,i,j}|(A_fe_{m,i},A_fe_{n,j})|^2
\]
using homogeneous orthonormal bases. Each term has degree $m+n$ in $y$ since $A_f$ on weight $m$ is
$\rho^m$ times the coordinate action at $\rho=1$. Equation \eqref{eq:9.3} and orthogonal projection onto $U$ give
$S=\mathscr{S}_V$. Indeed, the squared norm of $f_d$ is the sum of $|F(a\otimes b)|^2$ over the tensor product basis
of total weight $d$, and $\phi$ takes an orthonormal basis to another one.

\proofstep{Reduction to the graded dimensions}
We claim that there exist polynomials $p_{d,l}(X)$ independent of
$M$ such that
\begin{equation}\label{eq:10.3}
  [y^d]\mathscr{S}_M=\sum^d_{l=0}p_{d,l}(c)\dim M_l.
\end{equation}
Indeed, for $m+n=d$ the squared norm sum is the trace of the product of a rectangular block of
$A^{\ast}_fA_f$ and its adjoint. Resolve the intermediate weights. The action of the normalized coordinate
is a finite polynomial in positive Virasoro modes on each weight, followed by the dilation. Each
resulting term is the trace of a word of total shift zero. The projections are determined by the
initial weight and the shifts. Commute the positive modes to the right. Brackets shorten the word,
introducing only polynomials in $c$. For a remaining word ending in $L(j)$ with $j>0$ use
\[
  \operatorname{Tr}_{M_l}CL(j)=\operatorname{Tr}_{M_{l-j}}L(j)C.
\]
Here $C$ maps $M_{l-j}$ into $M_l$ and the equality follows by
taking the trace in the two orders. If $l<j$, the left hand side
is zero. Thus a commutator decreases the length of the word,
whereas moving the last positive mode to the left by cyclicity
decreases the initial weight. Induction on the length and then
on the initial weight reduces the trace to traces of powers of
$L(0)$ on $M_l$. These are $l^i\dim M_l$ for the $i$th power.
This proves \eqref{eq:10.3}. Also
$\mathscr S_{M\otimes N}=\mathscr S_M\mathscr S_N$, since the
change of variable on $M\otimes N$ is the tensor product of the
changes of variable on the two factors.

\proofstep{Calculation on a Fock module}
By the tensor product property we need only do the calculation for
central charge one. Let $M(p)$ be the rank one Heisenberg module
of real charge $p$ and assume that $h_0=p^2/2$ is a nonnegative
integer. Write $a_n$ for the oscillators with $[a_m,a_n]=m\delta_{m,-n}$, $a_0=p$ and $a^{\ast}_n=a_{-n}$. For a unit
lowest weight vector $v_p$ put
\[
  E_p(x)=\exp\left(\sum_{n\ge1}\frac{x_n}{\sqrt{n}}a_{-n}\right)v_p,\qquad D_{kn}=\sqrt{n/k}[z^n]f(z)^k,\qquad C=D^tD.
\]
Here $D$ denotes the displayed matrix. With $a=\rho/4$ one has
\begin{equation}\label{eq:10.4}
  A_fE_p(x)=a^{h_0}\exp(pv^tx+x^tCx/2)E_p(Dx).
\end{equation}
To prove \eqref{eq:10.4} let $J(z)=\sum_{j\in\mathbb Z}a_jz^{-j-1}$.
As $J$ has weight one and is primary, the Virasoro commutator
gives $A_fJ(z)=f'(z)J(f(z))A_f$. The coefficient of the
normalized creation operator $a_{-k}/\sqrt{k}$ coming from
$a_{-n}/\sqrt n$ is
\[
 \sqrt{k/n}\,[z^{n-1}]f'(z)f(z)^{k-1}
       =\sqrt{n/k}\,[z^n]f(z)^k=D_{kn}.
\]
The zero mode contributes $pv_n$, since
$zf'(z)/f(z)=(1-\rho z)^{-1/2}$. The correction for a pair
of currents is
\[
  \frac{f'(z)f'(w)}{(f(z)-f(w))^2}-\frac{1}{(z-w)^2}=\partial_z\partial_w\log\frac{f(z)-f(w)}{z-w}.
\]
As $z=f(z)/(a(1+f(z))^2)$, we have
\[
 \frac{f(z)-f(w)}{z-w}
 =a\frac{(1+f(z))^2(1+f(w))^2}{1-f(z)f(w)}.
\]
Consequently the part of the logarithm which involves both
variables is
\[
  -\log(1-f(z)f(w))=\sum_{k\ge1}f(z)^kf(w)^k/k.
\]
Differentiating with respect to $z$ and $w$ and taking account
of the normalization of $a_{-m}/\sqrt m$ and $a_{-n}/\sqrt n$,
we obtain the coefficient
\[
                  \sum_{k\ge1}D_{km}D_{kn}=C_{mn}.
\]
Since the commutators of the
oscillators are scalars, moving the positive modes to the right
gives only these single and paired terms. Together with
$A_fv_p=a^{h_0}v_p$ this proves \eqref{eq:10.4}.

We next show that $2C=K$. From $f(z)=az(1+f(z))^2$ and
Lagrange inversion we obtain
\[
     D_{kn}=\sqrt{k/n}\binom{2n}{n-k}a^n .
\]
Let $B_k=\binom{2m}{m-k}\binom{2n}{n-k}$. Summing the identity
\[
  2k(m+n)B_k=(m+k)(n+k)B_k-(m+k+1)(n+k+1)B_{k+1}
\]
over $k\ge1$ gives $2(m+n)\sum_{k\ge1}kB_k=mnB_0$.
It follows that
\[
 2C_{mn}=\frac{2a^{m+n}}{\sqrt{mn}}\sum_{k\ge1}kB_k
       =\frac{\sqrt{mn}}{m+n}\,b_mb_n\rho^{m+n}=K_{mn}.
\]
By \eqref{eq:10.4} the inner product generating function is
\[
  (A_fE_p(x),A_fE_p(z))=a^{2h_0}\exp\Bigl(pv^t(x+z)+(x+z)^tC(x+z)/2\Bigr).
\]
The desired squared coefficient sum assigns squared norm $\alpha!\gamma!$ to the monomial $x^{\alpha}z^{\gamma}$ by oscillator
normalization. The orthogonal change to $(x\pm z)/\sqrt{2}$ preserves this inner product and leaves only
the plus variable $w$, with exponential $\exp(\sqrt{2}pv^tw+w^tKw/2)$. In one variable
\[
  \Vert\exp(sx+\lambda x^2/2)\Vert^2=(1-\lambda^2)^{-1/2}\exp(s^2/(1-\lambda)).
\]
For completeness, put $u=\exp(sx+\lambda x^2/2)$ and
$N=(u,u)$, with the parameters fixed under conjugation. As
$x^\ast=\partial_x$ and $\partial_xu=(s+\lambda x)u$, we have
$(1-\lambda)(xu,u)=sN$ and $\partial_sN=2(xu,u)$.
The initial value at $s=0$ is
$\sum_{j\ge0}\binom{2j}j(\lambda^2/4)^j=(1-\lambda^2)^{-1/2}$.
This proves the one variable formula.

For a finite real symmetric matrix $K$ we diagonalize $K$ and
apply the formula to each variable. The product of the scalar
factors is
$\det(1-K^2)^{-1/2}=
\exp(\tfrac12\sum_{j\ge1}\operatorname{Tr}(K^{2j})/j)$,
and the linear terms give $\exp(2p^2v^t(1-K)^{-1}v)$.
In each total degree the identity is polynomial in the entries,
so it holds for a formal symmetric matrix as well. Taking
successively larger finite sets of indices gives
\[
  \mathscr{S}_{M(p)}=a^{4h_0}G(y)\exp(2p^2R)=G(y)q(y)^{h_0}.
\]

\proofstep{Determination of the polynomials}
Fix $d$ and a positive integer $k$. Consider
$M=M(p)\otimes M(0)^{\otimes(k-1)}$. By the preceding calculation
\[
        Z_M(q)=q^{h_0}P(q)^k,\qquad
        \mathscr S_M(y)=G(y)^kq(y)^{h_0}.
\]
Thus \eqref{eq:10.3} agrees with
$[y^d](G(y)/P(q(y)))^k Z_M(q(y))$ on each of these modules.
For $h_0=0,\ldots,d$ the $d+1$ vectors
$(\dim M_0,\ldots,\dim M_d)$ form a triangular matrix with
diagonal entries one, since $M_{h_0}$ is one dimensional and
$M_l=0$ for $l<h_0$. Comparing the two linear functionals on
this basis gives
\[
       p_{d,l}(k)=[y^d]\left(\frac{G(y)}{P(q(y))}\right)^k
                         q(y)^l,\qquad 0\le l\le d.
\]
The right hand side is polynomial in $k$ since $G(y)/P(q(y))$
has constant term one. The equality holds for all positive
integers $k$ and hence for $k=c$. Taking $M=V$ and using
$\mathscr S_V=S$ proves \eqref{eq:10.2}.
\end{proof}

\subsection{Proof of the estimate for the change of variable}\label{sec:10.3}
By \eqref{eq:10.1}, in order that $q(y)$ tend to one as $y$ tends
to one we need $R$ to tend to $\tfrac14\log256=2\log2$.
The equation $(1-K_1)x=v_1$ suggests the vector to be used in
estimating $R$. Although this vector is not square summable, its
finite truncations with suitable coefficients give the required
estimate.

\begin{proof}[Proof of Lemma~\ref{thm:10.2}]
Write $v_{\rho},K_{\rho}$ for the column and matrix in \eqref{eq:10.1} evaluated at $\rho$. Let $x_n=1/\sqrt{n}$, $n\ge1$.
We use $x$ only in convergent row sums and in finite matrices. We have
\begin{equation}\label{eq:10.5}
  (1-K_1)x=v_1,\qquad E:=v^t_1x=2\log2.
\end{equation}
In fact, with $b_0=1$,
\[
  T_n=\sum_{m\ge0}\frac{b_m}{n+m}=\int^1_0z^{n-1}(1-z)^{-1/2}dz=\frac{1}{nb_n}.
\]
The last equality follows from $T_1=2$ and $(n+1/2)T_{n+1}=nT_n$ by integration by parts. Subtracting
$1/n$ and multiplying by $\sqrt{n}b_n$ gives the first identity in \eqref{eq:10.5}. For the second use
\[
  \sum_{n\ge1}\frac{b_nz^n}{n}=2\log\frac{2}{1+\sqrt{1-z}},
\]
which follows by differentiation and evaluation at zero.

For $0\le\rho<1$, on any finite initial segment we have $K_{\rho}x\le\rho^2x$ and $v_{\rho}\le(1-K_{\rho})x$ entrywise.
Consequently
\[
  v^t_{\rho}\sum^a_{j=0}K^j_{\rho}v_{\rho}\le v^t_{\rho}x\le E.
\]
All coefficients are nonnegative. Increasing both the size and $a$ proves convergence of $R$ with
$R\le E$. Thus $q(y)\le y^2$ since $e^{4E}=256$. On each finite segment $\Vert K_{\rho}\Vert\le\rho^2$, as follows by using
$2|u_mu_n|\le x_n|u_m|^2/x_m+x_m|u_n|^2/x_n$ in the quadratic form.

For the lower bound, a sharp cutoff of $x$ leads to terms crossing
the cutoff in the quadratic form. We decrease its coefficients
gradually on successive intervals between powers of two. More
precisely, approximate $x$ by the vector of finite support $u_n=x_n\chi_n$, where
$\chi_n=\max(1-\lfloor\log_2n\rfloor/L,0)$. Equation \eqref{eq:10.5} gives
\begin{equation}\label{eq:10.6}
  \begin{aligned}
    &E-2v^t_1u+u^t(1-K_1)u=\sum_{n\ge1}\frac{b_n}{n}(1-\chi_n)^2 \\
    &\qquad +\frac{1}{2}\sum_{m,n\ge1}\frac{b_mb_n}{m+n}(\chi_m-\chi_n)^2.
  \end{aligned}
\end{equation}
Indeed, the coefficient of $\chi^2_n$ on the right is $x_n(v_1+K_1x)_n-(K_1)_{nn}x^2_n$ and the mixed terms agree.

We have $b_n\le(n+1)^{-1/2}$ by induction. Grouping $2^j\le n<2^{j+1}$ bounds the first sum by
$CL^{-2}\sum_{j\ge0}j^22^{-j/2}$. In the double sum take $n\le2^L$ and $m\ge n$ by symmetry. For $2^jn\le m< 2^{j+1}n$
we have
\[
  \sum_m\frac{b_mb_n}{m+n}\le C2^{-j/2}/n,\qquad|\chi_m-\chi_n|\le(j+1)/L.
\]
Multiplying the two bounds, with the second one squared, and
summing over the intervals indexed by $j$ gives at most
$C/(nL^2)$, since $\sum_{j\ge0}(j+1)^2 2^{-j/2}<\infty$.
Summation over $n\le2^L$ gives $O(1/L)$.

Take $\rho=1-2^{-3L}$. For $m,n\le2^L$ we have
$1-\rho^{m+n}\le(m+n)2^{-3L}\le2^{1-2L}$. As $0\le u_n\le x_n$,
$v_1^tx=E$ and
$\sum_{n\le2^L}x_n(K_1x)_n\le\sum_{n\le2^L}1/n\le1+L$,
the change on the left hand side of \eqref{eq:10.6} on replacing
$v_1,K_1$ by $v_\rho,K_\rho$ is at most $C2^{-2L}(1+L)$.

Restrict $v_{\rho},K_{\rho}$ to size $2^L$. The two terms involving $u$ are unchanged. Since $1-K_{\rho}$ is positive
definite, completing the square gives
\[
  R\ge v^t_{\rho}(1-K_{\rho})^{-1}v_{\rho}\ge2v^t_{\rho}u-u^t(1-K_{\rho})u\ge E-C/L.
\]
Since $y=\rho^2$ and $e^{4E}=256$, \eqref{eq:10.1} now gives
$q(\rho^2)\ge\rho^4e^{-4C/L}\ge1-C'/L$. This proves the lemma.
\end{proof}

This finishes the proof of Proposition~\ref{thm:1.5} and hence
of Proposition~\ref{thm:1.4}. Together with Section~\ref{sec:3}
this proves Theorem~\ref{thm:1.1}.

% ----------------------------------------------------------------------
\section{Unitary structures on irreducible modules}\label{sec:11}
In this section we prove Theorem~\ref{thm:1.2}. Let $(V,\phi)$
be a simple rational unitary vertex operator algebra and let $M$
be an irreducible $V$-module. By Theorem~\ref{thm:1.1}, $V$ is
$C_2$-cofinite and regular. In particular, $M$ is ordinary.

Recall that in Section~\ref{sec:3} we used the intertwining
operator $I_M$ of type $\binom V{M\,M'}$ to obtain a sum of
squared norms in $V$. We now use the same intertwining operator
to construct a Hermitian form on $M$. Fix $0\ne y\in M'(0)$.
For $u,v\in M$ we take the inner products of corresponding
homogeneous components of $I_M(u,1)y$ and $I_M(v,1)y$, with the
factors in \eqref{eq:11.3} inserted to take the limit. This gives
a positive semidefinite form. To understand its invariance and
nonvanishing we have to compute the same limit using associativity.

For this purpose it is useful to allow $v$ to belong to another
irreducible module $N$. In the iterate the intermediate module is
$\bar N\boxtimes M$. By Proposition~\ref{thm:1.3} every irreducible
module inequivalent to $V$ has positive conformal weight. Thus
the weight zero subspace of $\bar N\boxtimes M$ consists exactly
of the vacuum lines of the summands isomorphic to $V$. These are
the only terms which contribute to the limit. We will take
$N=\overline{M'}$ to prove nonvanishing and $N=M$ to prove
invariance.

We use the semisimple tensor category of ordinary $V$-modules of finite length, with tensor
product $\boxtimes$ and contragredient duals. Here the hypotheses for rigidity in \cite[Theorem 3.8]{HuR} hold
since $V$ is self-contragredient, of CFT type, rational and $C_2$-cofinite. For products and iterates we
use \cite[Theorems 4.10 and 4.11]{Hu} and the associativity isomorphism along the positive real axis
of \cite[Section 12]{HLZ8}. We use no Hermitian form on a tensor product.

\subsection{A matrix of inner products in the vacuum module}\label{sec:11.1}
Let $M,N$ be irreducible $V$-modules. For an irreducible
$V$-module $X$ with conformal weight $h_X$ set
$\sigma_X=(-1)^{H-h_X}$, so that $\sigma_X$ acts as $(-1)^j$
on $X(j)$. We use the intertwining operators $C_X,I_X$ of
Section~\ref{sec:3.1}. Taking $a=\mathbf1$ and $z=1$ in
\eqref{eq:3.1} gives
\begin{equation}\label{eq:11.1}
  B_V(I_X(u,1)y,\mathbf{1})=\langle y,e^Te^{L(1)}\sigma_Xu\rangle\qquad(u\in X,y\in X').
\end{equation}
This is nonzero for suitable $u,y$ in the lowest homogeneous subspaces. The morphism $\varepsilon_X:X\boxtimes X'\to V$
corresponding to $I_X$ can therefore be taken as evaluation. Indeed the space of such
morphisms is one-dimensional by rigidity and simplicity, and a scalar change in evaluation is
absorbed by the inverse change in coevaluation.

Put $P=\bar{N}\boxtimes M$ and denote by $\mathcal{Y}$ the intertwining operator corresponding to $1_P$. Let $\mathcal{J}$ be the
intertwining operator of type $\binom{\bar{N}}{PM'}$ corresponding to
\begin{equation}\label{eq:11.2}
  P\boxtimes M'\simeq\bar{N}\boxtimes(M\boxtimes M')\xrightarrow{1\boxtimes\varepsilon_M}\bar{N}\boxtimes V\simeq\bar{N}.
\end{equation}
The last isomorphism corresponds to $C_{\bar{N}}$. Write $\Pi^P_0$ for projection onto weight zero in $P$.

For $u\in M$, $y\in M'$, $v\in N$, $t\in N'$ and $1/2<x<1$ put $s=1-x$ and set
\begin{equation}\label{eq:11.3}
  G_x(u,y;v,t)=\sum_{n\ge0}x^n\Bigl(\Pi_nI_M(s^Hu,1)y,\Pi_nI_N(s^Hv,1)t\Bigr)_V.
\end{equation}
The subscript $V$ emphasizes that the Hermitian form here is the given one on $V$.

\begin{lemma}\label{thm:11.1}
The series in \eqref{eq:11.3} converges absolutely and
\begin{equation}\label{eq:11.4}
  G(u,y;v,t):=\lim_{x\uparrow1}G_x(u,y;v,t)=\langle\bar{t},\mathcal{J}\bigl(\Pi^P_0\mathcal{Y}(\sigma_{\bar{N}}\bar{v},1)u,1\bigr)y\rangle.
\end{equation}
For any finite list of pairs $(u_i,y_i)$, with $u_i\in M_i$ and $y_i\in M'_i$ for possibly different irreducible
modules $M_i$, the matrix $\bigl(G(u_i,y_i;u_j,y_j)\bigr)_{i,j}$ is positive semidefinite.
\end{lemma}

\begin{proof}
For $a\in V_n$ conjugate \eqref{eq:3.1} for $N$, pairing there with $\phi a$. Since $(a,b)_V=\overline{B_V(b,\phi a)}$, we
obtain
\[
  \Bigl(a,\Pi_nI_N(s^Hv,1)t\Bigr)_V=\langle\bar{t},C_{\bar{N}}(e^{L(1)}\sigma_{\bar{N}}s^H\bar{v},1)a\rangle.
\]
Put $b_s=e^{sL(1)}\sigma_{\bar{N}}\bar{v}$. The input of $C_{\bar{N}}$ is $s^Hb_s$ since $s^{-H}e^{L(1)}s^H=e^{sL(1)}$. The factor $x^n$ in \eqref{eq:11.3}
acts by $x^H$ on the output of $I_M$. Applying $H$-conjugation gives
\[
  G_x(u,y;v,t)=\langle\bar{t},C_{\bar{N}}(s^Hb_s,1)I_M((xs)^Hu,x)x^Hy\rangle.
\]
The product converges absolutely since $1>x>0$. As $x>s>0$, associativity and \eqref{eq:11.2} give
\[
  \begin{aligned}
    G_x(u,y;v,t)&=\langle\bar{t},\mathcal{J}(\mathcal{Y}(s^Hb_s,s)(xs)^Hu,x)x^Hy\rangle \\
    &=\langle x^H\bar{t},\mathcal{J}((s/x)^H\mathcal{Y}(b_s,1)x^Hu,1)y\rangle.
  \end{aligned}
\]
For the second equality use $\mathcal{Y}(s^Hb_s,s)(xs)^Hu=s^H\mathcal{Y}(b_s,1)x^Hu$ and conjugate $\mathcal{J}$ by $x^H$.

We explain carefully why only the component of weight zero
survives. Put $q=s/x$. The vectors $x^H\bar t,b_s,x^Hu$ belong
to fixed finite dimensional spaces, since $L(1)$ is locally
nilpotent. They converge to $\bar t,\sigma_{\bar N}\bar v,u$,
respectively. We can therefore choose bases of these spaces
and take the limit for each choice of basis vectors. For such a
choice the last pairing is a
series $\sum_{\lambda\ge0}c_{\lambda}q^{\lambda}$, absolutely convergent for $0<q<1$. Indeed $q^H\mathcal{Y}(b,1)a=\mathcal{Y}(q^Hb,q)q^Ha$ reduces
this to convergence of the iterate at $q,1$. The positive weights of $P$ are bounded below by some
$\eta>0$, since $P$ is a finite sum of irreducibles. For $0<q\le q_0<1$ the absolute sum over these
weights is bounded by
\[
  (q/q_0)^{\eta}\sum_{\lambda>0}|c_{\lambda}|q^{\lambda}_0.
\]
This tends to zero as $q$ tends to zero. Taking the term of
weight zero gives \eqref{eq:11.4}. To prove the positivity
assertion, fix $x$ and a nonnegative integer $r$. The matrix
obtained by summing \eqref{eq:11.3} up to $r$ is the Gram matrix
of the vectors
\[
        \bigoplus_{n=0}^r x^{n/2}\Pi_n I_{M_i}(s^Hu_i,1)y_i
                 \quad\hbox{in }\ \bigoplus_{n=0}^r V_n .
\]
It is positive semidefinite. Letting first $r$ tend to infinity
and then $x$ tend to one proves the assertion.
\end{proof}

\subsection{A nonzero mixed coefficient}\label{sec:11.2}

We do not yet know that $\bar M\boxtimes M$ contains a copy
of $V$. To show that a diagonal entry of the matrix in
Lemma~\ref{thm:11.1} is nonzero, we compute an off-diagonal entry
for which the intermediate module is $M'\boxtimes M$. This module
contains $V$ with multiplicity one by rigidity.

\begin{lemma}\label{thm:11.2}
Fix $u\in M(0)$ and $y\in M'(0)$ with $\langle y,u\rangle=1$. Then $G(u,y;u,y)>0$.
\end{lemma}

\begin{proof}
Use $N=\overline{M'}$, $v=\bar{y}$ and $t=\bar{u}$ in Lemma~\ref{thm:11.1}. Then $\bar{N}=M'$, $\bar{v}=y$ and $\bar{t}=u$ under
$M''=M$. We have $P=M'\boxtimes M$. Choose the coevaluation $\iota:V\to M'\boxtimes M$ for $\varepsilon_M$. The duality
identity on $M'$ says that
\[
  M'\simeq V\boxtimes M'\xrightarrow{\iota\boxtimes 1}P\boxtimes M'\xrightarrow{\;\;\eqref{eq:11.2}\;\;}M'
\]
is the identity. The intertwining operator for the left unit is $Y_{M'}$. Evaluating at $\mathbf{1}$ gives
$\mathcal{J}(\iota(\mathbf{1}),1)y=y$.

There is exactly one copy of $V$ in $P$ by rigidity and $\operatorname{End}_VM=\mathbb{C}$. Semisimplicity gives a
projection $\pi:P\to V$ with $\pi\iota=1_V$. Thus $P_0=\mathbb{C}\iota(\mathbf{1})$ and $\pi\mathcal{Y}=\alpha I_{M'}$ for some $\alpha\ne0$, by
the universal property and the one-dimensionality of $\operatorname{Hom}_V(M'\boxtimes M,V)$. Since $\sigma_{M'}y=y$ and
$L(1)y=0$, \eqref{eq:11.1} gives
\[
  \Pi^P_0\mathcal{Y}(y,1)u=\alpha B_V(I_{M'}(y,1)u,\mathbf{1})\iota(\mathbf{1})=\alpha\iota(\mathbf{1}).
\]
In the last equality $u$ pairs only with the lowest component of $e^Ty$. It follows from \eqref{eq:11.4} that
$G(u,y;\bar{y},\bar{u})=\alpha\ne0$. Consequently
\[
  0<|\alpha|^2\le G(u,y;u,y)G(\bar{y},\bar{u};\bar{y},\bar{u})
\]
by positivity of the $2$ by $2$ matrix. This proves the lemma.
\end{proof}

\subsection{The invariant Hermitian form}\label{sec:11.3}

\begin{proof}[Proof of Theorem~\ref{thm:1.2}]
Choose $u_0\in M(0)$ and $y\in M'(0)$ with
$\langle y,u_0\rangle=1$. We fix $y$ and take $N=M$, so that
$P=\bar M\boxtimes M$. We claim that the required Hermitian form
on $M$ is given by
\begin{equation}\label{eq:11.5}
  (u,v)_M=G(e^{-L(1)}u,y;e^{-L(1)}v,y)\qquad(u,v\in M).
\end{equation}
It follows from Lemma~\ref{thm:11.1} that this is a positive
semidefinite Hermitian form. Since $L(1)u_0=0$ we have
$(u_0,u_0)_M=G(u_0,y;u_0,y)>0$ by Lemma~\ref{thm:11.2}.

We next show that there is a $V$-module homomorphism
$F:M\longrightarrow(\bar M)'$ such that
$(u,v)_M=\langle Fu,\bar v\rangle$. This will explain the
occurrence of $e^{-L(1)}$ in \eqref{eq:11.5}. For $p\in P_0$
set $\ell(p)=\langle\bar y,\mathcal J(p,1)y\rangle$. The map
$p\mapsto\ell(p)\mathbf{1}$ on $P_0$ extends uniquely to a $V$-module map $f:P\to V$. Indeed on each vacuum
summand a map is determined by its value on the vacuum line, and all other summands have
strictly positive weights and admit no nonzero map to $V$. By the evaluation for $\bar{M}$ there is a
unique $V$-module map $F:M\to(\bar{M})'$ such that
\[
  f=\varepsilon_{\bar{M}}(1_{\bar{M}}\boxtimes F),\qquad f\mathcal{Y}(a,z)u=I_{\bar{M}}(a,z)Fu.
\]
Thus \eqref{eq:11.4} and \eqref{eq:11.1} give, for all $u,v\in M$,
\[
  \begin{aligned}
    G(u,y;v,y)&=B_V(f\mathcal{Y}(\sigma_{\bar{M}}\bar{v},1)u,\mathbf{1}) \\
    &=B_V(I_{\bar{M}}(\sigma_{\bar{M}}\bar{v},1)Fu,\mathbf{1}) \\
    &=\langle Fu,e^Te^{L(1)}\bar{v}\rangle=\langle Fe^{L(1)}u,\overline{e^{L(1)}v}\rangle.
  \end{aligned}
\]
Here $\sigma^2_{\bar{M}}=1$ and $T$ on $\bar{M}$ is transpose to $L(1)$ on $(\bar{M})'$. Since $L(1)$ is locally nilpotent, \eqref{eq:11.5}
becomes
\[
  (u,v)_M=\langle Fu,\bar{v}\rangle.
\]
Applying \eqref{eq:2.1} to $FY_M(\phi a,z)u$ gives
\[
  (Y_M(\phi a,z)u,v)_M=(u,Y_M(e^{zL(1)}(-z^{-2})^{L(0)}a,z^{-1})v)_M.
\]
Interchanging $u$ and $v$ and using Hermitian symmetry gives
\eqref{eq:2.3}. Finally, the radical of the form is $\ker F$.
This is a proper submodule since $(u_0,u_0)_M>0$. So
$\ker F=0$ by irreducibility of $M$. If $(u,u)_M=0$, the
Cauchy--Schwarz inequality gives $(u,v)_M=0$ for all $v\in M$.
Thus $u=0$ and the form is positive definite. This proves
Theorem~\ref{thm:1.2}.
\end{proof}

\begin{remark}\label{thm:11.3}
The exponential in \eqref{eq:11.5} is needed even for descendants of a lowest weight vector.
For $u\in M(0)$ and $y$ as in Lemma~\ref{thm:11.2}, $e^{L(1)}Tu=Tu+2h_Mu$. Thus $G(Tu,y;u,y)=2h_M(u,u)_M$,
whereas $(Tu,u)_M=0$ by weight.
\end{remark}

\medskip\noindent
\emph{Disclosure.} ChatGPT was used to develop the arguments and prepare this draft. 

\clearpage
\begingroup
\small
\raggedright
\addtolength{\emergencystretch}{1em}

\endgroup
\end{document}